\documentclass[11pt,a4paper,reqno]{amsart}
\usepackage[left=24mm,right=24mm,top=25mm,bottom=25mm,headheight=14pt,headsep=13pt]{geometry}
\usepackage{amssymb,booktabs}
\usepackage[unicode,hidelinks,bookmarksnumbered=true]{hyperref}
\hypersetup{pdftitle={Weyl pinching and rigidity of Einstein four-manifolds},
	pdfsubject={Einstein metrics and Weyl curvature}}
\allowdisplaybreaks[1]
\usepackage{pythonhighlight}

\newcommand{\Ric}{\operatorname{Ric}}
\newcommand{\Vol}{\operatorname{Vol}}
\newcommand{\tr}{\operatorname{tr}}
\newcommand{\CP}{\mathbb{CP}}
\newcommand{\Id}{\mathrm{Id}}
\newcommand{\diag}{\operatorname{diag}}
\newcommand{\sym}{\operatorname{Sym}}
\newcommand{\scal}{\operatorname{scal}}
\newcommand{\spec}{\operatorname{Spec}}
\newcommand{\Div}{\operatorname{div}}
\newtheorem{theorem}{Theorem}[section]
\newtheorem{lemma}[theorem]{Lemma}
\newtheorem{proposition}[theorem]{Proposition}
\newtheorem{corollary}[theorem]{Corollary}
\theoremstyle{remark}
\newtheorem{remark}{Remark}[section]

\numberwithin{equation}{section}
\title[Weyl pinching and rigidity]{Weyl pinching and rigidity of Einstein four-manifolds}
\author{Haiping Fu}
	\address{Department of Mathematics,  Nanchang University, Nanchang 330031, P. R. China}
	\email{mathfu@126.com}
\author{Yao Lu}
	\address{Department of Mathematics,  Nanchang University, Nanchang 330031, P. R. China}
	\email{luyao@email.ncu.edu.cn}

\date{}
\begin{document}
	\begin{abstract}
		Let $(M^4,g)$ be a complete connected Einstein manifold of positive scalar
		curvature. We prove that the pointwise bound
		$|W^+|+|W^-|\le\scal/\sqrt6$ implies $\nabla R=0$.
		Up to scale, the universal Riemannian cover is the round four-sphere,
		the complex projective plane with the Fubini--Study metric, or the product
		of two round two-spheres of equal curvature.
		When neither Weyl component vanishes identically, a spectral estimate and a refined
		Kato inequality for a pair of harmonic two-forms force the signature of the universal cover to vanish.
		A weighted identity for the Hessians of the Weyl components then gives
		parallel curvature. As applications we classify Einstein four-manifolds
		with six-nonnegative curvature operator of the second kind and obtain
		sharp two-sided volume bounds.
	\end{abstract}
	\maketitle
	\section{Introduction}
	
	A classical question asks whether a complete Einstein four-manifold
	with positive Einstein constant and nonnegative sectional curvature
	must be locally symmetric \cite[Conjecture~1.1]{CT} and \cite[Conjecture 2]{Yang}. Up to scaling,
	the three symmetric models are $S^4$, $\CP^2$ and $S^2\times S^2$. Only the product has flat
	two-planes, and only on the product are both components of the Weyl
	tensor nonzero. We show that a single pointwise bound on the sum of
	their norms characterizes these three metrics up to scaling and
	passage to the universal cover.
	
	Let $(M^4,g)$ be an oriented Einstein four-manifold. With respect
	to the Hodge decomposition $\Lambda^2=\Lambda^+\oplus\Lambda^-$,
	the curvature operator takes the form
	\[
	\mathcal R=
	\left(\frac{\scal}{12}\Id+W^+\right)\oplus
	\left(\frac{\scal}{12}\Id+W^-\right).
	\]
	We regard $W^\pm$ as trace-free symmetric endomorphisms of the
	rank-three bundles $\Lambda^\pm$ and use their Hilbert--Schmidt norms.
	Thus
	\[
	|W^\pm|^2=\tr((W^\pm)^2),\qquad
	|W_{\mathrm{ten}}|^2=4\bigl(|W^+|^2+|W^-|^2\bigr),
	\]
	where $W_{\mathrm{ten}}$ is the Weyl tensor viewed as a covariant
	four-tensor. Reversing the orientation interchanges $W^+$ and $W^-$,
	so the function $|W^+|+|W^-|$ is defined on every Einstein
	four-manifold.
	
	Gursky and LeBrun \cite[Lemma~1]{GL} proved that nonnegative sectional
	curvature implies
	\[
	|W^+|+|W^-|\le \frac{\scal}{\sqrt6}.
	\]
	They used this estimate to bound the signature in terms of the
	Euler characteristic and to characterize the Fubini--Study metric
	when the intersection form is positive definite and $b_2>0$.
	Cao and Tran \cite[Proposition~2.2]{CT} proved that the bound
	\[
	|W^+|+|W^-|\le \frac{3\scal}{4\sqrt6}
	\]
	on a complete Einstein four-manifold of positive scalar curvature
	forces the universal cover to be round or Fubini--Study. Our main
	result shows that the Gursky--LeBrun estimate suffices for
	local symmetry. The only additional model is the product of two
	round spheres.
	
	\begin{theorem}[Weyl pinching]\label{weyl}
		Let $(M^4,g)$ be a complete connected Einstein manifold of
		positive scalar curvature. Suppose that at every point of $M$,
		\begin{equation}\label{wp}
			|W^+|+|W^-|\le\frac{\scal}{\sqrt6}.
		\end{equation}
		Then $\nabla R=0$. After rescaling to $\Ric=3g$, the universal
		Riemannian cover is isometric to one of the following spaces.
		\[
		S^4(1),\qquad (\CP^2,g_{\mathrm{FS}}),\qquad S^2(3)\times S^2(3).
		\]
		The product occurs if and only if neither Weyl component vanishes
		identically on the oriented universal cover.
	\end{theorem}
	
	Here $S^m(k)$ denotes the round sphere of sectional curvature $k$,
	and $g_{\mathrm{FS}}$ is normalized by
	$\Ric(g_{\mathrm{FS}})=3g_{\mathrm{FS}}$. The unordered pairs
	$\{|W^+|,|W^-|\}$ on the three models are, respectively,
	\[
	\{0,0\},\qquad \{0,\sqrt6\},\qquad \{\sqrt6,\sqrt6\}.
	\]
	Consequently, under the hypotheses of Theorem~\ref{weyl}, equality
	in \eqref{wp} at a single point characterizes the product on the
	universal cover. Di Cerbo \cite[Proposition~3.2]{DiCerbo} obtained
	the product conclusion under nonnegative sectional curvature and
	equality everywhere in \eqref{wp}.
	
	Theorem~\ref{weyl} recovers the classification under nonnegative
	sectional curvature. One line of work on this problem imposes
	quantitative bounds on the sectional curvature. Yang \cite{Yang}
	proved rigidity under a positive lower bound relative to the Einstein
	constant. Ribeiro \cite{Ribeiro} and Cui and Sun \cite{CS} obtained
	pinching conditions involving the first positive eigenvalue of the
	Laplacian. 	Cao and Tran \cite{CT,CT22} obtained the spherical and projective
	models under the successive upper bounds. A different approach imposes topological restrictions.
	For closed oriented Einstein four-manifolds of positive sectional
	curvature, Cheng \cite{Cheng} treated the case $\chi(M)\le3$, and
	Gursky and Malchiodi \cite{GM} treated the case
	$2\chi(M)-3|\tau(M)|\le4$. The Opan AI's preprints \cite{Positive,Zero}
	treat positive sectional curvature and the case of nonnegative
	sectional curvature with a flat two-plane, respectively. Together
	they give the classification stated in \cite[Corollary~1.2]{Zero}.
	
	\subsection{The curvature operator of the second kind}
	Following Nishikawa \cite{Nishikawa}, we consider the curvature
	operator of the second kind on the bundle $S^2_0T^*M$ of trace-free
	symmetric two-tensors. For an Einstein metric its action in an
	orthonormal frame is
	\[
	(\mathring R h)_{ab}=\sum_{c,d=1}^4 R_{acdb}h_{cd}.
	\]
	We say that $\mathring R$ is $k$-nonnegative if the sum of its $k$
	smallest eigenvalues, counted with multiplicity, is nonnegative at
	every point.
	
	Micallef and Wang \cite{MW} proved that a closed Einstein
	four-manifold with nonnegative isotropic curvature is locally
	symmetric. Brendle \cite{Brendle} extended this result to higher
	dimensions. Li \cite[Theorem~1.5]{Li45} showed that the isotropic
	curvature is nonnegative if the sum of the four smallest eigenvalues
	of $\mathring R$ plus half the fifth is nonnegative. In dimension
	four, Cao, Gursky and Tran \cite[Theorem~1.9]{CGT} classified compact
	simply connected Einstein manifolds with five-nonnegative
	$\mathring R$, obtaining the round sphere and the Fubini--Study
	metric on $\CP^2$, up to scaling.
	
	On $S^2(3)\times S^2(3)$ the eigenvalues of $\mathring R$ are
	\[
	-3,\quad 0,\quad 0,\quad 0,\quad 0,\quad 3,\quad 3,\quad 3,\quad 3.
	\]
	Thus the sum of the five smallest eigenvalues is negative and the
	sum of the six smallest is zero. Cao, Gursky and Tran
	\cite{CGT} asked whether six-nonnegativity together with
	failure of five-nonnegativity characterizes the product among
	Einstein four-manifolds.
	
	For closed nonflat K\"ahler surfaces, Li \cite[Theorem~1.4]{Li}
	proved that six-nonnegativity implies that the surface is
	biholomorphic to $\CP^2$ or isometrically covered by the product of
	two equal round spheres. For a Riemannian product of two surfaces,
	Li \cite{LiProduct} showed that six-nonnegativity forces both factors
	to have the same constant nonnegative curvature. The following
	corollary answers the question of Cao, Gursky and Tran up to scaling
	and passage to the universal cover.
	
	\begin{corollary}\label{secondkind}
		A complete connected Einstein four-manifold has six-nonnegative
		curvature operator of the second kind if and only if it is flat or
		its universal Riemannian cover is homothetic to one of the three
		models in Theorem~\ref{weyl}. Among the nonflat manifolds satisfying
		this condition, failure of five-nonnegativity at some point
		characterizes the product on the universal cover.
	\end{corollary}
\begin{remark}
	By the same argument, one \cite{FLW^+} obtains the analogous classification in the four-dimensional Einstein case under the assumption of a 4-nonnegative curvature operator.
\end{remark}
		
	
	Fu and Lu \cite[Theorem~D]{FL} obtained the same classification
	for compact Einstein four-manifolds assuming that the sum of the three
	smallest eigenvalues of $\mathring R$ is at least
	$-\tfrac13\tr\mathring R$. This condition also implies \eqref{wp}. For more the corresponding
	result, see \cite{CL,FLW}.
	
	\subsection{Volume bounds}
	The Chern--Gauss--Bonnet formula expresses the volume of a positive
	Einstein four-manifold in terms of its Euler characteristic, scalar
	curvature and total Weyl energy. On the three models above the ratio
	$\scal^2\Vol(M)/(\pi^2\chi(M))$ takes the values $192$, $96$ and
	$64$, respectively. The ratio is invariant under rescaling and
	finite coverings.
	
	\begin{corollary}[Volume bounds]\label{volumeconcl}
		Under the hypotheses of Theorem~\ref{weyl} or in the nonflat case
		of Corollary~\ref{secondkind},
		\begin{equation}\label{volmain}
			64\pi^2\chi(M)\le\scal^2\Vol(M)\le192\pi^2\chi(M).
		\end{equation}
		Equality on the left holds exactly when the universal cover is the
		product of two equal round spheres, and equality on the right
		exactly when the universal cover is round.
	\end{corollary}
	
	\subsection{Outline of the proof}
	By Bonnet--Myers the universal Riemannian cover is compact. We
	orient it, denote it again by $M$ and normalize $\Ric=3g$.
	If either Weyl component vanishes identically, Hitchin's theorem
	\cite{Hitchin} gives the first two models. Suppose that both
	components are nontrivial. The energy estimate of Gursky and
	LeBrun \cite[Theorem~1]{GL} gives
	\[
	\int_M|W^\pm|^2\,dV\ge6\Vol(M)
	\]
	for each sign, with equality precisely when the corresponding
	component is parallel.
	
	Thus the upper bound $12\Vol(M)$ for the sum of the energies in
	Fu's criterion \cite[Corollary~1.8]{Fu} would suffice. Squaring
	\eqref{wp} gives the upper bound $24\Vol(M)$. To see where the
	factor of two enters, we write the sum of the squares in terms of
	the sum and the difference of the norms. This gives
	\[
	0\le\int_M\bigl(|W^+|^2+|W^-|^2\bigr)\,dV-12\Vol(M)
	\le\frac12\int_M\bigl(|W^+|-|W^-|\bigr)^2\,dV .
	\]
	It is therefore natural to seek an estimate for the difference
	$|W^+|-|W^-|$.
	
	We first prove that the two energies are equal. By the Hirzebruch
	signature formula \cite{Gilkey,GL}, this is equivalent to
	$\tau(M)=0$. Under nonnegative sectional curvature, Gursky and
	LeBrun \cite[Theorem~B]{GL} obtained
	$\tfrac{15}{4}|\tau(M)|<\chi(M)\le9$ when both Weyl components
	are nontrivial. Using the weighted variance estimate in
	Section~\ref{algebra}, we bound the first positive eigenvalue of
	$-\Delta$ from below in terms of $\chi(M)/\Vol(M)$. Applying this
	estimate to $|W^\pm|^{1/3}$ gives
	$5|\tau(M)|<\chi(M)$ in Section~\ref{specsect}. Volume comparison
	gives $\chi(M)<10$. If the signature is nonzero, we may choose the
	orientation so that
	\[
	(\chi(M),\tau(M))=(7,1)\quad\text{or}\quad(9,1).
	\]
	In both cases $b_2^-(M)\ge2$. In Section~\ref{balanceSec} we choose
	a pair of harmonic anti-self-dual two-forms and prove a refined
	Kato inequality involving the trace-free part of their normalized
	Gram matrix. The resulting estimate excludes both cases.
	
	It remains to pass from equality of the energies to parallelism
	(Proposition~\ref{parallel}). The signature identity now gives
	\[
	\int_M\bigl(|W^+|+|W^-|\bigr)\bigl(|W^+|-|W^-|\bigr)\,dV=0.
	\]
	This weighted mean-zero identity allows us to apply the variance
	estimate to $|W^+|-|W^-|$ as in Corollary~\ref{normdiff}.
	We combine it with a weighted Hessian identity, adapting the method
	of \cite[\S\S5--6]{Zero}. By Lemma~\ref{oplemma}, the pinching
	condition \eqref{wp} implies that
	\[
	\left(4-\frac{2|W^\pm|}{\sqrt6}\right)\Id-W^\mp \ge 0
	\]
	as a quadratic form on the two derivative indices of $\nabla^2W^\pm$.
	Differentiating the weight introduces terms involving the first
	derivatives of the Weyl norms. We add two divergences involving
	the norms and the normalized cubic traces so that we can estimate
	these terms by comparison with Weyl endomorphisms having a repeated
	eigenvalue.
	
	Sections~\ref{square}--\ref{estimates} organize the resulting
	expression by degree in $\nabla W^+$ and $\nabla W^-$. Integration
	by parts gives a nonnegative integral. A pointwise completion of
	the square bounds the same integral from above by
	\[
	-\frac{1}{400000}\int_M
	\bigl(|\nabla W^+|^2+|\nabla W^-|^2\bigr)^2\,dV .
	\]
	Thus both Weyl components are parallel. Section~\ref{end} obtains
	the product splitting from their parallel eigenlines and proves
	the volume bounds. Appendix~\ref{check} verifies the polynomial
	inequalities used in the square completion by exact rational
	arithmetic in the Bernstein basis.

	\section*{AI use declaration}
	
	We made extensive use of ChatGPT (GPT-6.3) in developing the
	proof of the Weyl pinching theorem and preparing this manuscript.
	We guided ChatGPT in exploring proof strategies, drafting
	preliminary arguments, and testing intermediate estimates.
	
	In particular, ChatGPT helped us refine the argument for the
	vanishing of the signature using a pair of harmonic two-forms
	and adapt the weighted Hessian method of \cite{Zero} to the
	pinching condition $|W^+|+|W^-|\le \scal/\sqrt{6}$.
	It also helped us construct the auxiliary polynomials, derive
	the pointwise estimates, and write the code used to verify
	the polynomial inequalities in Appendix~\ref{check}.
	
	We also used ChatGPT to simplify and reorganize the proofs
	and to edit the text. We take full responsibility
	for the content of the manuscript, including the correctness
	of the mathematical arguments and the accompanying code.
	\section{Weyl identities and basic estimates}\label{algebra}
	Throughout the argument on the oriented cover, $M$ is closed and connected.
	We rescale the metric so that the hypotheses become
	\begin{equation}\label{triangle}
		\Ric=3g,\qquad |W^+|+|W^-|\le2\sqrt6 .
	\end{equation}
	The volume element is $dV$. We use $\Delta=\tr_g\nabla^2$, with
	$\nabla^2_{X,Y}=\nabla_X\nabla_Y-\nabla_{\nabla_XY}$, and identify vectors
	and covectors by $g$. In an orthonormal tangent frame $E_a$ with
	dual coframe $e^a$, write $\nabla_a=\nabla_{E_a}$. Our signs are
	\[
	R_{abab}=K(E_a,E_b)\quad(a\ne b),\qquad
	((\nabla^2_{a,b}-\nabla^2_{b,a})\alpha)_c=\sum_d R_{abcd}\alpha_d
	\]
	for a one-form $\alpha$. We denote this curvature commutator by
	$[\nabla_a,\nabla_b]$. In a frame normal at the point of calculation
	it is the ordinary commutator of the two covariant derivatives.
	
	\subsection{The two kinds of indices}\label{indices}
	The Hodge operator on two-forms is defined by
	$\alpha\wedge *\beta=\langle\alpha,\beta\rangle\,dV$, where
	\[
	\langle\alpha,\beta\rangle=\tfrac12\sum_{a,b=1}^4\alpha_{ab}\beta_{ab},
	\qquad \alpha_{ab}=\alpha(E_a,E_b).
	\]
	Since $*^2=\Id$, the two eigenspaces $\Lambda^\pm=\ker(*\mp\Id)$
	are orthogonal. The projection of $\alpha$ onto either one is
	$(\alpha\pm *\alpha)/2$. For a positive coframe, put $e^{ab}=e^a\wedge e^b$.
	The identities $*e^{12}=e^{34}$, $*e^{13}=-e^{24}$ and $*e^{14}=e^{23}$
	give orthonormal frames
	\begin{equation}\label{coframes}
		\begin{aligned}
			\sqrt2\,(\eta_1^+,\eta_2^+,\eta_3^+)
			&=(e^{12}+e^{34},\,e^{13}-e^{24},\,e^{14}+e^{23}),\\
			\sqrt2\,(\eta_1^-,\eta_2^-,\eta_3^-)
			&=(e^{12}-e^{34},\,e^{13}+e^{24},\,e^{23}-e^{14}).
		\end{aligned}
	\end{equation}
	Both bundles have rank three and are preserved by $\nabla$.
	
	Throughout the article $W^\pm$ acts on two-forms. In the Einstein case
	its definition is
	\[
	W^\pm:\Lambda^\pm_p\longrightarrow\Lambda^\pm_p,\qquad
	\alpha\longmapsto\mathcal R\alpha-\tfrac{\scal}{12}\alpha .
	\]
	This is a self-adjoint trace-free endomorphism. 
	In expressions involving $W^\pm$, $a,b,c,d$ refer to tangent directions
	from $1$ to $4$, while $i,j,k$ refer to the basis of $\Lambda^\pm$
	from $1$ to $3$. Specifically,
	\begin{equation}\label{dictionary}
		\begin{aligned}
			W^\pm_{ij}
			&=\langle W^\pm\eta_j^\pm,\eta_i^\pm\rangle
			=\tfrac14\sum_{a,b,c,d}W^\pm_{abcd}
			(\eta_i^\pm)_{ab}(\eta_j^\pm)_{cd},\\
			W^\pm_{abcd}
			&=\sum_{i,j=1}^3W^\pm_{ij}(\eta_i^\pm)_{ab}(\eta_j^\pm)_{cd}.
		\end{aligned}
	\end{equation}

	For any local section $\alpha$ of $\Lambda^\pm$ the induced connection
	on endomorphisms is defined by
	\[
	(\nabla_XW^\pm)\alpha=\nabla_X(W^\pm\alpha)-W^\pm(\nabla_X\alpha).
	\]
	For fixed $i,j$ the entry $(\nabla W^\pm)_{ij}$ is a 1-form on $M$.
	In the moving frame with connection matrix
	$\Gamma_{ij}(X)=\langle\nabla_X\eta_j^\pm,\eta_i^\pm\rangle$ it satisfies
	\begin{equation}\label{matrixder}
		\begin{aligned}
			(\nabla W^\pm)_{ij}(X)
			&=\langle(\nabla_XW^\pm)\eta_j^\pm,\eta_i^\pm\rangle\\
			&=X(W^\pm_{ij})+\sum_k\Gamma_{ik}(X)W^\pm_{kj}
			-\sum_k W^\pm_{ik}\Gamma_{kj}(X).
		\end{aligned}
	\end{equation}
	The first sum comes from differentiating the output basis in
	$W^\pm\eta_j^\pm=\sum_kW^\pm_{kj}\eta_k^\pm$ and the second from the
	input basis. 
	One may choose an eigenbasis
	at $p$ and extend it by parallel transport along radial geodesics.
	In this frame, differentiating \eqref{dictionary} at $p$ gives
	\[
	(\nabla_{E_a} W^\pm)_{bcde}
	=\sum_{i,j}(\nabla W^\pm)_{ij}(E_a)(\eta_i^\pm)_{bc}(\eta_j^\pm)_{de}.
	\]
	This explains the invariant formulas
	\[
	|\nabla W^\pm|^2=\sum_{i,j}|(\nabla W^\pm)_{ij}|^2,\qquad
	\nabla_X|W^\pm|^2=2\sum_{i,j}W^\pm_{ij}(\nabla W^\pm)_{ij}(X).
	\]
	
	\subsection{Complex structures and the differential Bianchi identity}\label{project}
	To a two-form $\eta_i^+$ associate the unique skew endomorphism $I_i$
	of $T_pM$ specified by the first equation below. Its action on covectors
	is induced by the metric.
	\[
	g(I_iX,Y)=\sqrt2\,\eta_i^+(X,Y),\qquad
	(I_i\alpha)(Y)=g(I_i\alpha^\sharp,Y)=-\alpha(I_iY).
	\]
	Define $J_i$ by the same rule with $\eta_i^-$.
	By Derdzi\'nski \cite[Lemma~2]{Derdzinski}, the two triples of
	orthogonal complex structures commute with one another. In our
	orientation of the triples, $I_iJ_j=J_jI_i$ and
	\begin{equation}\label{quaternion}
		I_iI_j=-\delta_{ij}\Id+\sum_k\epsilon_{ijk}I_k,\qquad
		J_iJ_j=-\delta_{ij}\Id+\sum_k\epsilon_{ijk}J_k ,
	\end{equation}
	where $\epsilon_{123}=1$ and $\epsilon$ is alternating.
	Derdzi\'nski uses forms of length $\sqrt2$, corresponding to
	$\sqrt2\,\eta_i^\pm$ here. Given an ordered eigenbasis, choose the
	sign of the third eigenform so that the basis has the same orientation
	as \eqref{coframes}. This leaves the eigenvalues in their prescribed
	order and ensures $I_1 I_2=I_3$ and $J_1 J_2=J_3$.
	
	\begin{lemma}[Bianchi identity in a normal frame]\label{framediv}
		For each $j$ the covariant derivatives satisfy
		\begin{equation}\label{bianchi}
			\sum_i I_i(\nabla W^+)_{ij}=0,\qquad
			(\nabla W^+)_{hj}=\sum_{i,k}\epsilon_{hik} I_k(\nabla W^+)_{ij}.
		\end{equation}
		In particular, symmetry of the matrix yields, for cyclic $(i,j,k)$,
		\begin{equation}\label{cyclic}
			(\nabla W^+)_{ii}=I_k(\nabla W^+)_{ij}-I_j(\nabla W^+)_{ki}.
		\end{equation}
		The equations for $W^-$ use the triple $J_i$.
	\end{lemma}
	\begin{proof}
		The contracted Bianchi identity for an Einstein metric gives
		$\sum_a\nabla_aW^\pm_{abcd}=0$. The eigenframe version appears in
		\cite[(32)--(34)]{Derdzinski}. To allow arbitrary eigenvalue
		multiplicities, expand by \eqref{dictionary} in a frame normal
		at $p$. For $W^+$ this gives
		\begin{align*}
			0&=\sum_{a,i,j}(\nabla W^+)_{ij}(E_a)(\eta_i^+)_{ab}(\eta_j^+)_{cd}\\
			&=\tfrac1{\sqrt2}\sum_j\left(\sum_i I_i(\nabla W^+)_{ij}\right)(E_b)
			(\eta_j^+)_{cd}.
		\end{align*}
		Here $\sqrt2\sum_a\alpha(E_a)(\eta_i^+)_{ab}=(I_i\alpha)(E_b)$.
		This gives $\sum_i I_i(\nabla W^+)_{ij}=0$.
		Apply $I_h$ on the left and use \eqref{quaternion} gives $(\nabla W^+)_{hj}=\sum_{i,k}\epsilon_{hik} I_k(\nabla W^+)_{ij}$.
	 Setting $h=j$ using symmetry
		gives \eqref{cyclic}. The argument for $\Lambda^-$ uses $J_i$.
	\end{proof}
	
	\subsection{Classical curvature formulas}
	\begin{proposition}[Characteristic numbers and the Weyl equations]\label{classical}
		For $\Ric=3g$, the characteristic numbers are
		\begin{equation}\label{cw}
			\begin{aligned}
				8\pi^2\chi(M)&=6\Vol(M)+\int_M(|W^+|^2+|W^-|^2)\,dV,\\
				12\pi^2\tau(M)&=\int_M(|W^+|^2-|W^-|^2)\,dV.
			\end{aligned}
		\end{equation}
		The Weyl endomorphisms and their norms satisfy
		\begin{equation}\label{weq}
			\Delta W^\pm=6W^\pm-6(W^\pm)^2+2|W^\pm|^2\Id .
		\end{equation}
		\begin{equation}\label{normlap}
			\tfrac12\Delta|W^\pm|^2=|\nabla W^\pm|^2
			+6|W^\pm|^2-6\tr((W^\pm)^3).
		\end{equation}
		The refined Kato inequality holds almost everywhere on $M$,
		\begin{equation}\label{kato}
			\bigl|\nabla |W^\pm|\bigr|^2\le\tfrac35|\nabla W^\pm|^2 .
		\end{equation}
	\end{proposition}
	Equations \eqref{cw} follows from Gauss-Bonnet and Signature formula with $\scal=12$.
	For \eqref{weq} we use Derdzi\'nski's formula \cite{Derdzinski} in
	the endomorphism form of LeBrun \cite[(9)]{LeBrun}, with conformal
	factor one and $\nabla^*\nabla=-\Delta$. Equations \eqref{normlap}
	and \eqref{kato} are \cite[proof of Lemma~4, (12) and (11)]{GL},
	respectively, after reversing the Laplacian sign and using
	$\tr((W^\pm)^3)=3\det W^\pm$.
	
	For the harmonic forms in Section~\ref{balanceSec} we use the
	Weitzenb\"ock formula \cite[(7)]{LeBrun} with reversed orientation.
	On any oriented Riemannian four-manifold, for an anti-self-dual
	two-form $\alpha$ and the formal adjoint $\delta$ of exterior
	differentiation,
	\begin{equation}\label{hodgeasd}
		(d\delta+\delta d)\alpha=-\Delta\alpha+\tfrac{\scal}3\alpha-2W^-\alpha .
	\end{equation}
	For a harmonic two-form the left side vanishes, then
	$\tfrac12\Delta|\alpha|^2=|\nabla\alpha|^2+(\scal/3)|\alpha|^2
	-2\langle W^-\alpha,\alpha\rangle$. Orientation reversal gives
	the formula on $\Lambda^+$.
		\subsection{Weighted variance and the difference of the norms}
	We give the argument for the weight of \cite[Proposition~3.1]{Zero}
	under the pinching assumption \eqref{triangle}.
	
	\begin{proposition}[Weighted variance]\label{varianceprop}
		For any smooth function $\varphi$ we have
		\begin{equation}\label{hessspec}
			\int_M\left(4+\frac{|W^+|^2+|W^-|^2}{6}\right)|\nabla\varphi|^2\,dV
			\le\int_M(\Delta\varphi)^2\,dV .
		\end{equation}
		Moreover, every $\varphi\in H^1(M)$ satisfies
		\begin{equation}\label{var}
			\begin{aligned}
				&\Vol(M)\int_M\varphi^2\,dV-\left(\int_M\varphi\,dV\right)^2\\
				&\qquad\le\Vol(M)\int_M\frac{6|\nabla\varphi|^2}
				{24+|W^+|^2+|W^-|^2}\,dV .
			\end{aligned}
		\end{equation}
	\end{proposition}
	\begin{proof}
		Let $\varphi$ be smooth. We first prove the curvature identity that
		will supply the weight. With repeated tangent indices summed,
		\begin{align*}
			&\int_M W_{acbd}(\nabla^2_{a,b}\varphi)
			(\nabla^2_{c,d}\varphi)\,dV\\
			&\quad=-\int_M W_{acbd}(\nabla_b\varphi)
			(\nabla^2_{a,c}\nabla\varphi)_d\,dV\\
			&\quad=-\tfrac12\int_M W_{acbd}R_{acde}
			(\nabla_b\varphi)(\nabla_e\varphi)\,dV\\
			&\quad=\tfrac12\int_M(|W^+|^2+|W^-|^2)|\nabla\varphi|^2\,dV .
		\end{align*}
		
		Since $W$ is tracefree, we have
		\[W_{acbd}(\nabla^2_{a,b}\varphi)
		(\nabla^2_{c,d}\varphi)=W_{acbd}(\nabla^2_{a,b}\varphi-\frac14\Delta\varphi g_{ab})
		(\nabla^2_{c,d}\varphi-\frac14\Delta\varphi g_{cd}),\]
		this together with Lemma~\ref{oplemma} yields
		\begin{align*}
			\int_M(|W^+|^2+|W^-|^2)|\nabla\varphi|^2\,dV\le 8 \int_M |\nabla^2\varphi-\frac{\Delta\varphi}{4}g|^2\,dV.
		\end{align*}
		
		On a closed manifold with $\Ric=3g$, the classical Bochner
		formula gives
		\begin{equation}\label{bochnerfun}
			\int_M|\nabla^2\varphi|^2\,dV
			=\int_M(\Delta\varphi)^2\,dV-3\int_M|\nabla\varphi|^2\,dV .
		\end{equation}
		Thus
		\begin{align*}
			\int_M\left(4+\frac{|W^+|^2+|W^-|^2}{6}\right)|\nabla\varphi|^2\,dV
			&\le4\int_M|\nabla\varphi|^2\,dV+\frac43 \int_M |\nabla^2\varphi-\frac{\Delta\varphi}{4}g|^2\,dV\\
			&=\frac43[\int_M(\Delta\varphi)^2\,dV-\int_M|\nabla^2\varphi|^2\,dV]+\frac43[\int_M |\nabla^2\varphi|^2-\frac{(\Delta\varphi)^2}{4}\,dV]\\
			&=\int_M(\Delta\varphi)^2\,dV.
		\end{align*}
		For the passage to \eqref{var} we use the duality argument of
		\cite[proof of Theorem~3.1]{KM} with the weight in \eqref{hessspec}.
		For smooth $\varphi$ solve Poisson equation
		$\Delta\psi=\Vol(M)\varphi-\int_M\varphi\,dV$ we have
		
		\begin{align*}
			\int_M(\Delta\psi)^2\,dV
			=\Vol(M)\left[\Vol(M)\int_M\varphi^2\,dV
			-\left(\int_M\varphi\,dV\right)^2\right].
		\end{align*}
		By integration by parts,
		\[
		\begin{aligned}
			\int_M(\Delta\psi)^2\,dV={}&\int_M
			\left(
			\operatorname{Vol}(M)\varphi-\int_M\varphi\,dV
			\right)\Delta\psi\,dV\\
			={}&-\Vol(M)\int_M\langle\nabla\varphi,\nabla\psi\rangle\,dV.
		\end{aligned}
		\]
		Hence,
		\[\Vol(M)\int_M\varphi^2\,dV
		-\left(\int_M\varphi\,dV\right)^2=-\int_M\langle\nabla\varphi,\nabla\psi\rangle\,dV.\]
		The weighted Cauchy--Schwarz and
		\eqref{hessspec} give
		\[
		\left(\int_M\langle\nabla\varphi,\nabla\psi\rangle\,dV\right)^2
		\le\int_M\frac{6|\nabla\varphi|^2}{24+|W^+|^2+|W^-|^2}\,dV
		\int_M(\Delta\psi)^2\,dV .
		\]
		Cancel the common positive factor proves \eqref{var}.
	\end{proof}
	
	\begin{corollary}[The difference of the two norms]\label{normdiff}
		If the two Weyl energies are equal, then
		\begin{equation}\label{balanceineq}
			\begin{aligned}
				&\int_M\left(1-\frac{(2\sqrt6-|W^+|-|W^-|)^2}{24}\right)
				(|W^+|-|W^-|)^2\,dV\\
				&\qquad\le\int_M\frac{6|\nabla(|W^+|-|W^-|)|^2}
				{24+|W^+|^2+|W^-|^2}\,dV .
			\end{aligned}
		\end{equation}
	\end{corollary}
	\begin{proof}
		If the two Weyl energies are equal, the integral of
		$(|W^+|+|W^-|)(|W^+|-|W^-|)$ vanishes. Consequently
		\begin{align*}
			&\left(\int_M(|W^+|-|W^-|)\,dV\right)^2\\
			&=\frac1{24}\left(\int_M(2\sqrt6-|W^+|-|W^-|)
			(|W^+|-|W^-|)\,dV\right)^2\\
			&\le\frac{\Vol(M)}{24}\int_M(2\sqrt6-|W^+|-|W^-|)^2
			(|W^+|-|W^-|)^2\,dV .
		\end{align*}
		Use this upper bound in \eqref{var} for $\varphi=|W^+|-|W^-|$ to obtain \eqref{balanceineq}.
	\end{proof}
	\subsection{Algebraic identities and scalar differential formulas}
	Since $W^\pm$ is tracefree, the characteristic polynomial is therefore
	\[
	\lambda^3-\tfrac12|W^\pm|^2\lambda-\tfrac13\tr((W^\pm)^3).
	\]
	By Cayley--Hamilton theorem and the sharp determinant estimate in \cite[proof of Lemma~4]{GL} we have
	\begin{equation}\label{cubiclimit}
		\tr((W^\pm)^4)=\tfrac12|W^\pm|^4,\qquad
		3|\det W^\pm|=|\tr((W^\pm)^3)|\le |W^\pm|^3/\sqrt6 .
	\end{equation}
	Equality in the bound occurs precisely at a repeated eigenvalue.
	
	\begin{lemma}[Differential formulas in the matrix norm]\label{differential}
		The following identities hold, the second on the set
		$\{|W^\pm|>0\}$.
		\begin{equation}\label{diff}
			\begin{aligned}
				|\Delta W^\pm|^2&=36|W^\pm|^2-72\tr((W^\pm)^3)+6|W^\pm|^4,\\
				\Delta|W^\pm|&=6|W^\pm|-\frac{6\tr((W^\pm)^3)}{|W^\pm|}
				+\frac{|\nabla W^\pm|^2-\bigl|\nabla |W^\pm|\bigr|^2}{|W^\pm|},\\
				\Delta|\nabla W^\pm|^2&=2|\nabla^2W^\pm|^2+26|\nabla W^\pm|^2
				-40\sum_{\ell=1}^4\tr[W^\pm(\nabla_\ell W^\pm)^2],\\
				\Delta\tr((W^\pm)^3)&=18\tr((W^\pm)^3)-3|W^\pm|^4
				+6\sum_{\ell=1}^4\tr[W^\pm(\nabla_\ell W^\pm)^2].
			\end{aligned}
		\end{equation}
	\end{lemma}
	\begin{proof}
		The first line follows from \eqref{weq}. For the second line use
		$\tfrac12\Delta |W^\pm|^2=|W^\pm|\Delta|W^\pm|+
		|\nabla|W^\pm||^2$ in \eqref{normlap}.
		
		For the third line, the pointwise calculation in
		\cite[Theorem~1.1,Theorem~8.1]{CM} gives
	\[	
	\Delta|\nabla W^\pm|^2=2|\nabla^2W^\pm|^2+26|\nabla W^\pm|^2
		-5(W^\pm)_{abcd}(\nabla_tW^\pm)_{abef}
		(\nabla_tW^\pm)_{cdef},
		\]
		By \eqref{dictionary}
		\begin{align*}
			&\sum_{a,b,c,d,e,f,t}
			(W^\pm)_{abcd}(\nabla_tW^\pm)_{abef}
			(\nabla_tW^\pm)_{cdef}\\
			&\hspace{28mm}=8\sum_t\tr[W^\pm(\nabla_tW^\pm)^2].
		\end{align*}
		
		The last line is the invariant form of the determinant calculation
		in \cite[\S2, Step~2]{Wu}. Using $\tr((W^\pm)^3)=3\det W^\pm$ we have
		\begin{align*}
			\nabla_a\tr((W^\pm)^3)&=3\tr((W^\pm)^2\nabla_aW^\pm),\\
			\Delta\tr((W^\pm)^3)&=3\tr((W^\pm)^2\Delta W^\pm)
			+6\sum_a\tr[W^\pm(\nabla_aW^\pm)^2].
		\end{align*}
		Now apply \eqref{weq}and \eqref{cubiclimit} complete the proof.
	\end{proof}
	
	\begin{lemma}[Normalized cubic trace]\label{normcubic}
		Where $W^\pm\ne0$, the normalized trace satisfies
		\begingroup\small
		\begin{equation}\label{dz}
			\begin{aligned}
				\frac{|W^\pm|^2}6\Delta\!\left(\frac{\sqrt6\,\tr((W^\pm)^3)}{|W^\pm|^3}\right)
				&=-\frac{\sqrt6}2|W^\pm|^3\left(1-\frac{6\big(\tr((W^\pm)^3)\big)^2}{|W^\pm|^6}\right)\\
				&\quad+\frac{\sqrt6}{|W^\pm|}\sum_{\ell=1}^4\tr[W^\pm(\nabla_\ell W^\pm)^2]\\
				&\quad-\frac{\sqrt6\,\tr((W^\pm)^3)}{2|W^\pm|^3}
				\left(|\nabla W^\pm|^2+\bigl|\nabla |W^\pm|\bigr|^2\right)\\
				&\quad-|W^\pm|\left\langle \nabla |W^\pm|,\nabla \!\left(\frac{\sqrt6\,\tr((W^\pm)^3)}{|W^\pm|^3}\right)\right\rangle .
			\end{aligned}
		\end{equation}
		\endgroup
	\end{lemma}
	\begin{proof}
		The quantity here is $3\sqrt6$ times the normalized determinant
		used in \cite[\S2]{Wu}. Work where $W^\pm\ne0$. By the quotient rule,
		\begin{align*}
			\nabla\!\left(\frac{\sqrt6\,\tr((W^\pm)^3)}{|W^\pm|^3}\right)
			&=\frac{3\sqrt6\,\tr((W^\pm)^2\nabla W^\pm)}{|W^\pm|^3}
			-\frac{3\sqrt6\,\tr((W^\pm)^3)}{|W^\pm|^4}\nabla|W^\pm|.
		\end{align*}
		For the Laplacian, \eqref{diff} gives
		\begin{align*}
			\Delta |W^\pm|^3
			&=3|W^\pm|^2\Delta|W^\pm|+6|W^\pm|\big|\nabla|W^\pm|\big|^2\\
			&=18|W^\pm|^3-18|W^\pm|\tr((W^\pm)^3)\\
			&\qquad+3|W^\pm|\big(|\nabla W^\pm|^2+\big|\nabla|W^\pm|\big|^2\big)
		\end{align*}
		and
		\[\Delta\tr((W^\pm)^3)=18\tr((W^\pm)^3)-3|W^\pm|^4
		+6\sum_{\ell=1}^4\tr[W^\pm(\nabla_\ell W^\pm)^2].\]
		Apply the product rule 
			\begin{align*}
			\Delta \sqrt{6}\tr (W^\pm)^3
			&=2\left\langle \nabla |W^\pm|^3,\nabla \!\left(\frac{\sqrt6\,\tr((W^\pm)^3)}{|W^\pm|^3}\right)\right\rangle\\
			&\qquad+\frac{\sqrt6\,\tr((W^\pm)^3)}{|W^\pm|^3}\Delta|W^\pm|^3+|W^\pm|^3\Delta\frac{\sqrt6\,\tr((W^\pm)^3)}{|W^\pm|^3}.
		\end{align*}
		hence 
		\begin{align*}
			\frac{|W^\pm|^2}6\Delta\!\left(\frac{\sqrt6\,\tr((W^\pm)^3)}{|W^\pm|^3}\right)
			&=\frac{1}{6|W^\pm|}\Delta \sqrt{6}\tr (W^\pm)^3-|W^\pm|\left\langle \nabla |W^\pm|^3,\nabla \!\left(\frac{\sqrt6\,\tr((W^\pm)^3)}{|W^\pm|^3}\right)\right\rangle\\
			&-\frac{\sqrt6\,\tr((W^\pm)^3)}{6|W^\pm|^4}\Delta|W^\pm|^3.
		\end{align*}
		Substituting the expressions of $\Delta |W^\pm|^3$ and $\Delta\tr((W^\pm)^3)$ yields \eqref{dz}.
	\end{proof}

	For $\Ric=3g$ the definition and value of the Yamabe constant are
	\begin{equation}\label{yamabe}
		\mu([g])=\inf_{0\ne\varphi\in H^1(M)}
		\frac{\int_M(6|\nabla\varphi|^2+12\varphi^2)\,dV}
		{(\int_M|\varphi|^4\,dV)^{1/2}}
		=12\Vol(M)^{1/2}.
	\end{equation}
	Indeed \cite[Remark~2.3, (2-11)]{Fu} gives the lower bound
	$\mu([g])^2\ge144\Vol(M)$ and a constant test function gives
	the upper bound.
	
	\begin{proposition}[Fractional powers and the energy gap]\label{energyprop}
		For each sign, $|W^\pm|^{1/3}\in H^1(M)$ and
		\begin{equation}\label{fractional}
			\int_M\big|\nabla(|W^\pm|^{1/3})\big|^2\,dV
			\le2\int_M\left(\frac{|W^\pm|}{\sqrt6}-1\right)|W^\pm|^{2/3}\,dV .
		\end{equation}
		If $W^\pm\not\equiv0$, then
		\begin{equation}\label{gap}
			\int_M |W^\pm|^2\,dV\ge\frac{\mu([g])^2}{24}=6\Vol(M).
		\end{equation}
	\end{proposition}
	\begin{proof}
	For \eqref{fractional}, take the exponent $1/3$ in
	\cite[pp.~85--86, (2-5)--(2-6)]{Fu}. For \eqref{gap} use
	\cite[Theorem~1]{GL} in the Einstein case, or Gursky's estimate
	\cite{Gursky} as stated in \cite[Proposition~E]{Fu} with the
	same norm conversion.
	\end{proof}
	\begin{corollary}[Moment estimates]\label{momentcor}
		If neither component vanishes identically, then
		\begin{equation}\label{vars}
			\begin{aligned}
				12\Vol(M)&\le\int_M (|W^+|^2+|W^-|^2)\,dV\\
				&=8\pi^2\chi(M)-6\Vol(M)<24\Vol(M).
			\end{aligned}
		\end{equation}
		Under \eqref{triangle} one also has
		\begin{equation}\label{moments}
			\begin{aligned}
				\int_M\frac{|W^-|}{\sqrt6}\,dV
				&\le\Vol(M)-\frac{\pi^2\tau(M)}2,\\
				\int_M\frac{|W^-|^2}{6}\,dV
				&=\frac{\pi^2(2\chi(M)-3\tau(M))}{3}-\frac{\Vol(M)}2 .
			\end{aligned}
		\end{equation}
	\end{corollary}
	\begin{proof}
		If both components are nontrivial, \eqref{cw}, \eqref{gap} and
		the pointwise inequality
		$|W^+|^2+|W^-|^2\le(|W^+|+|W^-|)^2\le24$
		give the lower bound and the weak upper bound in \eqref{vars}.
		Equality at the upper endpoint would force the ordered pair of
		norms to take values in $\{(0,2\sqrt6),(2\sqrt6,0)\}$ everywhere.
		Connectedness would make this pair constant, forcing one block to vanish identically.
		
		The bound $|W^+|^2\le(2\sqrt6-|W^-|)^2$ gives
		$4|W^-|/\sqrt6\le4-(|W^+|^2-|W^-|^2)/6$.
		Integrate and use the signature formula. Then subtract the signature
		formula from the Euler formula to obtain the second identity in
		\eqref{moments}.
	\end{proof}
	
	\section{A spectral estimate and the signature}\label{specsect}
	
	Throughout this section $M$ is closed, connected and oriented, satisfies
	\eqref{triangle}, and has $W^+\not\equiv0$ and $W^-\not\equiv0$.
	We first estimate the spectral gap in terms of the Euler characteristic.
	The bounds in \eqref{moments} will then turn the spectral
	estimate into a restriction on the signature.
	
	\subsection{A lower bound for the first eigenvalue}
	\begin{lemma}\label{variancelemma}
		The first positive eigenvalue of $-\Delta$ satisfies
		\begin{equation}\label{lambda}
			\lambda_1(-\Delta)\Vol(M)>
			\tfrac76\Vol(M)+\tfrac{10}9\pi^2\chi(M).
		\end{equation}
	\end{lemma}
	\begin{proof}
		Choose a first eigenfunction $\varphi$ with $-\Delta\varphi=\lambda_1\varphi$ and
		$\int_M|\nabla\varphi|^2\,dV=1$. Then
		\[
		\int_M(\Delta\varphi)^2\,dV
		=-\lambda_1\int_M\varphi\Delta\varphi\,dV=\lambda_1 .
		\]
		It follows from \eqref{hessspec} that $\lambda_1\ge4$. The
		Bochner identity \eqref{bochnerfun} gives $\int_M|\nabla^2\varphi|^2\,dV=\lambda_1-3$.
		
		For any $u\in H^1(M)$ By Rayleigh inequality
		\[\lambda_1\int_M(u-\frac1{\Vol(M)}\int_Mu\,dV)^2\le\int_M|\nabla u|^2\,dV,\]
	   i.e.
		\begin{equation}\label{poincare}
			\lambda_1\left[\Vol(M)\int_M u^2\,dV-
			\left(\int_M u\,dV\right)^2\right]
			\le\Vol(M)\int_M|\nabla u|^2\,dV .
		\end{equation}
	   Since $|\nabla\varphi|$ is Lipschitz, we let $u=|\nabla\varphi|$ in \eqref{poincare}. At a point with $\nabla\varphi\ne0$ we have
		$\nabla_X|\nabla\varphi|=\nabla^2\varphi(X,\nabla\varphi)/|\nabla\varphi|$,
		Cauchy--Schwarz inequality gives
		$\big|\nabla|\nabla\varphi|\big|^2\le|\nabla^2\varphi|^2$.
		Combining this with \eqref{bochnerfun} gives
		\begin{align*}
			\lambda_1\left[\Vol(M)-\left(\int_M|\nabla\varphi|\,dV\right)^2\right]
			&\le\Vol(M)\int_M\big|\nabla|\nabla\varphi|\big|^2\,dV\\
			&\le(\lambda_1-3)\Vol(M).
		\end{align*}
		Thus $\left(\int_M|\nabla\varphi|\,dV\right)^2\ge3\Vol(M)/\lambda_1$.
		
		For the upper bound, Using weighed Cauchy--Schwarz inequality and \eqref{hessspec} yield
		\begin{align*}
			\left(\int_M|\nabla\varphi|\,dV\right)^2
			&\le\int_M\left(1+\frac{|W^+|^2+|W^-|^2}{6}\right)|\nabla\varphi|^2\,dV
			\int_M\frac{6\,dV}{6+|W^+|^2+|W^-|^2}\\
			&\le(\lambda_1-3)\int_M\frac{6\,dV}{6+|W^+|^2+|W^-|^2}.
		\end{align*}
		Since
		\begin{align*}
			1-\frac{|W^+|^2+|W^-|^2}{30}
			-\frac6{6+|W^+|^2+|W^-|^2}
			=\frac{(|W^+|^2+|W^-|^2)(24-|W^+|^2-|W^-|^2)}
			{30(6+|W^+|^2+|W^-|^2)}\ge0,
		\end{align*}
		we get
		\[\frac{3\Vol(M)}{\lambda_1}\le(\lambda_1-3)\left(\Vol(M)-\frac1{30}\int_M(|W^+|^2+|W^-|^2)\,dV.\right)\]
		Using \eqref{cw} gives
		\[
		\frac{3\Vol(M)}{\lambda_1(\lambda_1-3)}
		\le\Vol(M)-\frac1{30}\int_M(|W^+|^2+|W^-|^2)\,dV
		=\frac65\Vol(M)-\frac4{15}\pi^2\chi(M).
		\]
		Since $\lambda_1\ge4$, rearrange to obtain
		\[
		\frac76\Vol(M)+\frac{10}9\pi^2\chi(M)
		\le\left(\frac{37}6-\frac{25}{2\lambda_1(\lambda_1-3)}\right)\Vol(M)<\lambda_1\Vol(M).
		\]
	\end{proof}
	
	\subsection{A reciprocal estimate}
	The following lemma applies to the norm of a Weyl component and later
	to a pair of harmonic forms.
	\begin{lemma}\label{reciprocal}
		Let $b,c,d>0$ with $c+d>2b$. If $0\ne\varphi\in L^2(M)$ satisfies
		\[
		\Vol(M)\int_M\left(c+d-b\frac{|W^-|}{\sqrt6}\right)\varphi^2\,dV
		\le c\left(\int_M\varphi\,dV\right)^2 ,
		\]
		then
		\begin{equation}\label{recip}
			\begin{aligned}
				\frac{2d(c+d)(c+d-2b)}{cb}\Vol(M)
				&\le [2(c+d)-5b]\Vol(M)\\
				&\quad+\frac{\pi^2}3\big[4b\chi(M)-3(c+d)\tau(M)\big].
			\end{aligned}
		\end{equation}
	\end{lemma}
	\begin{proof}
		The weight is bounded below by $c+d-2b>0$. Cauchy--Schwarz gives
		\[
		\left(\int_M\varphi\,dV\right)^2
		\le\int_M\left(c+d-b\frac{|W^-|}{\sqrt6}\right)\varphi^2\,dV
		\int_M\frac{dV}{c+d-b|W^-|/\sqrt6}.
		\]
		The weighted integral of $\varphi^2$ is positive. Using the
		hypothesis to obtain
		\[
		\Vol(M)\le\int_M\frac{c}{c+d-b|W^-|/\sqrt6}\,dV .
		\]
		Notice that
		\[
		\frac c{c+d-b|W^-|/\sqrt6}
		=\frac c{c+d}+\frac{cb}{(c+d)^2}
		\left(\frac{|W^-|}{\sqrt6}+
		\frac{b|W^-|^2}{6(c+d-b|W^-|/\sqrt6)}\right)
		\]
		and
		$c+d-b|W^-|/\sqrt6\ge c+d-2b$. Integrating and using \eqref{moments} give
		\begin{align*}
			\frac{d(c+d)}{cb}\Vol(M)
			&\le\int_M\frac{|W^-|}{\sqrt6}\,dV+
			\frac b{c+d-2b}\int_M\frac{|W^-|^2}{6}\,dV\\
			&\le\Vol(M)-\frac{\pi^2\tau(M)}2\\
			&\quad+\frac b{c+d-2b}
			\left(\frac{\pi^2(2\chi(M)-3\tau(M))}3-\frac{\Vol(M)}2\right).
		\end{align*}
     This proves \eqref{recip}.
	\end{proof}
	
	\subsection{The signature inequality}
	By \eqref{vars},
	$18\Vol(M)\le8\pi^2\chi(M)<30\Vol(M)$, this shows, in view of
	\eqref{lambda}, that we can choose a Poincar\'e constant $\lambda$ with
	\begin{equation}\label{poincarechoice}
		\begin{aligned}
			\tfrac{11}3\Vol(M)&\le\tfrac76\Vol(M)+\tfrac{10}9\pi^2\chi(M)\\
			&<\lambda\Vol(M)<\min\{\lambda_1(-\Delta),16/3\}\Vol(M).
		\end{aligned}
	\end{equation}
	In particular $20\pi^2\chi(M)/3<(6\lambda-7)\Vol(M)$.
	
	\begin{proposition}\label{signaturebound}
		If neither Weyl component vanishes identically, then
		$5|\tau(M)|<\chi(M)$.
	\end{proposition}
	\begin{proof}
		Reverse orientation if necessary so that $\tau(M)\ge0$.
		Use \eqref{fractional} for $W^-$, in particular
		$|W^-|^{1/3}\in H^1(M)$ and
		\[
		\int_M\big|\nabla(|W^-|^{1/3})\big|^2\,dV
		\le2\int_M\left(\frac{|W^-|}{\sqrt6}-1\right)|W^-|^{2/3}\,dV .
		\]
		Apply \eqref{poincare} to $|W^-|^{1/3}$ with $\lambda$ in place of $\lambda_1$ and
		move the curvature term to the left. This yields
		\[
		\Vol(M)\int_M\left(\lambda+2-\frac{2|W^-|}{\sqrt6}\right)|W^-|^{2/3}\,dV
		\le\lambda\left(\int_M|W^-|^{1/3}\,dV\right)^2 .
		\]
		As $\lambda>2$ and $W^-\not\equiv0$, Lemma~\ref{reciprocal} applies
		with $(b,c,d)=(2,\lambda,2)$. We obtain
		\begin{align*}
			\frac{2(\lambda+2)(\lambda-2)}{\lambda}\Vol(M)
			&\le(2\lambda-6)\Vol(M)\\
			&\quad+\frac{\pi^2}3[8\chi(M)-3(\lambda+2)\tau(M)] .
		\end{align*}
		If $5\tau(M)\ge\chi(M)$, from above we have
		\begin{align*}
			\frac{6\lambda-8}{\lambda}\Vol(M)\le\frac{(34-3\lambda)\pi^2}{15}\chi(M).
		\end{align*}
	 This together with \eqref{poincarechoice} yields
		\begin{align*}
			(30\lambda-40)\Vol(M)
			&\le\lambda(34-3\lambda)\frac{\pi^2\chi(M)}3\\
			&<\frac{\lambda(34-3\lambda)(6\lambda-7)}{20}\Vol(M)\\
			&=\left(30\lambda-40-
			\frac{(16-3\lambda)(43\lambda-6\lambda^2-50)}{20}\right)\Vol(M).
		\end{align*}
		By \eqref{poincarechoice}, $11/3<\lambda<16/3$, hence $43\lambda-6\lambda^2-50>0$ and $16-3\lambda>0$. This contradiction proves the claim.
	\end{proof}
	
	\section{Harmonic two-forms and vanishing of the signature}\label{balanceSec}

 	Given two harmonic anti-self-dual forms $\omega,\eta$, define the
	bundle map over the identity by
	\begin{equation}\label{map}
		\begin{aligned}
			\Omega:M\times\mathbb R^2&\longrightarrow\Lambda^-T^*M,\\
			(p,(s,t))&\longmapsto s\omega_p+t\eta_p\in\Lambda^-T_p^*M .
		\end{aligned}
	\end{equation}
	The domain carries the product connection. For smooth functions $s,t$,
	\[
	(\nabla_X\Omega)(s,t)=\nabla_X(s\omega+t\eta)-\Omega(Xs,Xt)
	=s\nabla_X\omega+t\nabla_X\eta .
	\]
	In particular $|\nabla\Omega|^2=|\nabla\omega|^2+|\nabla\eta|^2$.
	Thus $\Omega_p$ is linear in $(s,t)$. The two forms may be linearly
	independent as global sections even if $\Omega_p$ has rank one or
	zero at some points. With the Euclidean metric on $\mathbb R^2$,
	\begin{align*}
		\Omega_p^*\xi&=(\langle\omega_p,\xi\rangle,\langle\eta_p,\xi\rangle),
		\qquad \xi\in\Lambda^-T_p^*M,\\
		\Omega_p\Omega_p^*\xi&=\langle\omega_p,\xi\rangle\omega_p+
		\langle\eta_p,\xi\rangle\eta_p,\\
		\Omega_p^*\Omega_p&=\begin{pmatrix}
			|\omega_p|^2&\langle\omega_p,\eta_p\rangle\\
			\langle\omega_p,\eta_p\rangle&|\eta_p|^2
		\end{pmatrix},\qquad
		|\Omega_p|^2=|\omega_p|^2+|\eta_p|^2 .
	\end{align*}
	The trace-free part of this last matrix determines the map
	$\mathbf z:M\to\overline{\mathbb D}\subset\mathbb R^2$ given by
	\begin{equation}\label{disk}
		\mathbf z(p)=
		\begin{cases}
			\displaystyle\frac{(|\omega_p|^2-|\eta_p|^2,\,2\langle\omega_p,\eta_p\rangle)}
			{|\omega_p|^2+|\eta_p|^2},&
			|\omega_p|^2+|\eta_p|^2>0,\\[5pt]
			(0,0),&\omega_p=\eta_p=0.
		\end{cases}
	\end{equation}
	Indeed, where $\Omega\ne0$,
	\[
	\frac{2\Omega^*\Omega}{|\Omega|^2}-\Id
	=\begin{pmatrix}\mathbf z_1&\mathbf z_2\\\mathbf z_2&-\mathbf z_1\end{pmatrix},
	\qquad 1-|\mathbf z|^2=\frac{4\det(\Omega^*\Omega)}{|\Omega|^4}\ge0 .
	\]
	The boundary circle corresponds to rank one. At rank two,
	$\mathbf z=0$ precisely when the columns are orthogonal and have the
	same length. The map used in Poincar\'e's inequality is
	$p\mapsto (|\omega_p|^2+|\eta_p|^2)^{1/4}\mathbf z(p)$.
	It vanishes continuously at common zeros even when $\mathbf z$
	itself has no continuous extension.
	For a constant $B\in O(2)$, replacing $\Omega$ by $\Omega B$ conjugates
	the displayed trace-free matrix by $B$. Its squared norm is
	$2|\mathbf z|^2$, so this conjugation induces a fixed orthogonal
	transformation on $\mathbb R^2$, acting also on the vector derivative.
	Where $\Omega\ne0$, the two test maps have derivatives
	\begin{align*}
		2|\Omega|^{3/2}\nabla_X(|\Omega|^{1/2})
		&=\langle\nabla_X\omega,\omega\rangle+\langle\nabla_X\eta,\eta\rangle,\\
		|\Omega|^{3/2}\nabla_X(|\Omega|^{1/2}\mathbf z)
		&=2\begin{pmatrix}
			\langle\nabla_X\omega,\omega\rangle-\langle\nabla_X\eta,\eta\rangle\\
			\langle\nabla_X\omega,\eta\rangle+\langle\omega,\nabla_X\eta\rangle
		\end{pmatrix}\\
		&\quad-\tfrac32|\Omega|\mathbf z\,\nabla_X|\Omega|.
	\end{align*}
	The last term comes from differentiating $|\Omega|^{-3/2}$, the
	factor multiplying the numerator in \eqref{disk} for the weighted map.
	
	\begin{lemma}\label{pair}
		If $b_2^-(M)\ge2$, one can choose linearly independent harmonic
		anti-self-dual forms $\omega,\eta$ such that the maps
		\eqref{map} and \eqref{disk} satisfy
		$|\Omega|^{1/2}\in H^1(M)$, $|\Omega|^{1/2}\mathbf z\in H^1(M,\mathbb R^2)$
		and
		\begin{equation}\label{pairenergy}
			\begin{gathered}
				\int_M|\Omega|^{1/2}\mathbf z\,dV=0,\\
				\frac14\int_M\left(7\big|\nabla(|\Omega|^{1/2})\big|^2+
				\big|\nabla(|\Omega|^{1/2}\mathbf z)\big|^2\right)\,dV\\
				\le\int_M\left(\frac2{\sqrt6}|W^-|\sqrt{1+3|\mathbf z|^2}
				-\frac{\scal}3\right)|\Omega|\,dV .
			\end{gathered}
		\end{equation}
	\end{lemma}
	\begin{proof}
		Start with any independent pair, which exists by Hodge theory.
		For a matrix $B\in\mathrm{SL}(2,\mathbb R)$ acts on $\mathbb{R}^2$ we have
		\[
		(\Omega B)_p(s,t)=(B_{11}s+B_{12}t)\omega_p+
		(B_{21}s+B_{22}t)\eta_p .
		\]
		Its columns are still independent harmonic forms. We have
		\[
		\int_M|\Omega B|^{1/2}\,dV
		\ge\|B\|_{\rm op}^{1/2}\min_{|\xi|=1}\int_M|\Omega\xi|^{1/2}\,dV .
		\]
		Indeed, evaluate $\Omega B$ on a unit vector where $B$ attains its
		operator norm. Linear independence and compactness of the unit circle
		give strict positivity of the minimum. The functional on the left is
		continuous. Each sublevel set is closed and bounded in the space of
		real $2$ by $2$ matrices and hence compact. 
		
		A minimum exists. Replace $\Omega$ by a minimizing pair.
		For each symmetric trace-free $2\times2$ matrix $B$,
		$\exp(tB)$ has determinant one. Differentiating the integral at the
		minimum, then let $B=\diag(1,-1)$ and
		$\left(\begin{smallmatrix}0&1\\1&0\end{smallmatrix}\right)$, this gives
		\[
		0=\left.\frac{d}{dt}\right|_{t=0}\int_M|\Omega\exp(tB)|^{1/2}\,dV
		=\frac12\int_M|\Omega|^{1/2}\mathbf z_j\,dV,\qquad j=1,2 ,
		\]
		respectively. This uses
		$\left.\frac{d}{dt}\right|_{0}|\Omega\exp(tB)|^2=2\tr(B\Omega^*\Omega)$.
		At a common zero the integrand vanishes for all $t$.
		For fixed $B$ and $|t|\le1$ the derivative of the integrand is bounded
		by a constant times $|\Omega|^{1/2}$. This proves the first identity
		in \eqref{pairenergy}.
		
		We claim that on $\{\Omega\ne0\}$,
		\begin{equation}\label{pairkato}
			|\nabla\Omega|^2-\big|\nabla|\Omega|\big|^2
			\ge\frac{|\Omega|}4\left(7\big|\nabla(|\Omega|^{1/2})\big|^2+
			\big|\nabla(|\Omega|^{1/2}\mathbf z)\big|^2\right).
		\end{equation}
		Both sides are homogeneous of degree two in the pair. Fix a point
		$p$ with $\Omega_p\ne0$ and rescale such that $|\Omega_p|=1$.
		A constant orthogonal change of the columns conjugates the Gram
		matrix and acts orthogonally on $\mathbf z$. Diagonalize the Gram matrix at
		$p$ in this way and extend a corresponding basis of $\Lambda^-$ to
		a local orthonormal frame $e_1,e_2,e_3$ parallel at $p$. We have
		\[
		\omega_p=\omega_1(p)e_1(p),\qquad
		\eta_p=\eta_2(p)e_2(p),\qquad \omega_1(p)^2+\eta_2(p)^2=1.
		\]
		When one column is zero, complete the frame arbitrarily and fix the
		sign of the last member as in Section~\ref{project}.
		Write $\omega=\sum_j\omega_j e_j$ and $\eta=\sum_j\eta_j e_j$
		near $p$. For tangent vectors $Y$ and an orthonormal tangent frame
		$E_k$, coclosedness gives at $p$
		\[
		0=(\delta\omega)(Y)=-\sum_{j,k}(\nabla_{E_k}\omega_j)e_j(E_k,Y)
		=-\tfrac1{\sqrt2}\sum_{j,k}(\nabla_{E_k}\omega_j)g(J_jE_k,Y)=-\tfrac1{\sqrt2}\sum_j(J_j\nabla\omega_j)(Y) .
		\]
		The same equation holds for $\eta$, since $\delta\eta=0$.
		Thus, at $p$,
		\[
		\begin{aligned}
			J_3\nabla\omega_3&=-J_1\nabla\omega_1-J_2\nabla\omega_2,\\
			J_3\nabla\eta_3&=-J_1\nabla\eta_1-J_2\nabla\eta_2.
		\end{aligned}
		\]
		Each $J_j$ is orthogonal. Taking squared norms gives
		\[
		\begin{aligned}
			|\nabla\omega_3|^2
			&=|\nabla\omega_1|^2+|\nabla\omega_2|^2
			+2\langle J_1\nabla\omega_1,J_2\nabla\omega_2\rangle,\\
			|\nabla\eta_3|^2
			&=|\nabla\eta_1|^2+|\nabla\eta_2|^2
			+2\langle J_1\nabla\eta_1,J_2\nabla\eta_2\rangle.
		\end{aligned}
		\]
		Substituting the two squared norms into
		$|\nabla\Omega|^2=\sum_{j=1}^3(|\nabla\omega_j|^2+|\nabla\eta_j|^2)$ we obtain
		\[
		\begin{aligned}
			\tfrac12|\nabla\Omega|^2
			&=\sum_{j=1}^2\bigl(|\nabla\omega_j|^2+|\nabla\eta_j|^2\bigr)\\
			&\quad+\langle J_1\nabla\omega_1,J_2\nabla\omega_2\rangle
			+\langle J_1\nabla\eta_1,J_2\nabla\eta_2\rangle .
		\end{aligned}
		\]
		
		We next compute the derivatives of the two test maps. The rescaling
		and the orthogonal change of columns were constant. They give
		\[
		|\Omega(p)|=1,\qquad
		\omega_2(p)=\omega_3(p)=\eta_1(p)=\eta_3(p)=0,
		\]
		We therefore differentiate the identities valid in a
		neighborhood of $p$ before substituting the values at $p$.
		By \eqref{map} and orthonormality of the frame,
		\[
		|\Omega|^2=\sum_{j=1}^3(\omega_j^2+\eta_j^2),\qquad
		|\Omega|\nabla|\Omega|
		=\sum_{j=1}^3(\omega_j\nabla\omega_j+\eta_j\nabla\eta_j).
		\]
		Evaluating at $p$ yields
		\[
		\nabla|\Omega|=\omega_1\nabla\omega_1+\eta_2\nabla\eta_2,
		\qquad
		\nabla(|\Omega|^{1/2})=\tfrac12\nabla|\Omega|.
		\]
		
		On the open set where $|\Omega|>0$, equation \eqref{disk} gives
		\[
		\begin{aligned}
			|\Omega|^{1/2}\mathbf z_1
			&=|\Omega|^{-3/2}\sum_{j=1}^3(\omega_j^2-\eta_j^2),\\
			|\Omega|^{1/2}\mathbf z_2
			&=2|\Omega|^{-3/2}\sum_{j=1}^3\omega_j\eta_j.
		\end{aligned}
		\]
		Using $\nabla(|\Omega|^{-3/2})
		=-\tfrac32|\Omega|^{-5/2}\nabla|\Omega|$ and the product rule, we find
		\[
		\begin{aligned}
			\nabla(|\Omega|^{1/2}\mathbf z_1)
			&=2|\Omega|^{-3/2}\sum_{j=1}^3
			(\omega_j\nabla\omega_j-\eta_j\nabla\eta_j)\\
			&\quad-\tfrac32|\Omega|^{-5/2}
			\left(\sum_{j=1}^3(\omega_j^2-\eta_j^2)\right)\nabla|\Omega|,\\
			\nabla(|\Omega|^{1/2}\mathbf z_2)
			&=2|\Omega|^{-3/2}\sum_{j=1}^3
			(\eta_j\nabla\omega_j+\omega_j\nabla\eta_j)\\
			&\quad-3|\Omega|^{-5/2}
			\left(\sum_{j=1}^3\omega_j\eta_j\right)\nabla|\Omega|.
		\end{aligned}
		\]
		At $p$ we have $\sum_{j=1}^3\omega_j\eta_j=0$, so the last term
		in the second identity vanishes. The derivative of this sum, however,
		is $\eta_2\nabla\omega_2+\omega_1\nabla\eta_1$ at $p$.
		Consequently, at $p$,
		\[
		\begin{aligned}
			\nabla(|\Omega|^{1/2}\mathbf z_1)
			&=2(\omega_1\nabla\omega_1-\eta_2\nabla\eta_2)
			-\tfrac32(\omega_1^2-\eta_2^2)\nabla|\Omega|,\\
			\nabla(|\Omega|^{1/2}\mathbf z_2)
			&=2(\eta_2\nabla\omega_2+\omega_1\nabla\eta_1).
		\end{aligned}
		\]
		To complete the squares, we use the same orthogonal transformation
		on two pairs of covectors. Since $\omega_1^2+\eta_2^2=1$ at $p$, we have
		\[
		\begin{pmatrix}
			\omega_1 & \eta_2\\
			\eta_2 & -\omega_1
		\end{pmatrix}
		\begin{pmatrix}
			\nabla\omega_1 & \nabla\omega_2\\
			\nabla\eta_2 & -\nabla\eta_1
		\end{pmatrix}
		=
		\begin{pmatrix}
			\nabla|\Omega| & \omega_1\nabla\omega_2-\eta_2\nabla\eta_1\\
			\eta_2\nabla\omega_1-\omega_1\nabla\eta_2 &
			\eta_2\nabla\omega_2+\omega_1\nabla\eta_1
		\end{pmatrix}.
		\]
		The sum of the squared norms of the four entries is therefore
		unchanged. In the following computation, the first equality follows
		from the skew-symmetry of $J_1^{\mathsf t}J_2$. The second follows
		because the orthogonal transformation above preserves the inner
		product of the two columns, with $J_1$ acting on the first column
		and $J_2$ on the second.
		\[
		\begin{aligned}
			&\langle J_1\nabla\omega_1,J_2\nabla\omega_2\rangle
			+\langle J_1\nabla\eta_1,J_2\nabla\eta_2\rangle\\
			&\quad=\langle J_1\nabla\omega_1,J_2\nabla\omega_2\rangle
			-\langle J_1\nabla\eta_2,J_2\nabla\eta_1\rangle\\
			&\quad=\big\langle J_1\nabla|\Omega|,
			J_2(\omega_1\nabla\omega_2-\eta_2\nabla\eta_1)\big\rangle\\
			&\qquad+\big\langle J_1(\eta_2\nabla\omega_1-\omega_1\nabla\eta_2),
			J_2(\eta_2\nabla\omega_2+\omega_1\nabla\eta_1)\big\rangle .
		\end{aligned}
		\]
		Substituting into the formula for $\tfrac12|\nabla\Omega|^2$
		and completing one square for each inner product, we obtain
		\[
		\begin{aligned}
			|\nabla\Omega|^2
			={}&2\left|J_2(\omega_1\nabla\omega_2-\eta_2\nabla\eta_1)
			+\tfrac12 J_1\nabla|\Omega|\right|^2\\
			&+\left|J_2(\eta_2\nabla\omega_2+\omega_1\nabla\eta_1)
			+J_1(\eta_2\nabla\omega_1-\omega_1\nabla\eta_2)\right|^2\\
			&+\tfrac32\big|\nabla|\Omega|\big|^2
			+|\eta_2\nabla\omega_1-\omega_1\nabla\eta_2|^2
			+|\eta_2\nabla\omega_2+\omega_1\nabla\eta_1|^2 .
		\end{aligned}
		\]
		The last term equals $\tfrac14|\nabla(|\Omega|^{1/2}\mathbf z_2)|^2$.
		Since $\nabla(|\Omega|^{1/2})=\tfrac12\nabla|\Omega|$, the difference between the
		two sides of \eqref{pairkato} is
			\begin{align}\label{pairenergy1}
			&|\nabla\Omega|^2-\big|\nabla|\Omega|\big|^2
			-\frac{|\Omega|}4\left(7\big|\nabla(|\Omega|^{1/2})\big|^2+
			\big|\nabla(|\Omega|^{1/2}\mathbf z)\big|^2\right)\nonumber\\
			&=\tfrac1{16}\big|\nabla|\Omega|\big|^2
			+|\eta_2\nabla\omega_1-\omega_1\nabla\eta_2|^2
			-\tfrac14\big|\nabla(|\Omega|^{1/2}\mathbf z_1)\big|^2+2\left|J_2(\omega_1\nabla\omega_2-\eta_2\nabla\eta_1)
			+\tfrac12 J_1\nabla|\Omega|\right|^2\nonumber\\
			&\qquad+\left|J_2(\eta_2\nabla\omega_2+\omega_1\nabla\eta_1)
			+J_1(\eta_2\nabla\omega_1-\omega_1\nabla\eta_2)\right|^2.
		\end{align}

		We use
		\[
		\begin{aligned}
			\omega_1\nabla\omega_1-\eta_2\nabla\eta_2
			={}&(\omega_1^2-\eta_2^2)\nabla|\Omega|\\
			&+2\omega_1\eta_2(\eta_2\nabla\omega_1-\omega_1\nabla\eta_2).
		\end{aligned}
		\]
		Substituting into the formula for $\nabla(|\Omega|^{1/2}\mathbf z_1)$ gives
		\[
		\tfrac12\nabla(|\Omega|^{1/2}\mathbf z_1)
		=\tfrac14(\omega_1^2-\eta_2^2)\nabla|\Omega|
		+2\omega_1\eta_2(\eta_2\nabla\omega_1-\omega_1\nabla\eta_2).
		\]
		Since $(\omega_1^2-\eta_2^2)^2+4\omega_1^2\eta_2^2=1$, the matrix
		\[
		\begin{pmatrix}
			\omega_1^2-\eta_2^2 & 2\omega_1\eta_2\\
			2\omega_1\eta_2 & -(\omega_1^2-\eta_2^2)
		\end{pmatrix}
		\]
		is orthogonal. Applying it to the pair of covectors
		$\tfrac14\nabla|\Omega|$ and
		$\eta_2\nabla\omega_1-\omega_1\nabla\eta_2$, we find that
		\[
		\begin{aligned}
			&\tfrac1{16}\big|\nabla|\Omega|\big|^2
			+|\eta_2\nabla\omega_1-\omega_1\nabla\eta_2|^2
			-\tfrac14\big|\nabla(|\Omega|^{1/2}\mathbf z_1)\big|^2\\
			&\quad=\left|\tfrac{\omega_1\eta_2}{2}\nabla|\Omega|
			-(\omega_1^2-\eta_2^2)(\eta_2\nabla\omega_1-\omega_1\nabla\eta_2)
			\right|^2 .
		\end{aligned}
		\]
		Thus the right side of \eqref{pairenergy1} are nonnegative. The constant orthogonal
		change of columns preserves both sides of \eqref{pairkato}, and
		both sides are homogeneous of degree two in the pair. Undoing
		the change of columns and the rescaling proves \eqref{pairkato}
		at the original point.
		
		The trace-free matrix following \eqref{disk} has square
		$|\mathbf z|^2\Id$. Consequently the two eigenvalues of
		$\Omega^*\Omega$ are $|\Omega|^2(1\pm|\mathbf z|)/2$ at nonzero points.
		The nonzero eigenvalues of $\Omega\Omega^*$ are the same. We have
		\[
		\spec(\Omega\Omega^*)=
		\left\{0,\tfrac12|\Omega|^2(1+|\mathbf z|),\tfrac12|\Omega|^2(1-|\mathbf z|)\right\}.
		\]
		Then the trace-free part $(\Omega\Omega^*)_0$ satisfies $|(\Omega\Omega^*)_0|^2=\tfrac16|\Omega|^4(1+3|\mathbf z|^2).$
		
		Applying \eqref{hodgeasd} to each column and using $\tr W^-=0$ gives
		\[
		\begin{aligned}
			\tfrac12\Delta|\Omega|^2
			&=|\nabla\Omega|^2+\tfrac{\scal}3|\Omega|^2
			-2\tr\big(W^-(\Omega\Omega^*)_0\big)\\
			&\ge|\nabla\Omega|^2+
			\left(\frac{\scal}3-\frac2{\sqrt6}|W^-|\sqrt{1+3|\mathbf z|^2}\right)|\Omega|^2 .
		\end{aligned}
		\]
		For $\varepsilon>0$ the chain rule gives almost everywhere
		\[
		\Delta\sqrt{|\Omega|^2+\varepsilon^2}
		\ge\frac{\tfrac12\Delta|\Omega|^2-\big|\nabla|\Omega|\big|^2}
		{\sqrt{|\Omega|^2+\varepsilon^2}} .
		\]
		Integrate and let $\varepsilon\downarrow0$. Fatou's lemma for the
		nonnegative gradient difference and dominated convergence for the
		curvature term yield
		\[
		\int_{\{\Omega\ne0\}}
		\frac{|\nabla\Omega|^2-\big|\nabla|\Omega|\big|^2}{|\Omega|}\,dV
		\le\int_M \left(\frac2{\sqrt6}|W^-|\sqrt{1+3|\mathbf z|^2}
		-\frac{\scal}3\right)|\Omega|\,dV .
		\]
		To cross the zero set, use the Lipschitz truncations
		$(|\Omega|^{1/2}-\delta)_+$ and $(|\Omega|^{1/2}-\delta)_+\mathbf z$.
		On $\{|\Omega|^{1/2}>\delta\}$,
		\[
		\nabla\big((|\Omega|^{1/2}-\delta)\mathbf z\big)
		=\left(1-\frac{\delta}{|\Omega|^{1/2}}\right)\nabla(|\Omega|^{1/2}\mathbf z)
		+\frac{\delta}{|\Omega|^{1/2}}\mathbf z\,\nabla(|\Omega|^{1/2}).
		\]
		Both gradients vanish almost everywhere outside this set. By
		\eqref{pairkato} their norms are bounded by
		$\big|\nabla(|\Omega|^{1/2})\big|+\big|\nabla(|\Omega|^{1/2}\mathbf z)\big|$,
		extended by zero, which belongs to $L^2$. Dominated convergence gives
		convergence in $H^1$ as $\delta\downarrow0$, proving \eqref{pairenergy}.
	\end{proof}

	\begin{proposition}\label{balanced}
		Let $M$ be a closed connected oriented Einstein four-manifold satisfying
		\eqref{triangle}. If $W^\pm\not\equiv0$ for both signs, then $\tau(M)=0$.
	\end{proposition}
	\begin{proof}
		Suppose after reversal of orientation that $\tau(M)>0$.
		Proposition~\ref{signaturebound}, \eqref{vars} and Bishop comparison give
		\[
		5\tau(M)<\chi(M)<\frac{15}{4\pi^2}\Vol(M)
		\le\frac{15}{4\pi^2}\frac{8\pi^2}{3}=10 .
		\]
		By Bochner vanishing, $b_1(M)=0$. Hence
		\[
		\tau(M)=1,\quad \chi(M)-\tau(M)=2+2b_2^-(M)
		\quad\Longrightarrow\quad
		(\chi(M),b_2^-(M))\in\{(7,2),(9,3)\}.
		\]
		In particular, $9\tau(M)\ge\chi(M)$ and $b_2^-(M)\ge2$.
		
		Take the pair constructed in Lemma~\ref{pair}. Apply \eqref{poincare}
		to $|\Omega|^{1/2}$ and separately to each component of
		$|\Omega|^{1/2}\mathbf z$. The two component integrals vanish by
		\eqref{pairenergy}. With $\lambda$ as in \eqref{poincarechoice}
		and $\scal=12$, we obtain
		\begin{align*}
			&\frac{7\lambda}4\left[\Vol(M)\int_M|\Omega|\,dV
			-\left(\int_M|\Omega|^{1/2}\,dV\right)^2\right]
			+\frac\lambda4\Vol(M)\int_M|\Omega|\,|\mathbf z|^2\,dV\\
			&\qquad\le\Vol(M)\int_M
			\left(\frac2{\sqrt6}|W^-|\sqrt{1+3|\mathbf z|^2}-4\right)|\Omega|\,dV .
		\end{align*}
		Since $4\sqrt{1+3|\mathbf z|^2}\le5+3|\mathbf z|^2$ and $|W^-|\le2\sqrt6$,
		\[
		\begin{aligned}
			\frac\lambda4|\mathbf z|^2+\frac{2|W^-|}{\sqrt6}(2-\sqrt{1+3|\mathbf z|^2})
			&\ge\frac{|W^-|}{\sqrt6}
			\left(\frac\lambda8|\mathbf z|^2+\frac32(1-|\mathbf z|^2)\right)\\
			&\ge\frac{\lambda|W^-|}{8\sqrt6},
		\end{aligned}
		\]
		where the second line uses
		$\lambda/8<3/2$ and $|\mathbf z|\le1$. It follows that
		\[
		\Vol(M)\int_M\left(\frac{7\lambda}4+4-
		\left(4-\frac\lambda8\right)\frac{|W^-|}{\sqrt6}\right)|\Omega|\,dV
		\le\frac{7\lambda}4\left(\int_M|\Omega|^{1/2}\,dV\right)^2 .
		\]
		Apply Lemma~\ref{reciprocal} with
		$\varphi=|\Omega|^{1/2}$ and $(c,d,b)=(7\lambda/4,4,4-\lambda/8)$.
		Here $c+d-2b=2\lambda-4>0$, and
		\[
		\frac{4(c+d)}{cb}-\frac{12}7=\frac{4(7\lambda/4+4)}{(7\lambda/4)(4-\lambda/8)}-\frac{12}7
		=\frac{(16-3\lambda)(8-\lambda)}{14\lambda(4-\lambda/8)}>0 .
		\]
		Thus \eqref{recip} and $\tau(M)\ge\chi(M)/9$ imply
		\begin{align*}
			\frac{24}7(2\lambda-4)\Vol(M)
			&\le\left[2\left(\frac{7\lambda}4+4\right)-
			5\left(4-\frac\lambda8\right)\right]\Vol(M)\\
			&\quad+\frac{176-13\lambda}{12}\frac{\pi^2\chi(M)}3 .
		\end{align*}
		Apply
		\eqref{poincarechoice} to find
		\begin{align*}
			(459\lambda-288)\Vol(M)
			&\le14(176-13\lambda)\frac{\pi^2\chi(M)}3\\
			&<\frac7{10}(176-13\lambda)(6\lambda-7)\Vol(M)\\
			&=\left(459\lambda-288-\frac{546\lambda^2-3439\lambda+5744}{10}\right)\Vol(M).
		\end{align*}
		This is a contradiction.
	\end{proof}

	The signature identity and Proposition~\ref{balanced} reduce the proof
	to the following analytic assertion.
	\begin{proposition}\label{parallel}
		Let $M$ be a closed connected oriented Einstein four-manifold satisfying
		\eqref{triangle}. Then
		\[
		\int_M|W^+|^2\,dV=\int_M|W^-|^2\,dV
		\quad\Longrightarrow\quad \nabla W^+=\nabla W^-=0.
		\]
	\end{proposition}
	If one component vanishes identically, the energy identity forces
	both to vanish. For two nontrivial components the proof occupies
	Sections~\ref{square}--\ref{estimates}.
	
	\section{The Bianchi contraction and Hessian identity}
	\subsection{The Bianchi contraction}\label{prsection}
	Work at $p$ with the upper sign. We identify $\sym^2_0(\Lambda^+_p)$
	with the self-adjoint trace-free endomorphisms of $\Lambda^+_p$.
	Thus an element of $T_p^*M\otimes\sym^2_0(\Lambda^+_p)$ is a matrix
	$Z$ of one-forms satisfying $Z_{ij}=Z_{ji}$ and $\sum_i Z_{ii}=0$.
	Use the inner product $\sum_{i,j}\langle Z_{ij},Z'_{ij}\rangle$.
	Define a contraction with values in triples of one-forms by
	\[
	\operatorname{contr}:T_p^*M\otimes\sym^2_0(\Lambda^+_p)
	\longrightarrow T_p^*M\otimes\Lambda^+_p,\qquad
	(\operatorname{contr}Z)_j=\sum_i I_i Z_{ij}.
	\]
	Here a triple $Y$ represents $\sum_jY_j\otimes\eta_j^+$. The contraction
	is intrinsic. Under a simultaneous rotation of the forms and the
	$I_i$, the contracted index disappears by orthogonality and the free
	index transforms as a triple. Equivalently it is a contraction of
	\eqref{dictionary} with the metric. Since this construction is
	parallel, \eqref{bianchi} also constrains each covariant derivative
	of $\nabla W^+$.
	
	\begin{lemma}[Projection onto the Bianchi constraint]\label{proj1}
		The image of $\operatorname{contr}$ consists of the triples with
		$\sum_j I_jY_j=0$. On this subspace
		\[
		(\operatorname{contr}^*Y)_{ij}=-\tfrac12(I_iY_j+I_jY_i),\qquad
		\operatorname{contr}\operatorname{contr}^*Y=\tfrac52Y.
		\]
		The orthogonal projection onto the kernel is given by
		\[
		\operatorname{pr}_{\ker\operatorname{contr}}Z
		=Z-\tfrac25\operatorname{contr}^*\operatorname{contr}Z,\qquad
		|\operatorname{pr}_{\ker\operatorname{contr}}Z|^2
		=|Z|^2-\tfrac25|\operatorname{contr}Z|^2.
		\]
	\end{lemma}
	\begin{proof}
		The range lies in the subspace $\sum_j I_jY_j=0$ because
		\[
		\sum_{i,j} I_j I_i Z_{ij}
		=\tfrac12\sum_{i,j}(I_j I_i+I_i I_j)Z_{ij}=-\sum_i Z_{ii}.
		\]
		For $Y$ in this subspace, skew symmetry of $I_i$ and symmetry of
		$Z$ give
		\[
		\langle\operatorname{contr}Z,Y\rangle
		=-\tfrac12\sum_{i,j}\langle Z_{ij},I_iY_j+I_jY_i\rangle .
		\]
		The proposed adjoint has zero trace by the condition on $Y$.
		Using $I_iI_j=-I_jI_i-2\delta_{ij}\Id$ gives
		\begin{align*}
			(\operatorname{contr}^*Y)_{ij}&=-\tfrac12(I_iY_j+I_jY_i),\\
			(\operatorname{contr}\operatorname{contr}^*Y)_j
			&=\tfrac32Y_j-\tfrac12\sum_i I_iI_jY_i
			=\tfrac52Y_j+\tfrac12I_j\sum_i I_iY_i=\tfrac52Y_j .
		\end{align*}
		This also proves surjectivity onto that subspace. Since $\operatorname{contr}Z$ belongs to the image of
		$\operatorname{contr}$, the preceding identity yields
		\[
		\begin{aligned}
			&\operatorname{contr}\left(
			Z-\tfrac25\operatorname{contr}^*\operatorname{contr}Z
			\right)\\
			&\quad=\operatorname{contr}Z
			-\tfrac25\operatorname{contr}\operatorname{contr}^*
			\operatorname{contr}Z=0.
		\end{aligned}
		\]
		Thus $Z-\tfrac25\operatorname{contr}^*\operatorname{contr}Z$
		belongs to $\ker\operatorname{contr}$.
		Moreover, for every $Z'\in\ker\operatorname{contr}$,
		the definition of the adjoint gives
		\[
		\left\langle
		\tfrac25\operatorname{contr}^*\operatorname{contr}Z,Z'
		\right\rangle
		=\tfrac25\left\langle
		\operatorname{contr}Z,\operatorname{contr}Z'
		\right\rangle=0.
		\]
		Hence $\tfrac25\operatorname{contr}^*\operatorname{contr}Z$
		is orthogonal to $\ker\operatorname{contr}$.
		It follows that
		\[
		\operatorname{pr}_{\ker\operatorname{contr}}Z
		=Z-\tfrac25\operatorname{contr}^*\operatorname{contr}Z.
		\]
		Finally, by orthogonality,
		\begin{align*}
			|\operatorname{pr}_{\ker\operatorname{contr}}Z|^2
			&=\left\langle
			\operatorname{pr}_{\ker\operatorname{contr}}Z,Z
			\right\rangle\\
			&=|Z|^2-\tfrac25\left\langle
			\operatorname{contr}^*\operatorname{contr}Z,Z
			\right\rangle\\
			&=|Z|^2-\tfrac25|\operatorname{contr}Z|^2.
		\end{align*}
		\end{proof}

	An element $\Xi$ of $T_p^*M\otimes\ker\operatorname{contr}$ is a
	bilinear map on $T_pM$ with values in $\sym^2_0(\Lambda_p^+)$.
	Write $\Xi_{ab}=\Xi(E_a,E_b)$. For each fixed $a$ the matrix of
	one-forms $X\mapsto\Xi(E_a,X)$ satisfies the Bianchi constraint.
	In particular this holds for $\Xi=\nabla^2W^+$ by differentiating
	\eqref{bianchi} in a normal frame. No symmetry of $a,b$ is required.
	
	Set $J_0=\Id$ and $(J_i)_{ab}=\langle e^a,J_i e^b\rangle$ for
	$0\le i\le3$. Define the following four linear maps and their adjoints
	with respect to the induced inner products.
	\begin{align*}
		\tr_{J_i}:T_p^*M\otimes\ker\operatorname{contr}
		&\longrightarrow\sym^2_0(\Lambda_p^+),&
		\tr_{J_i}\Xi&=\sum_{a,b}(J_i)_{ab}\Xi_{ab},\\
		(\tr_{J_i})^*B
		&=\sum_a e^a\otimes
		\operatorname{pr}_{\ker\operatorname{contr}}(J_i^{\mathsf t}e^a\otimes B).
	\end{align*}
	The second line follows by pairing with $\Xi$. In the unrestricted
	tensor product the row with index $a$ of the adjoint would be
	$J_i^{\mathsf t}e^a\otimes B$. Projecting this row preserves its pairing
	with every allowed row. For $i=0$ we also write $\tr_g$.
	
	We use $\operatorname{pr}$ for the orthogonal projection onto
	$\bigcap_{i=0}^3\ker\tr_{J_i}$ inside $T_p^*M\otimes\ker\operatorname{contr}$.
	The pointwise projection is needed below even when $\Xi$ is a
	product of a covector and a first derivative. For the related
	integrated Hessian estimate see \cite[Theorem~7.3]{CM}.
	
	\begin{proposition}[The four trace projections]\label{proj2}
		For all admissible $\Xi$ and $0\le i,j\le3$,
		\[
		\tr_{J_i}(\tr_{J_j})^*=\tfrac{12}5\delta_{ij}\Id .
		\]
		Consequently
		\begin{equation}\label{fullpr}
			\operatorname{pr}\Xi=\Xi-\tfrac5{12}\sum_{i=0}^3(\tr_{J_i})^*\tr_{J_i}\Xi,
			\qquad
			|\operatorname{pr}\Xi|^2=|\Xi|^2-\tfrac5{12}\sum_{i=0}^3|\tr_{J_i}\Xi|^2 .
		\end{equation}
		For the lower sign exchange $I_i,J_i$ and use $I_0=\Id$.
		For each covector $\xi$ we also have
		\begin{equation}\label{rank}
			|\operatorname{pr}(\xi\otimes\nabla W^\pm)|^2
			=\tfrac7{12}|\xi|^2|\nabla W^\pm|^2 .
		\end{equation}
	\end{proposition}
	\begin{proof}
		We first consider the upper sign. Let $0\le i,j\le3$ and
		$B,C\in\sym^2_0(\Lambda_p^+)$.
		By Lemma~\ref{proj1}, for any
		$Z,Z'\in T_p^*M\otimes\sym^2_0(\Lambda_p^+)$ we have
		\begin{align*}
			&\big\langle\operatorname{pr}_{\ker\operatorname{contr}}Z,
			\operatorname{pr}_{\ker\operatorname{contr}}Z'\big\rangle\\
			&\quad=\big\langle\operatorname{pr}_{\ker\operatorname{contr}}Z,Z'\big\rangle\\
			&\quad=\langle Z,Z'\rangle
			-\tfrac25\langle\operatorname{contr}Z,
			\operatorname{contr}Z'\rangle .
		\end{align*}
		
		For fixed $a$, the $k$-th component of the contraction is
		\[
		\bigl(\operatorname{contr}(J_i^{\mathsf t}e^a\otimes B)\bigr)_k
		=\sum_{p=1}^3 B_{pk}I_pJ_i^{\mathsf t}e^a .
		\]
		Applying the preceding inner product identity to each row in the
		formula for $(\tr_{J_i})^*B$ and using the orthonormality of the
		$e^a$, we obtain
		\begin{align*}
			&\langle(\tr_{J_i})^*B,(\tr_{J_j})^*C\rangle\\
			&\quad=\sum_a\langle J_i^{\mathsf t}e^a,J_j^{\mathsf t}e^a\rangle
			\langle B,C\rangle-\tfrac25\sum_{p,q,k}B_{pk}C_{qk}
			\sum_a\langle I_pJ_i^{\mathsf t}e^a,
			I_qJ_j^{\mathsf t}e^a\rangle .
		\end{align*}
		Since $J_0=\Id$,
		the quaternionic relations \eqref{quaternion} imply that
		$J_j^{\mathsf t}J_i$ is the identity if $i=j$ and is equal to
		$\pm J_\ell$ for some $1\le\ell\le3$ if $i\ne j$.
		In particular,
		\[
		\sum_a\langle J_i^{\mathsf t}e^a,J_j^{\mathsf t}e^a\rangle
		=\tr(J_j^{\mathsf t}J_i)=4\delta_{ij}.
		\]
		For the second sum, cyclic invariance of the trace gives
		\begin{align*}
			\sum_a\langle I_pJ_i^{\mathsf t}e^a,I_qJ_j^{\mathsf t}e^a\rangle
			&=\tr(J_i I_p^{\mathsf t}I_qJ_j^{\mathsf t})\\
			&=\tr(I_p^{\mathsf t}I_qJ_j^{\mathsf t}J_i).
		\end{align*}
		If $p=q$, then $I_p^{\mathsf t}I_q=\Id$, so the last trace is
		$4\delta_{ij}$. If $p\ne q$, then $I_p^{\mathsf t}I_q=\pm I_k$
		for some $1\le k\le3$. In this case the trace vanishes for $i=j$
		by skew-symmetry of $I_k$. For $i\ne j$ it also vanishes, since
		\[
		\tr(I_kJ_\ell)
		=-\tr(I_k^{\mathsf t}J_\ell)
		=-4\langle\eta_k^+,\eta_\ell^-\rangle=0.
		\]
		Here the factor $4$ follows from the normalization
		$g(I_kX,Y)=\sqrt2\,\eta_k^+(X,Y)$ and the analogous formula
		for $J_\ell$, together with the factor $1/2$ in the inner product
		of two-forms. Thus the second sum is $4\delta_{pq}\delta_{ij}$.
		Substitution gives
		\begin{align*}
			\langle(\tr_{J_i})^*B,(\tr_{J_j})^*C\rangle
			&=4\delta_{ij}\langle B,C\rangle
			-\tfrac85\delta_{ij}\sum_{p,k}B_{pk}C_{pk}\\
			&=\tfrac{12}{5}\delta_{ij}\langle B,C\rangle .
		\end{align*}
		Since $B,C$ are arbitrary,
		we conclude that
		\[
		\tr_{J_i}(\tr_{J_j})^*=\tfrac{12}{5}\delta_{ij}\Id .
		\]
		In particular, the four adjoint images are mutually orthogonal.
		
		For each $0\le j\le3$, the identity just proved gives
		\begin{align*}
			&\tr_{J_j}\left(\Xi-\tfrac5{12}
			\sum_{i=0}^3(\tr_{J_i})^*\tr_{J_i}\Xi\right)\\
			&\quad=\tr_{J_j}\Xi-\tfrac5{12}
			\sum_{i=0}^3\tfrac{12}{5}\delta_{ji}\tr_{J_i}\Xi=0.
		\end{align*}
		Hence the tensor in parentheses belongs to
		$\bigcap_{j=0}^3\ker\tr_{J_j}$. On the other hand, for every
		$\Xi'\in\bigcap_{j=0}^3\ker\tr_{J_j}$,
		\[
		\left\langle\tfrac5{12}\sum_{i=0}^3
		(\tr_{J_i})^*\tr_{J_i}\Xi,\Xi'\right\rangle
		=\tfrac5{12}\sum_{i=0}^3
		\langle\tr_{J_i}\Xi,\tr_{J_i}\Xi'\rangle=0.
		\]
		Thus the term subtracted from $\Xi$ is orthogonal to the common
		kernel. These two properties give the first identity in
		\eqref{fullpr}. Taking the inner product with $\Xi$ yields
		\begin{align*}
			|\operatorname{pr}\Xi|^2
			&=\langle\operatorname{pr}\Xi,\Xi\rangle\\
			&=|\Xi|^2-\tfrac5{12}\sum_{i=0}^3
			\langle(\tr_{J_i})^*\tr_{J_i}\Xi,\Xi\rangle\\
			&=|\Xi|^2-\tfrac5{12}\sum_{i=0}^3|\tr_{J_i}\Xi|^2,
		\end{align*}
		which proves the second identity in \eqref{fullpr}.
	
		By \eqref{bianchi}, $\nabla W^+\in\ker\operatorname{contr}$,
		so \eqref{fullpr} applies to $\xi\otimes\nabla W^+$. Writing
		$\xi=\sum_a\xi_a e^a$, we obtain
		\begin{align*}
			\tr_{J_i}(\xi\otimes\nabla W^+)
			&=\sum_{a,b}(J_i)_{ab}\xi_a\nabla_{E_b}W^+\\
			&=\sum_b(J_i^{\mathsf t}\xi)_b\nabla_{E_b}W^+
			=\nabla_{(J_i^{\mathsf t}\xi)^\sharp}W^+ .
		\end{align*}
		Since $J_iJ_j^{\mathsf t}$ is the identity for $i=j$ and is
		skew-symmetric for $i\ne j$, we have
		\[
		\langle J_i^{\mathsf t}\xi,J_j^{\mathsf t}\xi\rangle
		=\langle\xi,J_iJ_j^{\mathsf t}\xi\rangle
		=\delta_{ij}|\xi|^2 .
		\]
		If $\xi\ne0$, the four vectors
		$(J_i^{\mathsf t}\xi)^\sharp/|\xi|$, $0\le i\le3$, therefore form
		an orthonormal basis of $T_pM$. Computing the norm of $\nabla W^+$
		in this basis gives
		\[
		\sum_{i=0}^3|\tr_{J_i}(\xi\otimes\nabla W^+)|^2
		=\sum_{i=0}^3|\nabla_{(J_i^{\mathsf t}\xi)^\sharp}W^+|^2
		=|\xi|^2|\nabla W^+|^2 .
		\]
		Substituting into \eqref{fullpr}, we conclude that
		\[
		|\operatorname{pr}(\xi\otimes\nabla W^+)|^2
		=\tfrac7{12}|\xi|^2|\nabla W^+|^2 .
		\]
		For $\xi=0$ both sides vanish. Interchanging $I_i$ and $J_i$
		and setting $I_0=\Id$ gives the corresponding identities for
		$W^-$ and completes the proof of \eqref{rank}.
	\end{proof}

	For an endomorphism-valued bilinear form $\Xi$, the action of the
	opposite Weyl component on its two tangent arguments is defined by
	\begin{equation}\label{slotaction}
		(W^\mp\Xi)_{ab}=\sum_{c,d=1}^4(W^\mp)_{acbd}\,\Xi_{cd}.
	\end{equation}
	
	\begin{lemma}[Bounds for the opposite Weyl action]\label{oplemma}
		Under \eqref{triangle}, as quadratic forms on the derivative slots,
		\begin{equation}\label{slotbound}
			0\le\left(4-\tfrac{2|W^\pm|}{\sqrt6}\right)\Id-W^\mp
			\le\left(4-\tfrac{2(|W^\pm|-|W^\mp|)}{\sqrt6}\right)\Id .
		\end{equation}
	\end{lemma}
	\begin{proof}
		In an eigenbasis in which
		$W^-\eta_i^-=\lambda_i\eta_i^-$, \eqref{dictionary} yields
		\[
		W^-\Xi=\tfrac12\sum_i\lambda_i(J_i\otimes J_i)\Xi,\qquad
		((J_i\otimes J_i)\Xi)_{ab}=\sum_{c,d}(J_i)_{ac}(J_i)_{bd}\Xi_{cd}.
		\]
		Indeed $(\eta_i^-)_{ac}=-(J_i)_{ac}/\sqrt2$. The three maps
		$J_i\otimes J_i$ are self-adjoint involutions, and the product of
		the first two equals the third, in either order. They can be
		diagonalized simultaneously. Their joint signs multiply to $1$.
		The triple $(+,+,+)$ gives zero since $\sum_i\lambda_i=0$. A triple
		with exactly one plus sign gives the eigenvalue indexed by that sign.
		Since
		\[
		|W^-|^2=\lambda_i^2+\lambda_j^2+\lambda_k^2
		\ge\lambda_i^2+\tfrac12(\lambda_j+\lambda_k)^2
		=\tfrac32\lambda_i^2,
		\]
		the spectrum lies in $[-2|W^-|/\sqrt6,2|W^-|/\sqrt6]$.
		Subtracting the action from $(4-2|W^+|/\sqrt6)\Id$ and applying
		\eqref{triangle} to the lower endpoint proves \eqref{slotbound}.
	\end{proof}
	
	The nonnegative square root of the middle operator in \eqref{slotbound} is defined by taking
	the nonnegative square root of each eigenvalue in an orthonormal
	eigenbasis.
	
	\subsection{The projected Hessian}
	We first specify the curvature action in the derivative slots.
	At $p$ choose an oriented eigenbasis with
	$W^+\eta_i^+=\lambda_i\eta_i^+$. Let $L_i:\Lambda^+_p\to\Lambda^+_p$
	be the infinitesimal rotations defined by
	$L_i\eta_j^+=\sum_k\epsilon_{ijk}\eta_k^+$. Let $F^+_{ab}$ be the
	curvature of the connection on $\Lambda^+$, so that
	$F^+_{ab}\alpha=[\nabla_a,\nabla_b]\alpha$ for a self-dual two-form.
	Two curvature actions will be used,
	\begin{equation}\label{bundlecurv}
		F^+_{ab}=-\sqrt2\sum_i(1+\lambda_i)(\eta_i^+)_{ab}L_i,\qquad
		[\nabla_a,\nabla_b]W^+=[F^+_{ab},W^+] .
	\end{equation}
	In the second formula the right side means $F^+_{ab}W^+-W^+F^+_{ab}$,
	by applying the induced connection twice to $W^+\alpha$.
	For the first, expand $R_{abcd}$ in an eigenbasis of both blocks.
	For a covector $\xi$ we have $\sum_d(\eta_i^+)_{cd}\xi_d=-(I_i\xi)_c/\sqrt2$.
	Thus the contribution of the positive block to the curvature on one-forms is
	\[
	-\tfrac1{\sqrt2}\sum_i(1+\lambda_i)(\eta_i^+)_{ab}I_i .
	\]
	Under the parallel identification $\eta_j^+\mapsto I_j$, curvature
	acts by commutator on $I_j$. Every $J_i$ commutes with $I_j$, and
	$[I_i,I_j]=2\sum_k\epsilon_{ijk}I_k$. These facts give
	\eqref{bundlecurv}. In particular $F^+$ is self-dual in $a,b$.
	
	On $\nabla W^+$ the induced connection acts also on the covector
	index. Its curvature is consequently
	\begin{equation}\label{commder}
		([\nabla_b,\nabla_a]\nabla W^+)_c
		=\sum_d R_{bacd}\nabla_dW^+ + [F^+_{ba},\nabla_cW^+] .
	\end{equation}
	Both formulas have the corresponding versions on $\Lambda^-$.
	
	\begin{lemma}[Projected Hessian and curvature]\label{hslemma}
		For either orientation the following identities hold.
		\begin{equation}\label{projecthessian}
			\begin{aligned}
				\operatorname{pr}\nabla^2W^\pm&=\nabla^2W^\pm-\tfrac5{12}(\tr_g)^*\Delta W^\pm,\\
				|\operatorname{pr}\nabla^2W^\pm|^2
				&=|\nabla^2W^\pm|^2-\tfrac5{12}|\Delta W^\pm|^2 .
			\end{aligned}
		\end{equation}
		\begin{equation}\label{commutation}
			W^\mp\operatorname{pr}=\operatorname{pr} W^\mp,\qquad W^\mp(\tr_g)^*=0.
		\end{equation}
	\end{lemma}
	\begin{proof}
		For $1\le i\le3$, $J_i$ is skew and corresponds to an anti-self-dual
		form. By \eqref{bundlecurv}, the curvature in the derivative slots
		is self-dual. Hence
		\[
		\tr_{J_i}\nabla^2W^+
		=\tfrac12\sum_{a,b}(J_i)_{ab}[F^+_{ab},W^+]=0.
		\]
		Only $\tr_g\nabla^2W^+=\Delta W^+$ remains. Substituting in
		\eqref{fullpr} gives \eqref{projecthessian}.
		Each $J_i\otimes J_i$ preserves $T^*M\otimes\ker\operatorname{contr}$ because the
		two quaternionic triples commute. It preserves the metric contraction
		and changes each of the other contractions by at most a sign, since
		$J_i^{\mathsf t}J_jJ_i=\pm J_j$ for $j\ne0$. Therefore it commutes with
		$\operatorname{pr}$ and fixes the image of $(\tr_g)^*$ pointwise. Since the eigenvalues
		of $W^-$ sum to zero, \eqref{slotaction} implies \eqref{commutation}.
	\end{proof}
	
	\begin{lemma}[Two identities for the projected Hessian]\label{potlemma}
		For each vector field $X$ we have
		\begin{equation}\label{flux}
			\begin{aligned}
				&\nabla_X\left(\frac{|\nabla W^\pm|^2}{12}
				-\frac5{24}|W^\pm|^2+\frac5{36}\tr((W^\pm)^3)\right)\\
				&\qquad=\tfrac16\langle\operatorname{pr}\nabla^2W^\pm,
				X^\flat\otimes\nabla W^\pm\rangle .
			\end{aligned}
		\end{equation}
		The Laplacian of the same expression satisfies
		\begin{equation}\label{fluxlap}
			\begin{aligned}
				&\Delta\left(\frac{|\nabla W^\pm|^2}{12}
				-\frac5{24}|W^\pm|^2+\frac5{36}\tr((W^\pm)^3)\right)\\
				&\quad=\tfrac16|\operatorname{pr}\nabla^2W^\pm|^2
				+\tfrac74|\nabla W^\pm|^2-\tfrac52\sum_\ell\tr[W^\pm(\nabla_\ell W^\pm)^2].
			\end{aligned}
		\end{equation}
	\end{lemma}
	\begin{proof}
		For the next formula note that
		\begin{align*}
			\langle\nabla^2W^\pm,X^\flat\otimes\nabla W^\pm\rangle
			&=\tfrac12\nabla_X|\nabla W^\pm|^2,\\
			\langle(\tr_g)^*\Delta W^\pm,X^\flat\otimes\nabla W^\pm\rangle
			&=\langle\Delta W^\pm,\nabla_XW^\pm\rangle\\
			&=3\nabla_X|W^\pm|^2-2\nabla_X\tr((W^\pm)^3).
		\end{align*}
		The first equality uses metric compatibility. The second line uses
		the defining adjoint, and the last line follows from \eqref{weq}.
		Pairing \eqref{projecthessian} with $X^\flat\otimes\nabla W^\pm$
		and dividing by six gives \eqref{flux}. For \eqref{fluxlap} use
		\eqref{normlap} and \eqref{diff} separately on the three summands.
		Indeed the coefficients of $|\nabla W^\pm|^2$ and
		$\sum_a\tr[W^\pm(\nabla_aW^\pm)^2]$ are respectively
		$26/12-10/24=7/4$ and $-40/12+30/36=-5/2$.
		The terms without derivatives are
		\[
		-\tfrac52 |W^\pm|^2+5\tr((W^\pm)^3)-\tfrac5{12}|W^\pm|^4
		=-\tfrac5{72}|\Delta W^\pm|^2,
		\]
		which combine with $|\nabla^2W^\pm|^2/6$ by \eqref{projecthessian}.
	\end{proof}
	
	\emph{Two contractions of the curvature}
	The block contraction in \cite[Lemma~3.6 and Remark~3.7]{CM}
	reads, in our convention,
	\begin{equation}\label{contraction}
		\sum_{a,b,c}(W^\pm)_{abcd}R_{abce}
		=\sum_{i=1}^3\lambda_i(W^\pm)(1+\lambda_i(W^\pm))
		g_{de}=|W^\pm|^2g_{de}.
	\end{equation}
	
	We write $\nabla_c(h\nabla W^\pm)_d$ for the $d$-component
	of the covariant derivative of the endomorphism-valued one-form
	$h\nabla W^\pm$.
	
	\begin{lemma}[Integration against the opposite Weyl block]\label{intother}
		For every Lipschitz function $h$,
		\begin{equation}\label{oppositecurv}
			\begin{aligned}
				&\int_M (W^\mp)_{acbd}
				\langle\nabla^2_{a,b} W^\pm,\nabla_c(h\nabla W^\pm)_d\rangle\,dV\\
				&\quad=\tfrac12\int_M h (W^\mp)_{acbd}
				\langle([\nabla_a,\nabla_c]\nabla W^\pm)_b,\nabla_dW^\pm\rangle\,dV\\
				&\quad=\tfrac12\int_M h|W^\mp|^2|\nabla W^\pm|^2\,dV .
			\end{aligned}
		\end{equation}
	\end{lemma}
	\begin{proof}
		To prove the first equality, integrate in $c$. The derivative of
		$W^\mp_{\mathrm{ten}}$ vanishes after contraction by Bianchi.
		The remaining second derivative of $\nabla W^\pm$ occurs in the
		order $-\nabla_c\nabla_a$. Skew symmetry in $a,c$ replaces it by
		$[\nabla_a,\nabla_c]/2$. In \eqref{commder} the term involving
		$F^\pm_{ac}$ contracts to zero by opposite duality. The remaining
		term is $R_{acbe}\nabla_e W^\pm$, which gives the second equality
		by \eqref{contraction}. Integration by parts here also holds for
		Lipschitz $h$ by smooth approximation.
	\end{proof}
	
	\subsection{First derivatives in a Weyl eigenbasis}\label{eigensection}
	At a point where $W^\pm\ne0$, choose an eigenbasis, extended to a
	frame parallel at the point. Let $\nu_1\ge\nu_2\ge\nu_3$ be the
	eigenvalues of $\sqrt6\,W^\pm/|W^\pm|$ in this order.
	Then $\sum_i\nu_i=0$, $\sum_i\nu_i^2=6$ and
	$\sum_i\nu_i^3=6\sqrt6\,\tr((W^\pm)^3)/|W^\pm|^3$.
	The characteristic polynomial of this endomorphism is
	$\lambda^3-3\lambda-2\sqrt6\,\tr((W^\pm)^3)/|W^\pm|^3$.
	The descending order fixes the sign in the Vandermonde identity
	\begin{equation}\label{vandermonde}
		\sum_{\rm cyc}\nu_i^2(\nu_j-\nu_k)
		=(\nu_1-\nu_2)(\nu_1-\nu_3)(\nu_2-\nu_3)
		=6\sqrt{3\left(1-\frac{6\big(\tr((W^\pm)^3)\big)^2}{|W^\pm|^6}\right)} .
	\end{equation}
	Here and below a cyclic sum is taken over $(1,2,3),(2,3,1),(3,1,2)$.
 The second equality follows by the relation between
	the discriminant of the cubic $\lambda^3-3\lambda-
	2\sqrt6\,\tr((W^\pm)^3)/|W^\pm|^3$and its solutions $v_1,v_2,v_3$, namely
	$$(\nu_1-\nu_2)^2(\nu_1-\nu_3)^2(\nu_2-\nu_3)^2
	=108-648(\tr((W^\pm)^3))^2/|W^\pm|^6.$$
	
	For $W^+$(similarly for $W^-$), use the following ordered list of covectors,
	and for the lower sign replace $I_i$ by $J_i$.
	\begin{equation}\label{forms}
		\left(\frac{\nabla|W^\pm|}{\sqrt6},\,
		-\frac1{18}\sum_{\rm cyc}(\nu_j-\nu_k)(\nabla W^\pm)_{ii},\,
		\frac13\sum_{\rm cyc} I_i(\nabla W^\pm)_{jk}\right).
	\end{equation}
	
	\begin{lemma}[Expansion in three covectors]\label{eigenlemma}
		The rows in the next display give the coefficients of linear
		combinations of these three covectors, in the order just specified.
		\begin{equation}\label{rows}
			\renewcommand{\arraystretch}{1.3}
			\begin{array}{c|rrr}
				&1&2&3\\ \hline
				(\nabla W^\pm)_{ii} & \nu_i&-(\nu_j-\nu_k)&0\\
				I_i(\nabla W^\pm)_{jk}&(\nu_j-\nu_k)/3&\nu_i&1
			\end{array}
		\end{equation}
	\end{lemma}
	\begin{proof}
		To derive the first row, fix a tangent vector $X$ at the point.
		The three numbers $(\nabla W^\pm)_{ii}(X)$ form a vector of
		$\mathbb R^3$ in the plane perpendicular to $(1,1,1)$, since
		$\nabla_X\tr W^\pm=0$. In that plane consider the two vectors
		\[
		(\nu_1,\nu_2,\nu_3),\qquad
		(\nu_2-\nu_3,\nu_3-\nu_1,\nu_1-\nu_2).
		\]
		Their dot product is zero by cancellation. The first has squared
		length $6$ and the second has squared length
		$3\sum_i\nu_i^2-(\sum_i\nu_i)^2=18$. Hence we have	
		\[\left( \begin{aligned}
			& (\nabla W)_{11} \\ 
			& (\nabla W)_{22} \\ 
			& (\nabla W)_{33} \\ 
		\end{aligned} \right)=\frac{1}{6}\sum\limits_{h}{v_h(\nabla W)_{hh}}\left( \begin{aligned}
			& v_1 \\ 
			& v_2 \\ 
			& v_3 \\ 
		\end{aligned} \right)+\frac{\sum\limits_{cyc(h,m,n)}{(v_m-v_n)(\nabla W)_{hh}}}{18}\left( \begin{aligned}
			& v_2-v_3 \\ 
			& v_3-v_1 \\ 
			& v_1-v_2 \\ 
		\end{aligned} \right).\]
			That is, for each cyclic $(i,j,k)$,
		\begin{align}\label{W_ii}
			(\nabla W^\pm)_{ii}(X)
			&=\frac{\nu_i}{6}\sum_{h=1}^3\nu_h(\nabla W^\pm)_{hh}(X)\nonumber\\
			&\quad+\frac{\nu_j-\nu_k}{18}
			\sum_{\rm cyc(h,m,n)}(\nu_m-\nu_n)(\nabla W^\pm)_{hh}(X).
		\end{align}
		Since $W^\pm$ is diagonal at the chosen point,
		\[
		\sum_h\nu_h(\nabla W^\pm)_{hh}(X)
		=\frac{\sqrt6}{|W^\pm|}\tr(W^\pm\nabla_XW^\pm)=\sqrt6\,\nabla_X|W^\pm|.
		\]
		Substitute this equality above gives the first
		row of \eqref{rows}.
		
		For the second row of \eqref{rows}, we give the argument for $W^+$.
		Fix a cyclic permutation $(i,j,k)$ of $(1,2,3)$. Applying
		\eqref{cyclic} to $(j,k,i)$ and $(k,i,j)$, respectively, gives
		\[
		\begin{aligned}
			(\nabla W^+)_{jj}
			&= I_i(\nabla W^+)_{jk}-I_k(\nabla W^+)_{ij},\\
			(\nabla W^+)_{kk}
			&= I_j(\nabla W^+)_{ki}-I_i(\nabla W^+)_{jk}.
		\end{aligned}
		\]
		Hence we obtain
		\[
		\begin{aligned}
			(\nabla W^+)_{jj}-(\nabla W^+)_{kk}
			&=2I_i(\nabla W^+)_{jk}
			-I_k(\nabla W^+)_{ij}-I_j(\nabla W^+)_{ki}\\
			&=3I_i(\nabla W^+)_{jk}
			-\sum_{\mathrm{cyc}(h,m,n)} I_h(\nabla W^+)_{mn}.
		\end{aligned}
		\]
		Thus the difference between $I_i(\nabla W^+)_{jk}$ and the third
		covector in \eqref{forms} is given by
		\[
		I_i(\nabla W^+)_{jk}
		=\frac13\big((\nabla W^+)_{jj}-(\nabla W^+)_{kk}\big)+\frac13\sum_{\mathrm{cyc}(h,m,n)} I_h(\nabla W^+)_{mn}.
		\]
		To evaluate the right-hand side, from \eqref{W_ii}
		\begin{align*}
			&\frac13\big((\nabla W^+)_{jj}-(\nabla W^+)_{kk}\big)\\
			&\quad=\frac{\nu_j-\nu_k}{18}
			\sum_{h=1}^3 \nu_h(\nabla W^+)_{hh}
			-\frac{\nu_i}{18}\sum_{\mathrm{cyc}(h,m,n)}
			(\nu_m-\nu_n)(\nabla W^+)_{hh}\\
			&\quad=\frac{\nu_j-\nu_k}{3}\,\frac{\nabla|W^+|}{\sqrt6}
			+\nu_i\left(-\frac1{18}\sum_{\mathrm{cyc}(h,m,n)}
			(\nu_m-\nu_n)(\nabla W^+)_{hh}\right).
		\end{align*}
		This gives the coefficients $\big((\nu_j-\nu_k)/3,\nu_i,1\big)$ in the stated order.
		The same computation applies to $W^-$ with $I_h$ replaced by $J_h$.
	\end{proof}
	
	\begin{lemma}[Coefficients of the derivative contractions]\label{coefflemma}
		The following table gives all nonzero coefficients of the quadratic
		expressions on \eqref{forms}. A mixed coefficient multiplies the
		inner product once.
		\begingroup\small
		\begin{equation}\label{contractions}
			\setlength{\arraycolsep}{3.6pt}\renewcommand{\arraystretch}{2.4}
			\begin{array}{c|ccccc}
				& (1,1)&(2,2)&(3,3)&(1,2)&(2,3)\\ \hline
				\dfrac{|\nabla W^\pm|^2}{6}&\tfrac53&5&1&0&0\\
				\dfrac{\sum_\ell\tr[W^\pm(\nabla_\ell W^\pm)^2]}{\sqrt6\,|W^\pm|}
				&\tfrac43\tfrac{\sqrt6\,\tr((W^\pm)^3)}{|W^\pm|^3}
				&-4\tfrac{\sqrt6\,\tr((W^\pm)^3)}{|W^\pm|^3}&0&
				-\tfrac83\sqrt{3\left(1-\tfrac{6\big(\tr((W^\pm)^3)\big)^2}{|W^\pm|^6}\right)}&-2
			\end{array}
		\end{equation}
		\endgroup
		In the same order, the coefficient row for the normalized trace is
		\begin{equation}\label{cubicrow}
			\nabla\!\left(\frac{\sqrt6\,\tr((W^\pm)^3)}{|W^\pm|^3}\right)
			\quad\longleftrightarrow\quad
			\left(0,-\frac{3\sqrt6}{|W^\pm|}
			\sqrt{3\left(1-\frac{6\big(\tr((W^\pm)^3)\big)^2}{|W^\pm|^6}\right)},0\right).
		\end{equation}
	\end{lemma}
	\begin{proof}
		At a point where $W^+\ne0$, we write the two rows of \eqref{rows}
		in Lemma~\ref{eigenlemma} in column form as follows.
		\[
		\begin{aligned}
			\begin{pmatrix}
				(\nabla W^+)_{11}\\
				(\nabla W^+)_{22}\\
				(\nabla W^+)_{33}
			\end{pmatrix}
			&=\frac{\nabla|W^+|}{\sqrt6}
			\begin{pmatrix}\nu_1\\ \nu_2\\ \nu_3\end{pmatrix}
			+\frac{\displaystyle\sum_{\mathrm{cyc}(h,m,n)}
				(\nu_m-\nu_n)(\nabla W^+)_{hh}}{18}
			\begin{pmatrix}\nu_2-\nu_3\\ \nu_3-\nu_1\\ \nu_1-\nu_2\end{pmatrix},\\[6pt]
			\begin{pmatrix}
				I_1(\nabla W^+)_{23}\\
				I_2(\nabla W^+)_{31}\\
				I_3(\nabla W^+)_{12}
			\end{pmatrix}
			&=\frac{\nabla|W^+|}{3\sqrt6}
			\begin{pmatrix}\nu_2-\nu_3\\ \nu_3-\nu_1\\ \nu_1-\nu_2\end{pmatrix}
			-\frac{\displaystyle\sum_{\mathrm{cyc}(h,m,n)}
				(\nu_m-\nu_n)(\nabla W^+)_{hh}}{18}
			\begin{pmatrix}\nu_1\\ \nu_2\\ \nu_3\end{pmatrix}\\[3pt]
			&\quad+\frac{\displaystyle\sum_{\mathrm{cyc}(h,m,n)}
				I_h(\nabla W^+)_{mn}}{3}
			\begin{pmatrix}1\\1\\1\end{pmatrix}.
		\end{aligned}
		\]
		
		\smallskip
		\noindent\emph{The first row of \eqref{contractions}.}
		Taking the sum of the squared norms of the entries in each column
		therefore gives
		\begin{align*}
			\sum_i|(\nabla W^+)_{ii}|^2
			&=6\left|\frac{\nabla|W^+|}{\sqrt6}\right|^2
			+18\left|-\frac1{18}\sum_{\mathrm{cyc}(h,m,n)}
			(\nu_m-\nu_n)(\nabla W^+)_{hh}\right|^2,\\
			\sum_{\mathrm{cyc}}|I_i(\nabla W^+)_{jk}|^2
			&=\frac{18}{9}\left|\frac{\nabla|W^+|}{\sqrt6}\right|^2
			+6\left|-\frac1{18}\sum_{\mathrm{cyc}(h,m,n)}
			(\nu_m-\nu_n)(\nabla W^+)_{hh}\right|^2\\
			&\quad+3\left|\frac13\sum_{\mathrm{cyc}(h,m,n)}
			I_h(\nabla W^+)_{mn}\right|^2.
		\end{align*}
		Here the mixed terms vanish by orthogonality of $(\nu_1,\nu_2,\nu_3)$ and $(\nu_2-\nu_3, \nu_3-\nu_1, \nu_1-\nu_2)$.
		Since $(\nabla W^+)_{jk}=(\nabla W^+)_{kj}$ and $I_i$ is an isometry,
		\begin{align*}
		\frac{|\nabla W^+|^2}{6}
		&=\frac16\left(\sum_i|(\nabla W^+)_{ii}|^2
		+2\sum_{\mathrm{cyc}}|I_i(\nabla W^+)_{jk}|^2\right)\\
		&=\frac53\left|\frac{\nabla|W^+|}{\sqrt6}\right|^2+5\left|-\frac1{18}\sum_{\mathrm{cyc}(h,m,n)}
		(\nu_m-\nu_n)(\nabla W^+)_{hh}\right|^2+\sum_{\mathrm{cyc}}|I_i(\nabla W^+)_{jk}|^2.
		\end{align*}
		
		\smallskip
		\noindent\emph{The second row of \eqref{contractions}.}
		In the chosen eigenbasis the $i$-th eigenvalue of $W^+$ is
		$|W^+|\nu_i/\sqrt6$. Expanding the trace and pairing the two
		occurrences of each off-diagonal entry gives
		\begin{align*}
			\frac{\sum_\ell\tr[W^+(\nabla_\ell W^+)^2]}{\sqrt6\,|W^+|}
			&=\frac16\sum_{i,h=1}^3\nu_i|(\nabla W^+)_{ih}|^2\\
			&=\frac16\sum_{\mathrm{cyc}}\left(
			\nu_i|(\nabla W^+)_{ii}|^2
			+(\nu_j+\nu_k)|(\nabla W^+)_{jk}|^2\right)\\
			&=\frac16\sum_{\mathrm{cyc}}\nu_i\left(
			|(\nabla W^+)_{ii}|^2-|I_i(\nabla W^+)_{jk}|^2\right).
		\end{align*}
		
		For each cyclic $(i,j,k)$, squaring the $i$-th entries of \eqref{rows} gives the following contributions. Each mixed coefficient includes the factor $2$
		from expanding the squared norm.
		\[
		\renewcommand{\arraystretch}{1.28}
		\begin{array}{c|cc}
			&\nu_i|(\nabla W^+)_{ii}|^2
			&-\nu_i|I_i(\nabla W^+)_{jk}|^2\\ \hline
			(1,1)&\nu_i^3&-\frac19\nu_i(\nu_j-\nu_k)^2\\
			(2,2)&\nu_i(\nu_j-\nu_k)^2&-\nu_i^3\\
			(3,3)&0&-\nu_i\\
			(1,2)&-2\nu_i^2(\nu_j-\nu_k)&-\frac23\nu_i^2(\nu_j-\nu_k)\\
			(1,3)&0&-\frac23\nu_i(\nu_j-\nu_k)\\
			(2,3)&0&-2\nu_i^2
		\end{array}
		\]
		For the first two positions, use
		\[
		(\nu_j-\nu_k)^2
		=2(\nu_j^2+\nu_k^2)-(\nu_j+\nu_k)^2
		=2(6-\nu_i^2)-\nu_i^2=12-3\nu_i^2.
		\]
		It follows that
		$\sum_{\mathrm{cyc}}\nu_i(\nu_j-\nu_k)^2=-3\sum_i\nu_i^3$.
		Thus the coefficients of the first two squared norms are
		\begin{align*}
			(1,1)\qquad
			\frac16\sum_{\mathrm{cyc}}\nu_i
			\left(\nu_i^2-\frac{(\nu_j-\nu_k)^2}{9}\right)
			&=\frac29\sum_i\nu_i^3
			=\frac43\,\frac{\sqrt6\,\tr((W^+)^3)}{|W^+|^3},\\
			(2,2)\qquad
			\frac16\sum_{\mathrm{cyc}}\nu_i
			\left((\nu_j-\nu_k)^2-\nu_i^2\right)
			&=-\frac23\sum_i\nu_i^3
			=-4\,\frac{\sqrt6\,\tr((W^+)^3)}{|W^+|^3}.
		\end{align*}
		The coefficients in positions $(3,3)$ and $(1,3)$ vanish because
		$\sum_i\nu_i=0$ and $\sum_{\mathrm{cyc}}\nu_i(\nu_j-\nu_k)=0$,
		respectively. Adding the two contributions in position $(1,2)$
		and using \eqref{vandermonde}, we obtain
		\begin{align*}
			-\frac16\left(2+\frac23\right)
			\sum_{\mathrm{cyc}}\nu_i^2(\nu_j-\nu_k)
			&=-\frac49\sum_{\mathrm{cyc}}\nu_i^2(\nu_j-\nu_k)\\
			&=-\frac83\sqrt{3\left(1-
				\frac{6\big(\tr((W^+)^3)\big)^2}{|W^+|^6}\right)}.
		\end{align*}
		Finally, the coefficient in position $(2,3)$ is
		$-\frac{2}{6}\sum_i\nu_i^2=-2$. This proves \eqref{contractions}.
		
		\smallskip
		\noindent\emph{The derivative of the normalized trace.}
		For every tangent vector $X$, the product rule and cyclicity of
		the trace give
		\begin{align*}
			\nabla_X\tr((W^+)^3)
			&=\tr\!\left((\nabla_XW^+)(W^+)^2
			+W^+(\nabla_XW^+)W^++(W^+)^2\nabla_XW^+\right)\\
			&=3\tr\!\left((W^+)^2\nabla_XW^+\right).
		\end{align*}
		In the chosen eigenbasis, $(W^+)^2$ is diagonal with entries
		$|W^+|^2\nu_i^2/6$. Hence, as an identity of covectors,
		\[
		\nabla\tr((W^+)^3)
		=3\sum_i\frac{|W^+|^2\nu_i^2}{6}(\nabla W^+)_{ii}
		=\frac{|W^+|^2}{2}\sum_i\nu_i^2(\nabla W^+)_{ii}.
		\]
		The quotient rule and the identity
		$\sum_i\nu_i^3=6\sqrt6\,\tr((W^+)^3)/|W^+|^3$ now give
		\begin{align*}
			\nabla\!\left(\frac{\sqrt6\,\tr((W^+)^3)}{|W^+|^3}\right)
			&=\frac{\sqrt6}{2|W^+|}\sum_i\nu_i^2(\nabla W^+)_{ii}
			-\frac{3\sqrt6\,\tr((W^+)^3)}{|W^+|^4}\nabla|W^+|\\
			&=\frac{\sqrt6}{2|W^+|}
			\left(\sum_i\nu_i^2(\nabla W^+)_{ii}
			-\left(\sum_i\nu_i^3\right)\frac{\nabla|W^+|}{\sqrt6}\right).
		\end{align*}
		By \eqref{W_ii} we have
		\begin{align*}
			\sum_i\nu_i^2(\nabla W^+)_{ii}
			&=\left(\sum_i\nu_i^3\right)\frac{\nabla|W^+|}{\sqrt6}\\
			&\quad-\left(\sum_{\mathrm{cyc}}\nu_i^2(\nu_j-\nu_k)\right)
			\left(-\frac1{18}\sum_{\mathrm{cyc}(h,m,n)}
			(\nu_m-\nu_n)(\nabla W^+)_{hh}\right).
		\end{align*}
		Thus,
		\[
		\nabla\!\left(\frac{\sqrt6\,\tr((W^+)^3)}{|W^+|^3}\right)
		=-\frac{\sqrt6}{2|W^+|}
		\left(\sum_{\mathrm{cyc}}\nu_i^2(\nu_j-\nu_k)\right)
		\left(-\frac1{18}\sum_{\mathrm{cyc}(h,m,n)}
		(\nu_m-\nu_n)(\nabla W^+)_{hh}\right).
		\]
		By \eqref{vandermonde}, the coefficient of the second covector is
		\[
		-\frac{\sqrt6}{2|W^+|}\sum_{\mathrm{cyc}}\nu_i^2(\nu_j-\nu_k)
		=-\frac{3\sqrt6}{|W^+|}
		\sqrt{3\left(1-\frac{6\big(\tr((W^+)^3)\big)^2}{|W^+|^6}\right)}.
		\]
		This proves \eqref{cubicrow}. The same argument applies to $W^-$
		with $I_i$ replaced by $J_i$. Since we differentiated the trace
		before evaluating it in an eigenbasis, the argument also applies
		at nonzero points with repeated eigenvalues.
	\end{proof}
	
	\subsection{Weak derivatives at the zero sets}\label{weak}
	\begin{lemma}[Integrability at the zero set]\label{zeroslemma}
		The quotient $|\nabla W^\pm|^2/|W^\pm|$, extended by zero at zeros
		of $W^\pm$, belongs to $L^1(M)$. With the same convention, the
		following equality holds weakly for all Lipschitz test functions.
		\begin{equation}\label{weaknorm}
			\Delta |W^\pm|=6\left(|W^\pm|-\frac{\tr((W^\pm)^3)}{|W^\pm|}\right)
			+\frac{|\nabla W^\pm|^2-\bigl|\nabla |W^\pm|\bigr|^2}{|W^\pm|}.
		\end{equation}
		On the nonzero set,
		\begin{equation}\label{tracegrad}
			|W^\pm|\left|\nabla\left(\frac{\sqrt6\,\tr((W^\pm)^3)}{|W^\pm|^3}\right)\right|
			\le6\sqrt6\,|\nabla W^\pm|.
		\end{equation}
	\end{lemma}
	\begin{proof}
		To pass from the norm equation on the nonzero set to a distributional
		identity, apply the chain rule to $\sqrt{|W^\pm|^2+\delta^2}$ for
		$\delta>0$. The second-derivative term in the chain rule is
		$-|\nabla(|W^\pm|^2)|^2/(4(|W^\pm|^2+\delta^2)^{3/2})$.
		Substituting \eqref{normlap} yields
		\begin{align*}
			\Delta\sqrt{|W^\pm|^2+\delta^2}
			&=\frac{6|W^\pm|^2-6\tr((W^\pm)^3)}{\sqrt{|W^\pm|^2+\delta^2}}\\
			&\quad+\frac{|\nabla W^\pm|^2-
				\dfrac{|W^\pm|^2}{|W^\pm|^2+\delta^2}\bigl|\nabla |W^\pm|\bigr|^2}
			{\sqrt{|W^\pm|^2+\delta^2}} .
		\end{align*}
		By \eqref{kato} the second numerator is at least $2|\nabla W^\pm|^2/5$.
		By \eqref{cubiclimit} the first fraction has absolute value bounded
		by $6|W^\pm|+\sqrt6\,|W^\pm|^2$. Since the Laplacian integrates to
		zero, we obtain the uniform estimate
		\[
		\tfrac25\int_M\frac{|\nabla W^\pm|^2}{\sqrt{|W^\pm|^2+\delta^2}}\,dV
		\le\int_M(6|W^\pm|+\sqrt6\,|W^\pm|^2)\,dV .
		\]
		Monotone convergence shows that $\nabla W^\pm=0$ almost everywhere
		on $\{W^\pm=0\}$ and that $|\nabla W^\pm|^2/|W^\pm|$ belongs to $L^1$
		when extended by zero there. This integrable function dominates the
		second fraction almost everywhere. On the left, the gradients of the
		regularized norms are bounded by $|\nabla W^\pm|$ and converge almost
		everywhere to $\nabla|W^\pm|$. Testing against any Lipschitz function,
		we can therefore integrate by parts and pass to the limit to
		obtain \eqref{weaknorm}. 
		
		To prove \eqref{tracegrad}, use the
		quotient rule as in Lemma~\ref{normcubic}.
		\begin{align*}
			\nabla\!\left(\frac{\sqrt6\,\tr((W^\pm)^3)}{|W^\pm|^3}\right)
			&=\frac{3\sqrt6\,\tr((W^\pm)^2\nabla W^\pm)}{|W^\pm|^3}
			-\frac{3\sqrt6\,\tr((W^\pm)^3)}{|W^\pm|^4}\nabla|W^\pm|.
		\end{align*}
	Then \eqref{tracegrad} follows by \eqref{kato},\eqref{cubiclimit} and
		$|\tr((W^\pm)^2\nabla W^\pm)|\le |(W^\pm)^2||\nabla W^\pm|
		=|W^\pm|^2|\nabla W^\pm|/\sqrt2$.
	\end{proof}

	\begin{lemma}[Bounds used in the square completion]\label{gradlemma}
		Under \eqref{triangle} the weights satisfy
		\begin{equation}\label{weights}
			2-\frac{|W^+|+|W^-|}{\sqrt6}\ge0,\quad
			1-\frac{3(|W^\pm|-|W^\mp|)}{8\sqrt6}\ge\frac14,\quad
			\frac25-\frac{|W^+||W^-|}{20}\ge\frac1{10}.
		\end{equation}
		Almost everywhere on $M$, we have
		\begin{equation}\label{quartest}
			\begin{aligned}
				|\nabla(|W^+|-|W^-|)|^2
				&\le\tfrac35(|\nabla W^+|+|\nabla W^-|)^2,\\
				\langle\nabla(|W^\pm|-|W^\mp|),\nabla|W^\pm|\rangle
				&\le\tfrac35(|\nabla W^+|+|\nabla W^-|)|\nabla W^\pm|,\\
				|\nabla W^\pm|^2-\big|\nabla|W^\pm|\big|^2
				&\ge\tfrac25|\nabla W^\pm|^2 .
			\end{aligned}
		\end{equation}
		\begin{equation}\label{squaregrad}
			\begin{aligned}
				\sum\nolimits_\pm
				\frac{4(1+|W^\pm|/\sqrt6)\bigl|\nabla |W^\pm|\bigr|^2}
				{6+6\sqrt6\,|W^\pm|+|W^\pm|^2}
				&\le \frac{6^{1/4}}6\sum\nolimits_\pm\frac{\bigl|\nabla |W^\pm|\bigr|^2}{\sqrt{|W^\pm|}}
				\\
				&\le \frac{6^{1/4}}{10}\sum\nolimits_\pm\frac{|\nabla W^\pm|^2}{\sqrt{|W^\pm|}}\\
				&\le \frac{6^{1/4}}{10}\left[(|\nabla W^+|^2+|\nabla W^-|^2)
				\sum\nolimits_\pm\frac{|\nabla W^\pm|^2}{|W^\pm|}\right]^{1/2}.
			\end{aligned}
		\end{equation}
		In such sums one adds the two choices of sign. At zeros use
		the almost everywhere convention of Section~\ref{weak}.
	\end{lemma}
	\begin{proof}
		By \eqref{triangle}, $\big||W^+|-|W^-|\big|\le |W^+|+|W^-|\le2\sqrt6$ and
		$4|W^+||W^-|=(|W^+|+|W^-|)^2-(|W^+|-|W^-|)^2\le24$.
		This proves \eqref{weights}. 
		
		For \eqref{quartest} apply the triangle
		inequality to the derivative of the difference, and then use
		Cauchy--Schwarz and \eqref{kato}.
		
		For \eqref{squaregrad}, observe that
		\[
		1+\sqrt6\,|W^\pm|+\frac{|W^\pm|^2}{6}
		-4\sqrt{\tfrac{|W^\pm|}{\sqrt6}}(1+\tfrac{|W^\pm|}{\sqrt6})
		=\left(1-\sqrt{\tfrac{|W^\pm|}{\sqrt6}}\right)^4\ge0 .
		\]
		This gives the first inequality in \eqref{squaregrad}
		after division by the positive denominator on the nonzero set.
		The second is followed by \eqref{kato}. For the last, use Cauchy--Schwarz
		on the two pairs with entries $|\nabla W^\pm|$ and
		$|\nabla W^\pm|/\sqrt{|W^\pm|}$. Lemma~\ref{zeroslemma} justifies the
		zero extension and integrability.
	\end{proof}

	\section{The polynomial for Proposition~\ref{parallel}}\label{square}
	At a point $p$ keep both Weyl endomorphisms fixed and formally multiply
	both first derivatives by $t$. We shall use the even polynomial
	\begin{equation}\label{poly}
		P_p(t)=t^4(P_4^1+P_4^2)
			+t^2(P_2^1+P_2^2+P_2^3+P_2^4)+P_0^1+P_0^2+P_0^3.
	\end{equation}
The superscript serves only to enumerate the summands, while the
subscript indicates the degree of homogeneity in $\nabla W^+$
and $\nabla W^-$, with $W^+$ and $W^-$ held fixed. More precisely,
each $P_i^j$ is multiplied by $t^i$ under the simultaneous
replacement of $\nabla W^\pm$ by $t\nabla W^\pm$.
	
	Let $P_i=\sum_jP_i^j$, our aim is to prove
	\begin{equation}\label{twosided}
		0\le\int_M P_p(1)\,dV
		\le-\frac1{400000}\int_M(|\nabla W^+|^2+|\nabla W^-|^2)^2\,dV .
	\end{equation}
	
	\subsection{Normalization and the two multipliers}
	From this point on, in the proof of Proposition~\ref{parallel}, put
	\begin{equation}\label{normalize}
		\begin{gathered}
			\omega^\pm=\frac{W^\pm}{\sqrt6},\qquad
			x=|\omega^+|,\qquad y=|\omega^-|,\\
			z=\frac{\sqrt6\,\tr((\omega^+)^3)}{x^3},\qquad
			\widetilde z=\frac{\sqrt6\,\tr((\omega^-)^3)}{y^3}.
		\end{gathered}
	\end{equation}
	Here $\omega^\pm$ is a rescaled endomorphism. Thus, in the convention
	of \eqref{dictionary} and \eqref{matrixder},
	\[
	\omega^\pm_{ij}=\langle\omega^\pm\eta_j^\pm,\eta_i^\pm\rangle,\qquad
	(\nabla\omega^\pm)_{ij}(X)
	=\langle(\nabla_X\omega^\pm)\eta_j^\pm,\eta_i^\pm\rangle .
	\]
	The domain is $x,y\ge0$, $x+y\le2$, $|z|,|\widetilde z|\le1$.
	We first work where $xy>0$. The scalar $z$ here is distinct from
	the disk-valued map $\mathbf z$ of Section~\ref{balanceSec}.
	In each sum $\sum_\pm$ the displayed
	summand is added to the one obtained by simultaneously exchanging
	$x,y$, $z,\widetilde z$, $\omega^+,\omega^-$, and $I_i,J_i$.
	The derivatives are taken after substitution, so
	\[
	\nabla x=\frac{\langle\omega^+,\nabla\omega^+\rangle}{x},
	\qquad |\nabla x|^2\le\tfrac35|\nabla\omega^+|^2,\qquad
	|\nabla y|^2\le\tfrac35|\nabla\omega^-|^2.
	\]
	We use the natural contraction
	$\langle\omega^+\nabla\omega^+,\nabla\omega^+\rangle
	=\sum_{\ell=1}^4\tr[\omega^+(\nabla_\ell\omega^+)^2]$.
	For the Hessian projection in \eqref{fullpr} write
	\[
	\Pi_+=\Id-\tfrac5{12}\sum_{K\in\{g,J_1,J_2,J_3\}}
	(\tr_K)^*\tr_K,\quad
	\Pi_-=\Id-\tfrac5{12}\sum_{K\in\{g,I_1,I_2,I_3\}}
	(\tr_K)^*\tr_K .
	\]
	The metric in each sum denotes contraction of the two derivative
	indices. The action of $\omega^\mp$ on these indices is \eqref{slotaction}
	divided by $\sqrt6$.
	
	we construct two polynomials for $(x,y,z)$,
	\begin{equation}\label{f}
		\begin{aligned}
			180 f(x,y,z)={}&-7985+29462x-20035y-33732x^2+16540xy+32760y^2\\
			&+12834x^3-13185x^2y-14355xy^2-15885y^3\\
			&-1845x^4+3555x^3y+4545x^2y^2+2070xy^3+2745y^4\\
			&+18xz(6-31x+43y+13x^2+98xy)\\
			&+9xz^2(20x-y+13x^2-11xy),
		\end{aligned}
	\end{equation}
	and
	\begin{equation}\label{g}
		\begin{aligned}
			20g(x,y,z)={}&161-207x+6y+46x^2-34xy+z(1+21x+4y+8x^2+2xy).
		\end{aligned}
	\end{equation}
	An omitted argument list means $(x,y,z)$ for the displayed sign and
	$(y,x,\widetilde z)$ for the other. Partial derivatives act on the
	independent arguments. For example,
	$\nabla f=(\partial_1 f)\nabla x+(\partial_2 f)\nabla y+
	(\partial_3 f)\nabla z$. In particular, $x$ divides $\partial_3 f$.
	
	\subsection{The nine summands}
	The quartic part is
	\begin{equation}\label{P4}
		\begin{aligned}
			P_4^1={}&\sum_\pm\Big\{
			\tfrac9{64}\big|[(4-2x)\Id-\sqrt6\,\omega^-]^{1/2}
			\Pi_+(\nabla(x-y)\otimes\nabla\omega^+)\big|^2\\
			&\quad+\tfrac34(1-\tfrac38(x-y))|\nabla\omega^+|^2
			\langle\nabla(x-y),\nabla x\rangle\\
			&\quad-\frac{|\nabla\omega^+|^2}{x}(1-\tfrac38(x-y))^2
			(|\nabla\omega^+|^2-|\nabla x|^2)\Big\},\\
			P_4^2={}&-\tfrac{17}{10}(|\nabla\omega^+|^2+|\nabla\omega^-|^2)
			\sum_\pm\frac{|\nabla\omega^+|^2-|\nabla x|^2}{x}.
		\end{aligned}
	\end{equation}
	The square root is well defined by \eqref{slotbound}.
	The four quadratic summands are
	\begingroup\small
	\begin{equation}\label{P2}
		\begin{aligned}
			P_2^1={}&\sum_\pm (1-\tfrac38(x-y))^2
			\Big\{(4-2x)\big(-\tfrac{21}2|\nabla\omega^+|^2
			+15\sqrt6\langle\omega^+\nabla\omega^+,\nabla\omega^+\rangle\big)\\
			&\quad-(3y^2+6x(1-xz))|\nabla\omega^+|^2
			-2\langle\nabla x,\nabla(\tfrac54x^2-\tfrac56x^3z)\rangle\Big\},\\
			P_2^2={}&-\tfrac{17}{10}(|\nabla\omega^+|^2+|\nabla\omega^-|^2)
			[26(2-x-y)+6(x+y-x^2z-y^2\widetilde z)]\\
			&\quad+68\sqrt6(2-x-y)\sum_\pm
			\langle\omega^+\nabla\omega^+,\nabla\omega^+\rangle,\\
			P_2^3={}&\frac{158|\nabla(x-y)|^2}{4+x^2+y^2},\\
			P_2^4={}&\sum_\pm\Big\{\frac{|\nabla\omega^+|^2-|\nabla x|^2}{x}f
			+\langle\nabla x,\nabla f\rangle\\
			&\quad+g\Big[\frac{6\sqrt6}{x}
			\langle\omega^+\nabla\omega^+,\nabla\omega^+\rangle
			-3z(|\nabla\omega^+|^2+|\nabla x|^2)-4x\langle\nabla x,\nabla z\rangle\Big]\\
			&\quad+x^2\langle\nabla z,\nabla g\rangle\Big\}.
		\end{aligned}
	\end{equation}
	\endgroup
	Finally the terms of degree zero are
	\begin{equation}\label{P0}
		\begin{aligned}
			P_0^1&=-51(2-x-y)\sum_\pm x^2(1-2xz+x^2),\\
			P_0^2&=-158\big(1-\tfrac14(2-x-y)^2\big)(x-y)^2,\\
			P_0^3&=6\sum_\pm\{x(1-xz)f-3x^3(1-z^2)g\}.
		\end{aligned}
	\end{equation}
	The factor $x$ in the trace-dependent terms of $f$ and
	\eqref{tracegrad} bound $|\nabla f|$ and $x|\nabla g|$. In
	particular, the final pairing in $P_2^4$ is integrable. All the
	terms with a remaining reciprocal norm are integrable by
	Section~\ref{weak}, since the smooth tensor derivatives are bounded.
	
	The four assertions to be proved in Section~\ref{couple} are
	\begin{equation}\label{groups}
		\begin{aligned}
			\int_M (P_4^1+P_2^1)\,dV&\ge0
			&&\text{(weighted Hessian square)},\\
			\int_M (P_4^2+P_2^2+P_0^1)\,dV&\ge0
			&&\text{(projected Hessian norms)},\\
			\int_M (P_2^3+P_0^2)\,dV&\ge0
			&&\text{(difference of the Weyl norms)},\\
			\int_M (P_2^4+P_0^3)\,dV&=0
			&&\text{(divergence theorem)}.
		\end{aligned}
	\end{equation}
	Every summand occurs exactly once. The pointwise argument will
	instead collect the terms of each degree in \eqref{poly}.
	
	\section{The integral lower bound}\label{couple}
	\begin{proposition}[Integral lower bound]\label{lower}
		Suppose \eqref{triangle} holds and the two Weyl energies are equal.
		Then the four integral relations in \eqref{groups} hold. In particular,
		\begin{equation}\label{total}
			\displaystyle\int_M(P_4+P_2+P_0)\,dV\ge0 .
		\end{equation}
	\end{proposition}
	\begin{proof}
	The proof uses integration by parts and the projections of
	Proposition~\ref{proj2}.
	
	\emph{The two divergences}
	Rescaling \eqref{weaknorm} and \eqref{dz} gives
	\begin{align*}
		\Delta x&=6x(1-xz)+\frac{|\nabla\omega^+|^2-|\nabla x|^2}{x},\\
		x^2\Delta z&=-18x^3(1-z^2)+\frac{6\sqrt6}{x}
		\langle\omega^+\nabla\omega^+,\nabla\omega^+\rangle\\
		&\quad-3z(|\nabla\omega^+|^2+|\nabla x|^2)
		-6x\langle\nabla x,\nabla z\rangle .
	\end{align*}
Hence we have
\begin{align*}
	 \Div(f\nabla x)&=\left\langle \nabla x,\nabla f \right\rangle +f\Delta x \\ 
	& =\left\langle \nabla x,\nabla f \right\rangle +6x(1-xz)f+\frac{{{\left| \nabla {{\omega }^{+}} \right|}^{2}}-{{\left| \nabla x \right|}^{2}}}{x}f 
\end{align*}
and 
\begin{align*}
\Div(x^2g\nabla z)&=x^2g\Delta z+2xg\left\langle \nabla x,\nabla z \right\rangle +x^2\left\langle \nabla g,\nabla z \right\rangle\\
&=-18x^3(1-z^2)g+g\frac{6\sqrt6}{x}\langle\omega^+\nabla\omega^+,\nabla\omega^+\rangle\\
&\quad-3zg(|\nabla\omega^+|^2+|\nabla x|^2)
-4xg\left\langle \nabla x,\nabla z \right\rangle +x^2\left\langle \nabla g,\nabla z \right\rangle
\end{align*}
Therefore,
\begin{align}\label{divergences}
		P_2^4+P_0^3={}&\sum_\pm\Big\{\frac{|\nabla\omega^+|^2-|\nabla x|^2}{x}f
		+\langle\nabla x,\nabla f\rangle+x^2\langle\nabla z,\nabla g\rangle\nonumber\\
		&\quad+g\Big[\frac{6\sqrt6}{x}
		\langle\omega^+\nabla\omega^+,\nabla\omega^+\rangle
		-3z(|\nabla\omega^+|^2+|\nabla x|^2)-4x\langle\nabla x,\nabla z\rangle\Big]\Big\}\nonumber\\
		&\quad+6\sum_\pm\{x(1-xz)f-3x^3(1-z^2)g\}\nonumber\\
		&=\sum_\pm\Div(f\nabla x+x^2g\nabla z).
	\end{align}
	For the first divergence, $f$ is locally Lipschitz because each
	monomial containing $z$ has a factor $x$. Test the weak norm
	equation against $f$ times a smooth test function. For the second,
	the coefficient of $\nabla\omega^+$ in $x^2g\nabla z$ is a sum of
	functions homogeneous of degree at least one in $\omega^+$,
	smooth on its unit sphere, with Lipschitz dependence on $y$.
	These coefficients extend by zero to locally Lipschitz functions.
	The extended field has zero weak derivative almost everywhere on
	its zero set. This proves \eqref{divergences} distributionally.
    Hence $\int_M(P_2^4+P_0^3)\,dV=0$.
	
	\emph{The weighted Hessian square}
		
	\begin{align*}
	P_4^1={}&\sum_\pm\Big\{
	\tfrac9{64}\big|[(4-2x)\Id-\sqrt6\,\omega^-]^{1/2}
	\Pi_+(\nabla(x-y)\otimes\nabla\omega^+)\big|^2\\
	&\quad+\tfrac34(1-\tfrac38(x-y))|\nabla\omega^+|^2
	\langle\nabla(x-y),\nabla x\rangle\\
	&\quad-\frac{|\nabla\omega^+|^2}{x}(1-\tfrac38(x-y))^2
	(|\nabla\omega^+|^2-|\nabla x|^2)\Big\},\\
	\end{align*}
	\begin{align*}
	P_2^1={}&\sum_\pm (1-\tfrac38(x-y))^2
		\Big\{(4-2x)\big(-\tfrac{21}2|\nabla\omega^+|^2
		+15\sqrt6\langle\omega^+\nabla\omega^+,\nabla\omega^+\rangle\big)\\
		&\quad-(3y^2+6x(1-xz))|\nabla\omega^+|^2
		-2\langle\nabla x,\nabla(\tfrac54x^2-\tfrac56x^3z)\rangle\Big\},\\
	\end{align*}

	By symmetry, we only calculate for $\omega^+$.  apply \eqref{flux} and \eqref{fluxlap}
	$$\langle\Pi_+\nabla^2\omega^+,\nabla h\otimes\nabla\omega^+\rangle=\langle\nabla h,\nabla(\tfrac12|\nabla\omega^+|^2-
	\tfrac54x^2+\tfrac56x^3z)\rangle$$
	$$\Delta(\tfrac12|\nabla\omega^+|^2-
	\tfrac54x^2+\tfrac56x^3z)=|\Pi_+\nabla^2\omega^+|^2+\frac{21}{2}|\nabla\omega^+|^2
	-15\sqrt6\langle\omega^+\nabla\omega^+,\nabla\omega^+\rangle.$$
	For a Lipschitz function $h$, the product rule for a divergence gives
	\begin{align*}
		&h|\Pi_+\nabla^2\omega^+|^2+
		\langle\Pi_+\nabla^2\omega^+,\nabla h\otimes\nabla\omega^+\rangle\\
		&=h\big(-\tfrac{21}2|\nabla\omega^+|^2+
		15\sqrt6\langle\omega^+\nabla\omega^+,\nabla\omega^+\rangle\big)\\
		&\quad+\Div\big[h\nabla(\tfrac12|\nabla\omega^+|^2-
		\tfrac54x^2+\tfrac56x^3z)\big].
	\end{align*}
	Multiply by $4-2x$ and integrate by parts. 
	\begin{align*}
		&\int_M(4-2x)\Div\big[h\nabla(\tfrac12|\nabla\omega^+|^2
		-\tfrac54x^2+\tfrac56x^3z)\big]\,dV\\
		&=\int_M h\langle\nabla x,\nabla|\nabla\omega^+|^2\rangle\,dV
		-2\int_M h\langle\nabla x,\nabla(\tfrac54x^2-\tfrac56x^3z)\rangle\,dV\\
		&=-\int_M|\nabla\omega^+|^2\Div(h\nabla x)\,dV
		-2\int_M h\langle\nabla x,\nabla(\tfrac54x^2-\tfrac56x^3z)\rangle\,dV .
	\end{align*}
	hence,
		\begin{align}\label{P_2}
		&\int_M(4-2x)h|\Pi_+\nabla^2\omega^+|^2\,dV+
		\int_M(4-2x)\langle\Pi_+\nabla^2\omega^+,\nabla h\otimes\nabla\omega^+\rangle\,dV\nonumber\\
		&=\int_Mh\big(-\tfrac{21}2|\nabla\omega^+|^2+
		15\sqrt6\langle\omega^+\nabla\omega^+,\nabla\omega^+\rangle\big)\,dV\nonumber\\
		&\quad-\int_M|\nabla\omega^+|^2\Div(h\nabla x)\,dV
		-2\int_M h\langle\nabla x,\nabla(\tfrac54x^2-\tfrac56x^3z)\rangle\,dV.
	\end{align}
	Choose $h=(1-\tfrac38(x-y))^2$. The norm equation gives
	\begin{align*}
		-|\nabla\omega^+|^2\Div(h\nabla x)
		&=\tfrac34(1-\tfrac38(x-y))|\nabla\omega^+|^2
		\langle\nabla(x-y),\nabla x\rangle\\
		&\quad-\frac{h|\nabla\omega^+|^2}{x}
		(|\nabla\omega^+|^2-|\nabla x|^2)\\
		&\quad-6hx(1-xz)|\nabla\omega^+|^2.
	\end{align*}
	These are the last two terms of the upper-sign summand of $P_4^1$
	and the part of $P_2^1$ with coefficient $-6x(1-xz)$.
	
	Furthermore, since $\Pi_+$ is an orthogonal projection,
	\[
	h|\Pi_+\nabla^2\omega^+|^2+
	\langle\Pi_+\nabla^2\omega^+,\nabla h\otimes\nabla\omega^+\rangle
	=\langle\Pi_+\nabla^2\omega^+,\Pi_+\nabla(h\nabla\omega^+)\rangle,
	\]
 this together with \eqref{P_2} we have
	\begin{equation*}
		\begin{aligned}
			&\int_M(P_4^1+P_2^1)\,dV\\
			&=\int_M\sum_\pm\Big\{
			(4-2x)\langle\Pi_+\nabla^2\omega^+,\Pi_+\nabla(h\nabla\omega^+)\rangle
			-3hy^2|\nabla\omega^+|^2\\
			&\hspace{21mm}
			+\tfrac9{64}\big|[(4-2x)\Id-\sqrt6\,\omega^-]^{1/2}
			\Pi_+(\nabla(x-y)\otimes\nabla\omega^+)\big|^2
			\Big\}\,dV .
		\end{aligned}
	\end{equation*}
	
	By \eqref{oppositecurv} and \eqref{commutation}, using
	$W^-=\sqrt6\,\omega^-$ and $|W^-|^2=6y^2$, we have
	\[
	\int_M\langle\sqrt6\,\omega^-\Pi_+\nabla^2\omega^+,
	\Pi_+\nabla(h\nabla\omega^+)\rangle\,dV
	=3\int_M hy^2|\nabla\omega^+|^2\,dV .
	\]
	Thus
	\begin{equation}\label{beforefirstsquare}
		\begin{aligned}
			&\int_M(P_4^1+P_2^1)\,dV\\
			&=\int_M\sum_\pm\Big\{\left\langle[(4-2x)\Id-\sqrt6\,\omega^-]\Pi_+\nabla^2\omega^+,
			\Pi_+\nabla(h\nabla\omega^+)\right\rangle\\\
			&\hspace{21mm}
			+\tfrac9{64}\big|[(4-2x)\Id-\sqrt6\,\omega^-]^{1/2}
			\Pi_+(\nabla(x-y)\otimes\nabla\omega^+)\big|^2
			\Big\}\,dV .
		\end{aligned}
	\end{equation}
	The product rule gives
	\[
	\Pi_+\nabla(h\nabla\omega^+)
	=h\Pi_+\nabla^2\omega^+
	-\tfrac34(1-\tfrac38(x-y))
	\Pi_+(\nabla(x-y)\otimes\nabla\omega^+).
	\]
	Consequently \eqref{beforefirstsquare} becomes
	\begin{align*}
		&\int_M(P_4^1+P_2^1)\,dV\\
		&=\int_M\sum_\pm\Big\{
		(1-\tfrac38(x-y))^2
		\big|[(4-2x)\Id-\sqrt6\,\omega^-]^{1/2}\Pi_+\nabla^2\omega^+\big|^2\\
		&\quad-\tfrac34(1-\tfrac38(x-y))
		\big\langle [(4-2x)\Id-\sqrt6\,\omega^-]\Pi_+\nabla^2\omega^+,
		\Pi_+(\nabla(x-y)\otimes\nabla\omega^+)\big\rangle\\
		&\quad+\tfrac9{64}\big|[(4-2x)\Id-\sqrt6\,\omega^-]^{1/2}
		\Pi_+(\nabla(x-y)\otimes\nabla\omega^+)\big|^2
		\Big\}\,dV .
	\end{align*}
By linearity of $\Pi_+$ we conclude that
	\begin{equation}\label{firstsquare}
		\begin{aligned}
			&\int_M(P_4^1+P_2^1)\,dV\\
			&=\int_M\sum_\pm\Big|[(4-2x)\Id-\sqrt6\,\omega^-]^{1/2}\\
			&\hspace{14mm}{}\times\Pi_+\big[(1-\tfrac38(x-y))\nabla^2\omega^+
			-\tfrac38\nabla(x-y)\otimes\nabla\omega^+\big]\Big|^2\,dV\ge0 .
		\end{aligned}
	\end{equation}
	
	\emph{projected Hessian norms}
	We prove the second inequality in \eqref{groups} by moving the
	Laplacian of $2-x-y$ onto the squared norms of the first derivatives.
	Expanding \eqref{P4}, \eqref{P2} and \eqref{P0} gives
	\begin{align*}
		&\int_M (P_4^2+P_2^2+P_0^1)\,dV\\
		&=-\frac{17}{10}\int_M
		\bigl(|\nabla\omega^+|^2+|\nabla\omega^-|^2\bigr)
		\left(\frac{|\nabla\omega^+|^2-|\nabla x|^2}{x}
		+\frac{|\nabla\omega^-|^2-|\nabla y|^2}{y}\right)dV\\
		&\quad-\frac{17}{10}\int_M
		\bigl(|\nabla\omega^+|^2+|\nabla\omega^-|^2\bigr)
		\bigl[26(2-x-y)+6(x+y-x^2z-y^2\widetilde z)\bigr]\,dV\\
		&\quad+68\sqrt6\int_M(2-x-y)
		\bigl[\langle\omega^+\nabla\omega^+,\nabla\omega^+\rangle
		+\langle\omega^-\nabla\omega^-,\nabla\omega^-\rangle\bigr]\,dV\\
		&\quad-51\int_M(2-x-y)
		\bigl[x^2(1-2xz+x^2)+y^2(1-2y\widetilde z+y^2)\bigr]\,dV .
	\end{align*}
	
	By \eqref{weaknorm} and the normalization \eqref{normalize},
	\begin{align*}
		\Delta x&=6x(1-xz)+\frac{|\nabla\omega^+|^2-|\nabla x|^2}{x},\\
		\Delta y&=6y(1-y\widetilde z)
		+\frac{|\nabla\omega^-|^2-|\nabla y|^2}{y}.
	\end{align*}
	Adding these equations and changing the sign yields
	\begin{align*}
		\Delta(2-x-y)
		&=-6(x+y-x^2z-y^2\widetilde z)\\
		&\quad-\frac{|\nabla\omega^+|^2-|\nabla x|^2}{x}
		-\frac{|\nabla\omega^-|^2-|\nabla y|^2}{y}.
	\end{align*}
we obtain
	\begin{align*}
		&\int_M(P_4^2+P_2^2+P_0^1)\,dV\\
		&=\frac{17}{10}\int_M
		\bigl(|\nabla\omega^+|^2+|\nabla\omega^-|^2\bigr)
		\Delta(2-x-y)\,dV\\
		&\quad-\frac{17}{10}\int_M26(2-x-y)
		\bigl(|\nabla\omega^+|^2+|\nabla\omega^-|^2\bigr)\,dV\\
		&\quad+68\sqrt6\int_M(2-x-y)
		\sum_\pm\langle\omega^+\nabla\omega^+,\nabla\omega^+\rangle\,dV\\
		&\quad-51\int_M(2-x-y)\sum_\pm x^2(1-2xz+x^2)\,dV .
	\end{align*}
	
	Since $M$ is closed, integrations by parts give
	\begin{align*}
		&\int_M\bigl(|\nabla\omega^+|^2+|\nabla\omega^-|^2\bigr)
		\Delta(2-x-y)\,dV\\
		&=-\int_M\left\langle
		\nabla\bigl(|\nabla\omega^+|^2+|\nabla\omega^-|^2\bigr),
		\nabla(2-x-y)\right\rangle dV\\
		&=\int_M(2-x-y)
		\bigl(\Delta|\nabla\omega^+|^2+\Delta|\nabla\omega^-|^2\bigr)\,dV .
	\end{align*}
	The first equality uses Lemma~\ref{zeroslemma} with the smooth test
	function $|\nabla\omega^+|^2+|\nabla\omega^-|^2$. For the second,
	$2-x-y$ is Lipschitz. Thus both equalities hold across the zero
	sets of the Weyl components. This gives
	\begin{align*}
		&\int_M(P_4^2+P_2^2+P_0^1)\,dV\\
		&=\frac{17}{10}\int_M(2-x-y)\sum_\pm\Bigl\{
		\Delta|\nabla\omega^+|^2-26|\nabla\omega^+|^2\\
		&\hspace{30mm}
		+40\sqrt6\langle\omega^+\nabla\omega^+,\nabla\omega^+\rangle
		-30x^2(1-2xz+x^2)\Bigr\}\,dV .
	\end{align*}
	By \eqref{diff},
	\begin{align*}
		\Delta|\nabla\omega^\pm|^2
		&=2|\nabla^2\omega^\pm|^2+26|\nabla\omega^\pm|^2
		-40\sqrt6\langle\omega^\pm\nabla\omega^\pm,\nabla\omega^\pm\rangle,
	\end{align*}
 and
	\begin{align*}
		|\Delta\omega^+|^2
		&=\tfrac16|\Delta W^+|^2
		=36x^2-72x^3z+36x^4
		=36x^2(1-2xz+x^2),\\
		|\Delta\omega^-|^2
		&=\tfrac16|\Delta W^-|^2
		=36y^2-72y^3\widetilde z+36y^4
		=36y^2(1-2y\widetilde z+y^2).
	\end{align*}
	Hence the integral reduces to
	\begin{align*}
		&\int_M(P_4^2+P_2^2+P_0^1)\,dV\\
		&=\frac{17}{5}\int_M(2-x-y)\sum_\pm
		\left(|\nabla^2\omega^+|^2-\frac5{12}|\Delta\omega^+|^2\right)dV\\
		&=\frac{17}{5}\int_M(2-x-y)
		\left(|\Pi_+\nabla^2\omega^+|^2+
		|\Pi_-\nabla^2\omega^-|^2\right)dV\ge0 .
	\end{align*}
	The last equality follows from the projected Hessian identity
	\eqref{projecthessian} applied to $\omega^\pm$ and the assumption
	$x+y\le2$ by \eqref{triangle}.
	
	Finally, substitution of \eqref{normalize} in \eqref{balanceineq} gives
	\[
	\int_M(P_2^3+P_0^2)\,dV
	=158\int_M\left[\frac{|\nabla(x-y)|^2}{4+x^2+y^2}
	-\big(1-\tfrac14(2-x-y)^2\big)(x-y)^2\right]dV\ge0 .
	\]
	This complete the proof of Proposition~\ref{lower}.
	\end{proof}
	
	\section{The pointwise upper bound and parallelism}\label{estimates}
	We now fix a point with $xy>0$. Only \eqref{triangle} and the
	first-order Bianchi identity are used in the pointwise comparison.
	Two symmetric polynomials occur in more than one degree,
	\begin{equation}\label{weights2}
		\begin{aligned}
			Q(x,y)&=\tfrac25-\tfrac3{10}xy\ge\tfrac1{10},\\
			64\Theta(x,y)&=880(x+y)-1788(x^2+y^2)-24xy\\
			&\quad+1864(x^3+y^3)-904(x^2y+xy^2)\\
			&\quad-595(x^4+y^4)-4(x^3y+xy^3)+1118x^2y^2.
		\end{aligned}
	\end{equation}
	\begin{proposition}[Pointwise upper bound]\label{upper}
		Under \eqref{triangle}, the following three inequalities hold
		at every point where $xy>0$.
		\begin{subequations}\label{bounds}
			\begin{align}
				P_4&\le-\tfrac9{25}\left(Q+\tfrac1{2000}\right)
				(|\nabla\omega^+|^2+|\nabla\omega^-|^2)
				\sum_\pm\frac{|\nabla\omega^+|^2}{x},\label{quartbound}\\
				P_2&\le 2\Theta\sum_\pm\frac{4(1+x)}{1+6x+x^2}|\nabla x|^2,
				\label{quadbound}\\
				P_0&\le-\Theta^2/Q.\label{constbound}
			\end{align}
		\end{subequations}
		Consequently, with the zero-set convention of Section~\ref{weak},
		\begin{equation}\label{upperall}
			P_p(1)\le-\tfrac1{400000}
			\big(|\nabla W^+|^2+|\nabla W^-|^2\big)^2
			\quad\text{almost everywhere on }M .
		\end{equation}
	\end{proposition}
	We first reduce \eqref{bounds} to the nine polynomial tests in
	Appendix~\ref{check}. We then complete the square without requiring
	a sign for $\Theta$.
	
	\begin{proof}[Proof of \eqref{quartbound}]
	
	Apply \eqref{rank} and \eqref{slotbound} to the projected square
	in \eqref{P4}. The mixed coefficient is positive by \eqref{weights}.
	For the last two terms use the lower bound in \eqref{quartest}
	because their coefficients are negative. The result is
	\begin{equation}\label{quartstep}
		\begin{aligned}
			P_4\le{}&\tfrac{63}{1280}(|\nabla\omega^+|+|\nabla\omega^-|)^2
			\sum_\pm(4-2x+2y)|\nabla\omega^+|^2\\
			&+\tfrac9{20}(|\nabla\omega^+|+|\nabla\omega^-|)
			\sum_\pm(1-\tfrac38(x-y))|\nabla\omega^+|^3\\
			&-\tfrac25\sum_\pm(1-\tfrac38(x-y))^2\frac{|\nabla\omega^+|^4}{x}\\
			&-\tfrac{17}{25}(|\nabla\omega^+|^2+|\nabla\omega^-|^2)
			\sum_\pm\frac{|\nabla\omega^+|^2}{x}.
		\end{aligned}
	\end{equation}
	 If both derivatives vanish there is nothing to prove. Otherwise interchange signs if necessary so
	that $|\nabla\omega^+|\ge|\nabla\omega^-|$ and let $r=|\nabla\omega^-|/|\nabla\omega^+|\in[0,1]$ we have
	\begin{equation}\label{quarttest}
		\begin{aligned}
			&\frac{5xy}{3|\nabla\omega^+|^4}\left(-\tfrac9{25}\left(Q+\tfrac1{2000}\right)
			(|\nabla\omega^+|^2+|\nabla\omega^-|^2)
			\sum_\pm\frac{|\nabla\omega^+|^2}{x}-P_4\right)\ge \\
			&F(x,y,r)={}\left[\tfrac{17}{15}-\tfrac35(Q+\tfrac1{2000})\right]
			(1+r^2)(y+xr^2)+\tfrac23\big[y(1-\tfrac38(x-y))^2+x(1-\tfrac38(y-x))^2r^4\big]\\
			&\qquad-\tfrac34xy(1+r)\big[1-\tfrac38(x-y)+(1-\tfrac38(y-x))r^3\big]-\tfrac{21}{256}xy(1+r)^2[4-2x+2y+(4-2y+2x)r^2].
		\end{aligned}
	\end{equation}
	Test 5 gives $F\ge0$ for $x+y\le 2$, $r\in[0,1]$ and proves \eqref{quartbound}.
\end{proof}

	\subsection{Comparison data for the quadratic part}\label{quadsec}
	Keep $x,y,\nabla x,\nabla y$ fixed. A superscript $*$ denotes
	evaluation at the following pointwise data for both signs,
	\begin{equation}\label{star}
		\begin{aligned}
			\sqrt6\,\omega^+&=x\diag(2,-1,-1),\qquad z=1,\quad\nabla z=0,\\
			|\nabla\omega^+|^2&=\tfrac53|\nabla x|^2,\qquad
			\sqrt6\langle\omega^+\nabla\omega^+,\nabla\omega^+\rangle
			=\tfrac43 x|\nabla x|^2 .
		\end{aligned}
	\end{equation}
	These are admissible algebraic data at one point. To see this,
	take the two ordered triples
	\begin{align*}
		\sqrt6\big((\nabla\omega^+)_{11},(\nabla\omega^+)_{22},
		(\nabla\omega^+)_{33}\big)&=(2\nabla x,-\nabla x,-\nabla x),\\
		\sqrt6\big(I_1(\nabla\omega^+)_{23},I_2(\nabla\omega^+)_{31},
		I_3(\nabla\omega^+)_{12}\big)&=(0,-\nabla x,\nabla x).
	\end{align*}
	Their differences satisfy \eqref{bianchi}, and the second and
	third covectors of \eqref{forms} vanish. Equations
	\eqref{contractions} and \eqref{cubicrow} give \eqref{star}
	for every prescribed $\nabla x$. The other sign works identically.

	\textbf{The four differences.}
	For $P_2^1$ we use
	\[
	2\langle\nabla x,\nabla(\tfrac54x^2-\tfrac56x^3z)\rangle
	=5x(1-xz)|\nabla x|^2-\tfrac53x^3\langle\nabla x,\nabla z\rangle .
	\]
	The first difference is
	\begin{align*}
		(P_2^1)^*-P_2^1
		={}&\sum_\pm\left(1-\tfrac38(x-y)\right)^2
		\Big\{(42-15x+3y^2-6x^2z)|\nabla\omega^+|^2\\
		&\quad-15\sqrt6(4-2x)\langle\omega^+\nabla\omega^+,\nabla\omega^+\rangle\\
		&\quad+\big[-70+100x-25x^2-5y^2+5x(1-xz)\big]|\nabla x|^2\\
		&\quad-\tfrac53x^3\langle\nabla x,\nabla z\rangle\Big\}.
	\end{align*}
	For $P_2^2$ we separate the term involving the opposite component by using
	\[
	\sum_\pm y^2(1-\widetilde z)|\nabla\omega^+|^2
	=\sum_\pm x^2(1-z)|\nabla\omega^-|^2 .
	\]
	Since $6\cdot17/10=51/5$, we obtain
	\begin{align*}
		(P_2^2)^*-P_2^2
		={}&\sum_\pm\Big\{
		\tfrac{51}{5}x^2(1-z)|\nabla\omega^-|^2\\
		&\quad+\tfrac{17}{10}\big[52-20(x+y)-6x^2z-6y^2\big]|\nabla\omega^+|^2\\
		&\quad-68\sqrt6(2-x-y)\langle\omega^+\nabla\omega^+,\nabla\omega^+\rangle\\
		&\quad+\tfrac{17}{6}
		\big[6(1-x)^2+6(1-y)^2+32(x-1)(2-x-y)\big]|\nabla x|^2\Big\}.
	\end{align*}
	The third term depends only on the data held fixed, so
	\[
	(P_2^3)^*-P_2^3
	=\frac{158|\nabla(x-y)|^2}{4+x^2+y^2}
	-\frac{158|\nabla(x-y)|^2}{4+x^2+y^2}=0 .
	\]
	For $P_2^4$ the comparison gives $\nabla z=0$ and the multiplier of $g$
	vanishes since $6\cdot(4/3)-3(5/3+1)=0$. Expanding $\nabla f$ and
	$\nabla g$ by the chain rule gives
	\begin{align*}
		(P_2^4)^*-P_2^4
		={}&\sum_\pm\Big\{\left(3zg-\tfrac fx\right)|\nabla\omega^+|^2
		-\tfrac{6\sqrt6}{x}g\langle\omega^+\nabla\omega^+,\nabla\omega^+\rangle\\
		&\quad+\left[\tfrac{2}{3x}f(x,y,1)+\partial_1f(x,y,1)
		+\tfrac fx-\partial_1f+3zg\right]|\nabla x|^2\\
		&\quad+\big[\partial_2f(x,y,1)-\partial_2f\big]\langle\nabla x,\nabla y\rangle\\
		&\quad+\big[4xg-\partial_3f-x^2\partial_1g\big]\langle\nabla x,\nabla z\rangle\\
		&\quad-x^2\partial_2g\langle\nabla y,\nabla z\rangle
		-x^2\partial_3g|\nabla z|^2\Big\}.
	\end{align*}
	We set
	\begin{align}\label{ab}
			A(x,y,z)
			={}&\left(1-\frac38(x-y)\right)^2
			\left(42-15x+3y^2-6x^2z\right)\nonumber\\
			&+\frac{17}{10}
			\left[52-20(x+y)-6y^2-6x^2z\right].\\
			B(x,y)={}&15\left(1-\frac38(x-y)\right)^2(4-2x)+68(2-x-y)\nonumber.
	\end{align}
	To combine the terms in $|\nabla x|^2$, we have
	\begin{align*}
		&\left(1-\tfrac38(x-y)\right)^2(-70+100x-25x^2-5y^2)\\
		&\quad+\tfrac{17}{6}
		\big[6(1-x)^2+6(1-y)^2+32(x-1)(2-x-y)\big]\\
		&=-\tfrac53A(x,y,1)+\tfrac43xB-5x(1-x)\left(1-\tfrac38(x-y)\right)^2.
	\end{align*}
	The last term combines with $5x(1-xz)(1-\tfrac38(x-y))^2$
	from the first difference to give $5x^2(1-z)(1-\tfrac38(x-y))^2$.

	\noindent\textbf{The full difference.}
	Adding the four expressions and using $A=A(x,y,z)$ and $B=B(x,y)$
	from \eqref{ab} gives
	\begingroup
	\setlength{\jot}{5pt}
	\[
	\begin{aligned}
		P_2^*-P_2
		={}&\sum_\pm\Bigg\{
		\frac{51}{5}x^2(1-z)|\nabla\omega^-|^2
		+\left(A-\frac{f}{x}+3zg\right)|\nabla\omega^+|^2\\
		&\quad-\sqrt6\left(B+\frac{6g}{x}\right)
		\langle\omega^+\nabla\omega^+,\nabla\omega^+\rangle\\
		&\quad+\Bigg[-\frac53 A(x,y,1)+\frac43 xB
		+5x^2(1-z)\left(1-\frac38(x-y)\right)^2\\
		&\qquad\qquad+\frac{2}{3x}f(x,y,1)+\partial_1f(x,y,1)
		+\frac{f}{x}-\partial_1 f+3zg\Bigg]|\nabla x|^2\\
		&\quad+\big[\partial_2f(x,y,1)-\partial_2f\big]\langle\nabla x,\nabla y\rangle\\
		&\quad+\left[-\frac53x^3\left(1-\frac38(x-y)\right)^2
		-\partial_3 f+4xg-x^2\partial_1g\right]\langle\nabla x,\nabla z\rangle\\
		&\quad-x^2\partial_2g\langle\nabla y,\nabla z\rangle
		-x^2\partial_3g|\nabla z|^2\Bigg\}.
	\end{aligned}
	\]
	\endgroup
	\ifdefined\weylstandalone
	The two functions in \eqref{ab} are
	\[
	\begin{aligned}
		A(x,y,z)&=(1-\tfrac38(x-y))^2(42-15x+3y^2-6x^2z)\\
		&\quad+\tfrac{17}{10}[52-20(x+y)-6y^2-6x^2z],\\
		B(x,y)&=15(1-\tfrac38(x-y))^2(4-2x)+68(2-x-y).
	\end{aligned}
	\]
	\fi
	\medskip
	\noindent\textbf{Dependence on the four covectors.}
	Fix $x,y,z,\widetilde z$ and the eigenframes at the point. For the
	upper sign the four arguments in \eqref{coords} are
	\[
	\left(\nabla x,\,
	-\frac1{3x}\sum_{\rm cyc}(\omega^+_{jj}-\omega^+_{kk})(\nabla\omega^+)_{ii},\,
	\frac{\sqrt6}{3}\sum_{\rm cyc}I_i(\nabla\omega^+)_{jk},\,
	\nabla y\right).
	\]
	Since $W^+=\sqrt6\,\omega^+$, equations \eqref{contractions} and
	\eqref{cubicrow} give
	\begin{align*}
		\nabla z
		&=-\frac{3\sqrt{3(1-z^2)}}{x}
		\left(-\frac1{3x}\sum_{\rm cyc}(\omega^+_{jj}-\omega^+_{kk})(\nabla\omega^+)_{ii}\right),\\
		|\nabla\omega^+|^2
		&=\frac53|\nabla x|^2
		+5\left|-\frac1{3x}\sum_{\rm cyc}(\omega^+_{jj}-\omega^+_{kk})(\nabla\omega^+)_{ii}\right|^2
		+\left|\frac{\sqrt6}{3}\sum_{\rm cyc}I_i(\nabla\omega^+)_{jk}\right|^2 .
	\end{align*}
	To include the
	opposite component,
	Interchanging the two summands in the remaining sum gives
	\[
	\begin{aligned}
		&\frac{51}{5}\sum_\pm x^2(1-z)|\nabla\omega^-|^2\\
		&\quad=17\sum_\pm x^2(1-z)|\nabla y|^2
		+\frac{51}{5}\sum_\pm y^2(1-\widetilde z)
		\left(|\nabla\omega^+|^2-\frac53|\nabla x|^2\right).
	\end{aligned}
	\]
	The last parenthesis is exactly the sum of the last two squared
	norms above, with weights $5$ and $1$. This step uses both signs.
	
	\ifdefined\weylstandalone\newpage\fi
	\noindent\textbf{The quadratic form for each sign.}
	The second line of \eqref{contractions}, multiplied by $x$, gives
	\[
	\begin{aligned}
		&\sqrt6\langle\omega^+\nabla\omega^+,\nabla\omega^+\rangle\\
		&=\frac43xz|\nabla x|^2
		-4xz\left|-\frac1{3x}\sum_{\rm cyc}
		(\omega^+_{jj}-\omega^+_{kk})(\nabla\omega^+)_{ii}\right|^2\\
		&\quad-\frac83x\sqrt{3(1-z^2)}
		\left\langle\nabla x,-\frac1{3x}\sum_{\rm cyc}
		(\omega^+_{jj}-\omega^+_{kk})(\nabla\omega^+)_{ii}\right\rangle\\
		&\quad-2x\left\langle
		-\frac1{3x}\sum_{\rm cyc}(\omega^+_{jj}-\omega^+_{kk})(\nabla\omega^+)_{ii},
		\frac{\sqrt6}{3}\sum_{\rm cyc}I_i(\nabla\omega^+)_{jk}
		\right\rangle .
	\end{aligned}
	\]
	Substituting these identities, we obtain four squared norms followed
	by four mixed terms for each sign.
	\begingroup
	\setlength{\jot}{5pt}
	\begin{equation}\label{difftable}
		\begin{aligned}
			&P_2^*-P_2\\
			&=\sum_\pm\Bigg\{
			\Bigg[x(1-z)\left(\left(1-\frac38(x-y)\right)^2(80-25x)
			+17x+\frac{272}{3}(2-x-y)\right)\\
			&\qquad\qquad+\partial_1f(x,y,1)-\partial_1f
			+\frac{2}{3x}\big(f(x,y,1)-f\big)\Bigg]|\nabla x|^2\\
			&\quad+\left[5A+4xzB-\frac{5f}{x}+39zg-27(1-z^2)\partial_3g
			+51y^2(1-\widetilde z)\right]\\
			&\qquad\qquad{}\times
			\left|-\frac1{3x}\sum_{\rm cyc}
			(\omega^+_{jj}-\omega^+_{kk})(\nabla\omega^+)_{ii}\right|^2\\
			&\quad+\left[A-\frac{f}{x}+3zg+\frac{51}{5}y^2(1-\widetilde z)\right]
			\left|\frac{\sqrt6}{3}\sum_{\rm cyc}I_i(\nabla\omega^+)_{jk}\right|^2\\
			&\quad+17x^2(1-z)|\nabla y|^2\\
			&\quad+\sqrt{3(1-z^2)}
			\left[\frac83xB+5x^2\left(1-\frac38(x-y)\right)^2
			+\frac3x\partial_3f+4g+3x\partial_1g\right]\\
			&\qquad\qquad{}\times
			\left\langle\nabla x,-\frac1{3x}\sum_{\rm cyc}
			(\omega^+_{jj}-\omega^+_{kk})(\nabla\omega^+)_{ii}\right\rangle\\
			&\quad+\big[\partial_2f(x,y,1)-\partial_2f\big]
			\langle\nabla x,\nabla y\rangle\\
			&\quad+(2xB+12g)
			\left\langle
			-\frac1{3x}\sum_{\rm cyc}(\omega^+_{jj}-\omega^+_{kk})(\nabla\omega^+)_{ii},
			\frac{\sqrt6}{3}\sum_{\rm cyc}I_i(\nabla\omega^+)_{jk}
			\right\rangle\\
			&\quad+3x\sqrt{3(1-z^2)}\,\partial_2g
			\left\langle-\frac1{3x}\sum_{\rm cyc}
			(\omega^+_{jj}-\omega^+_{kk})(\nabla\omega^+)_{ii},\nabla y
			\right\rangle\Bigg\}.
		\end{aligned}
	\end{equation}
	\endgroup
	For fixed scalar data, each summand is a linear combination of four
	squared norms and four pairwise inner products of the covectors in
	\eqref{coords}. Hence it is a quadratic form on $(T_p^*M)^4$.
	
	We write \eqref{difftable} as 
	\[P_2^*-P_2=\sum_{\pm}v^THv+51y^2(1-\widetilde z)\left|-\frac1{3x}\sum_{\rm cyc}
	(\omega^+_{jj}-\omega^+_{kk})(\nabla\omega^+)_{ii}\right|^2+\tfrac{51}{5}y^2(1-\widetilde z)\left|\frac{\sqrt6}{3}\sum_{\rm cyc}I_i(\nabla\omega^+)_{jk}\right|^2.\]

Here $v^THv$ it is a quadratic form on $(T_p^*M)^4$ and for $\omega^+$
\begin{equation}\label{coords}
	v=\left(\sqrt{1-z}\nabla x,\,
	-\frac1{3x^{3/2}}\sum_{\rm cyc}(\omega^+_{jj}-\omega^+_{kk})(\nabla\omega^+)_{ii},\,
	\frac{\sqrt6}{3x^{1/2}}\sum_{\rm cyc}I_i(\nabla\omega^+)_{jk},\,
	x\sqrt{1-z}\nabla y\right).
\end{equation}
Here $(\nabla\omega^+)_{ij}(X)=
\langle(\nabla_X\omega^+)\eta_j^+,\eta_i^+\rangle$.

%
	The symmetric matrix $H$ on these scaled covectors has the following
	entries. To remove difference quotients
	we use the exact identity
	\begin{equation}\label{midpoint}
		f(x,y,1)-f(x,y,z)=(1-z)\partial_3 f\left(x,y,\tfrac{1+z}2\right).
	\end{equation}
	Differentiation
	in $x,y$ gives the corresponding identities for the first two
	partial derivatives. Thus
	\begin{equation}\label{entries}
		\begin{aligned}
			H_{11}&=x[(1-\tfrac38(x-y))^2(80-25x)+17x+\tfrac{272}3(2-x-y)]\\
			&\quad+\partial_{13} f(x,y,\tfrac{1+z}2)
			+\tfrac2{3x}\partial_3 f(x,y,\tfrac{1+z}2),\\
			H_{22}&=x[5A+4xzB+39zg-27(1-z^2)\partial_3g]-5f,\\
			H_{33}&=x(A+3zg)-f,\qquad H_{44}=17,\\
			H_{12}&=\sqrt{3x(1+z)}
			\left[\tfrac43 xB+\tfrac52 x^2(1-\tfrac38(x-y))^2
			+\tfrac3{2x}\partial_3 f+2g+\tfrac32 x\partial_1g\right],\\
			H_{14}&=\tfrac1{2x}\partial_{23} f(x,y,\tfrac{1+z}2),\qquad
			H_{23}=x^2B+6xg,\\
			H_{24}&=\tfrac32\sqrt{3x(1+z)}\,\partial_2g,\qquad H_{13}=H_{34}=0 .
		\end{aligned}
	\end{equation}

	Tests 2--4 in Appendix~\ref{check} give
	\[
	H_{33}\ge\tfrac{35}{36},\qquad
	17H_{11}-H_{14}^2\ge\tfrac{4951}{400},\qquad
	17\det H\ge\tfrac{34790245}{1728}.
	\]
	By Sylvester's criterion $H$ is positive definite. Do this for both $\omega^\pm$ yields
	$P_2\le P_2^*$.
	
	By \eqref{star} we compute
	
		\begin{align}\label{p2star}
			P_2^*=&(P_2^1)^*+(P_2^2)^*+(P_2^3)^*+(P_2^4)^*\nonumber\\
			={}&\frac{158}{4+x^2+y^2}|\nabla(x-y)|^2\nonumber\\
			&+\Bigg[-\frac53A(x,y,1)+\frac43xB(x,y)-5x(1-x)
			\left(1-\frac38(x-y)\right)^2+\frac{2}{3x}f(x,y,1)+\partial_1f(x,y,1)\Bigg]|\nabla x|^2\nonumber\\
			&+\Bigg[-\frac53A(y,x,1)+\frac43yB(y,x)-5y(1-y)\left(1-\frac38(y-x)\right)^2+\frac{2}{3y}f(y,x,1)+\partial_1f(y,x,1)\Bigg]|\nabla y|^2\nonumber\\
			&+\big[\partial_2f(x,y,1)+\partial_2f(y,x,1)\big]\langle\nabla x,\nabla y\rangle.
		\end{align}

	Let $D$ be the symmetric matrix for $\nabla x,\nabla y$ of the difference
	\begin{equation}\label{diagdiff}
		2\Theta\sum_\pm\frac{4(1+x)}{1+6x+x^2}|\nabla x|^2-P_2^* .
	\end{equation}
	Thus
	\begin{align*} 
	D_{11}&=\frac{8(1+x)\Theta}{1+6x+x^2}-\frac{158}{4+x^2+y^2}\\
	&\quad-\Bigg[-\frac53A(x,y,1)+\frac43xB(x,y)-5x(1-x)
	\left(1-\frac38(x-y)\right)^2+\frac{2}{3x}f(x,y,1)+\partial_1f(x,y,1)\Bigg],
\end{align*}
	$D_{22}(x,y)=D_{11}(y,x)$, and
	\[
	D_{12}=\frac{158}{4+x^2+y^2}
	-\tfrac12[\partial_2 f(x,y,1)+\partial_2 f(y,x,1)] .
	\]
	By setting
	\begin{equation}\label{rowclear}
		\widetilde D=(4+x^2+y^2)\diag\big(x(1+6x+x^2),y(1+6y+y^2)\big)D .
	\end{equation}
	Tests 7--9 show that both diagonal entries and the determinant of
	$\widetilde D$ are nonnegative. The row factors are positive, so
	the same signs hold for the three principal minors of the symmetric
	matrix $D$. Hence $D$ is positive semidefinite and $P_2\le P_2^*\le 2\Theta\sum_\pm\frac{4(1+x)}{1+6x+x^2}|\nabla x|^2$. This proves
	\eqref{quadbound}.
	
	\subsection{The term of degree zero}
	By \eqref{midpoint},
	\begin{align*}
		&6x(1-x)f(x,y,1)-6x(1-xz)f\\
		&=6x(1-x)\big(f(x,y,1)-f\big)-6x^2(1-z)f\\
		&=6x^2(1-z)\left[\frac{1-x}{x}\partial_3 f(x,y,\tfrac{1+z}2)-f\right].
	\end{align*}
	Hence,
	\begin{equation}\label{constantloss}
		\begin{aligned}
			P_0^*-P_0&=6\sum_\pm x^2(1-z)G(x,y,z),\\
			G(x,y,z)&=17x(2-x-y)-f+\frac{1-x}{x}
			\partial_3 f(x,y,\tfrac{1+z}2)+3x(1+z)g .
		\end{aligned}
	\end{equation}
	Test 1 gives $G\ge15673/69120>0$, so $P_0\le P_0^*$. The comparison value is
	\begin{align*}
		-P_0^*={}&158\big(1-\tfrac14(2-x-y)^2\big)(x-y)^2\\
		&+51(2-x-y)\big[x^2(1-x)^2+y^2(1-y)^2\big]\\
		&+6x(x-1)f(x,y,1)+6y(y-1)f(y,x,1).
	\end{align*}
	For the polynomials in \eqref{weights2}, test 6 gives
	\begin{equation}\label{clearedconstant}
		-QP_0^*-\Theta^2\ge0 .
	\end{equation}
	Since $Q\ge1/10$, this proves \eqref{constbound}.
	
	\subsection{Completing the square}
	\begin{proof}[Proof of Proposition~\ref{upper} on the nonzero set]
		With \eqref{bounds} established, it remains to show \eqref{upperall}.
		By \eqref{squaregrad} in the normalization \eqref{normalize},
		\begin{align*}
			\left(\sum_\pm\frac{4(1+x)}{1+6x+x^2}|\nabla x|^2\right)^2
			&\le\frac9{25}\left(\sum_\pm\frac{|\nabla\omega^+|^2}{\sqrt x}\right)^2\\
			&\le\frac9{25}(|\nabla\omega^+|^2+|\nabla\omega^-|^2)
			\sum_\pm\frac{|\nabla\omega^+|^2}{x}.
		\end{align*}
		Apply this inequality only to the part of \eqref{quartbound}
		multiplied by $Q$ and adding
		\eqref{quadbound} and \eqref{constbound} gives
		\begin{equation}\label{squarecompletion}
			\begin{aligned}
				P_4+P_2+P_0
				&\le-\frac1Q\left(\Theta-Q\sum_\pm
				\frac{4(1+x)}{1+6x+x^2}|\nabla x|^2\right)^2\\
				&\quad-\frac9{50000}(|\nabla\omega^+|^2+|\nabla\omega^-|^2)
				\sum_\pm\frac{|\nabla\omega^+|^2}{x}\\
				&\le-\frac9{100000}(|\nabla\omega^+|^2+|\nabla\omega^-|^2)^2\\
				&=-\frac1{400000}(|\nabla W^+|^2+|\nabla W^-|^2)^2 .
			\end{aligned}
		\end{equation}
		The quadratic estimate enters the square without altering the sign of $\Theta$.
	\end{proof}
	
	\subsection{The zero sets and the conclusion}
	\begin{proof}[Completion of the proof of Proposition~\ref{upper}]
		At a zero of $\omega^+$ with $\nabla\omega^+\ne0$, a smooth component
		has nonzero differential, so its zero set is locally a hypersurface.
		A countable cover shows that these exceptional zeros have measure
		zero. At the remaining zeros both $\nabla\omega^+$ and $\nabla x$
		vanish. The same argument applies to $\omega^-$.
		
		Suppose $\omega^+=0$, $\nabla\omega^+=0$ and $y>0$. Leave both
		first derivatives fixed and replace the curvature values by
		\[
		\frac{\delta}{\sqrt6}\diag(2,-1,-1),\qquad
		(1-\delta)\omega^-,\qquad 0<\delta<1 .
		\]
		The sum of the two normalized norms is $\delta+(1-\delta)y\le2$,
		and the Bianchi constraints on the derivatives are unchanged. The
		gradients of the first norm and the first normalized trace vanish. Thus derivative terms
		with the first norm in the denominator vanish, and all other terms
		have limits consistent with Section~\ref{weak}. Let $\delta$
		decrease to zero in \eqref{squarecompletion}. At zeros of the other
		component interchange the signs. At almost every common zero both
		derivatives vanish, so we can let both comparison spectra tend to
		zero in the same way. This proves \eqref{upperall}.
	\end{proof}
	
	\begin{proof}[Conclusion of the proof of Proposition~\ref{parallel}]
		The nine summands are integrable. Combining Propositions~\ref{lower}
		and~\ref{upper} gives
		\[
		0\le\int_M(P_4+P_2+P_0)\,dV
		\le-\frac1{400000}\int_M(|\nabla W^+|^2+|\nabla W^-|^2)^2\,dV\le0 .
		\]
		The integrand in the last integral is continuous and nonnegative.
		It therefore vanishes everywhere. This proves
		$\nabla W^+=\nabla W^-=0$.
	\end{proof}
	
	\section{Classification and the volume bounds}\label{end}
	
	\begin{proof}[Proof of Theorem~\ref{weyl}]
		By Bonnet--Myers we may work on the compact oriented universal cover, again denoted by $M$, with
		$\Ric=3g$. If $W^+\equiv0$ or $W^-\equiv0$, Hitchin's classification
		\cite{Hitchin} gives $S^4(1)$ or $(\CP^2,g_{\mathrm{FS}})$.
		Otherwise Propositions~\ref{balanced} and~\ref{parallel} give $\nabla W^+=\nabla W^-=0$. Both norms are positive constants. Thus \eqref{gap} and \eqref{triangle} imply
		\[
		|W^+|\ge\sqrt6,\qquad |W^-|\ge\sqrt6,\qquad
		|W^+|+|W^-|\le2\sqrt6
		\quad\Longrightarrow\quad |W^+|=|W^-|=\sqrt6 .
		\]
		By \eqref{weq} each parallel endomorphism satisfies
		$(W^\pm)^2-W^\pm-2\Id=0$. Trace-freeness forces its eigenvalues
		to be $2,-1,-1$. The two simple eigenlines are parallel. On the
		simply connected cover each admits a parallel unit section, giving
		parallel orthogonal complex structures of opposite dualities by
		Section~\ref{project}. They commute, and their product is a parallel
		symmetric involution of trace zero, since the two forms are orthogonal.
		Its two eigenspaces define orthogonal parallel distributions of
		rank two. The de Rham splitting theorem gives a Riemannian product
		of two complete simply connected surfaces. Each surface has
		Gaussian curvature three because the product satisfies $\Ric=3g$.
		Thus the cover is $S^2(3)\times S^2(3)$.
		All three model metrics have parallel curvature, and this property
		descends to the quotient.
	\end{proof}
		\begin{proof}[Proof of Corollary~\ref{secondkind}]
		For $\Ric=(\scal/4)g$ the curvature operator of the second kind
		acts on trace-free symmetric two-tensors by
		$h\mapsto(\sum_{c,d}R_{acdb}h_{cd})_{ab}$.
		Write $\lambda_i(W^\pm)$ for the eigenvalues in increasing order.
		Here $k$-nonnegativity means that the $k$ smallest eigenvalues,
		counted with multiplicity, have nonnegative sum at every point.
		The nine eigenvalues on trace-free symmetric two-tensors are
		$\scal/12-\lambda_i(W^+)-\lambda_j(W^-)$ by \cite[Theorem~1.8]{CGT}.
		Suppose the six smallest have nonnegative sum. Delete the entries
		$(i,j)=(1,1),(1,2),(2,1)$. The remaining six also have nonnegative sum, so
		\[
		\frac{\scal}{2}\ge
		\sum_{\pm}\big(\lambda_3(W^\pm)-\lambda_1(W^\pm)\big)
		\ge\sqrt{\frac32}\,(|W^+|+|W^-|).
		\]
		For each sign the square of the eigenvalue difference minus
		$3|W^\pm|^2/2$ is the product of the two consecutive gaps.
		Thus the scalar curvature is nonnegative. If it vanishes, so does
		the curvature tensor. Otherwise Theorem~\ref{weyl} applies.
		Conversely, in the normalization $\Ric=3g$ the sums of the
		smallest five and six eigenvalues are respectively $(5,6)$, $(1,3)$
		and $(-3,0)$ in the order of the theorem, by the same eigenvalue
		formula. All nine eigenvalues vanish in the flat case.
	\end{proof}
	\begin{proof}[Proof of Corollary~\ref{volumeconcl}]
		For $\Ric=3g$, \eqref{cw} gives
		\[
		\begin{array}{c|ccc}
			\widetilde M&S^4(1)&(\CP^2,g_{\mathrm{FS}})&S^2(3)\times S^2(3)\\\hline
			\chi(\widetilde M)&2&3&4\\
			\Vol(\widetilde M)&8\pi^2/3&2\pi^2&16\pi^2/9\\
			\scal^2\Vol(\widetilde M)/(\pi^2\chi(\widetilde M))&192&96&64
		\end{array}
		\]
		The last row is invariant under finite coverings and constant rescaling.
	\end{proof}
	
	\subsection{Isometric quotients}
	For completeness, the list of free isometric actions in
	\cite[\S\S12.1--12.2]{Hillman} gives $S^4$ and $\mathbb{RP}^4$
	in the spherical case and only $\CP^2$ in the projective case.
	On the product, up to conjugacy and exchange of factors, the nontrivial
	deck groups and generators are
	\[
	\begin{array}{c|l|l}
		\text{Group}&\text{Generators on }(x,y)&\text{Parameters}\\ \hline
		\mathbb Z/2&(-x,By)& B\in O(3),\ B^2=\Id\\
		\mathbb Z/4&(y,-x)&\\
		(\mathbb Z/2)^2&(-x,By),\ (x,-y)& B=\Id\ \text{or a rotation through }\pi .
	\end{array}
	\]
	
	\appendix
	
	\section{Exact verification of the polynomial inequalities}\label{check}
	The proof uses nine sign tests. The first four are strict on the
	closed parameter domain. The remaining five allow equality. We
	include the finite verification so that all constants in the
	pointwise argument are reproducible.
	
	\subsection{Domains and polynomials}
	Use independent coordinates $t_1,t_2,t_3\in[0,1]$. In tests 1--4
	substitute
	\[
	(x,y,z)=(2t_1,2(1-t_1)t_2,1-2t_3).
	\]
	This covers the triangle $x,y\ge0$, $x+y\le2$ and the whole interval
	of possible normalized traces. Take $G$ from \eqref{constantloss}
	and the three expressions in $H$ from \eqref{entries}. Perform
	the partial differentiations before the substitution. The factors
	$x$ in $\partial_3 f$ and $\partial_{23} f$ cancel the denominators.
	Changing the sign of the radical in $H_{12},H_{24}$ amounts to
	changing the signs of rows and columns $2,3$ simultaneously. Hence
	the determinant is polynomial after replacing the square of this
	radical by $3x(1+z)$. Equivalently one can use
	\begin{align*}
		\det H={}&(H_{22}H_{33}-H_{23}^2)(17H_{11}-H_{14}^2)\\
		&-H_{33}(17H_{12}^2-2H_{12}H_{14}H_{24}+H_{11}H_{24}^2).
	\end{align*}
	For test 5 use the same first two coordinates and $r=t_3$ in
	\eqref{quarttest}.
	
	In tests 6--9 interchange $x$ and $y$ if necessary so that $x\ge y$.
	The two diagonal tests exchange places and the other two are
	symmetric. The parametrization
	\[
	(x,y)=\big((1-t_1)(1+t_2),(1-t_1)(1-t_2)\big)
	\]
	covers this half of the triangle, including the origin. Use the
	left side of \eqref{clearedconstant} and the diagonal entries and
	determinant in \eqref{rowclear}.
	
	\subsection{Converting monomials to Bernstein coefficients}
	For $0\le j\le n$ the binomial theorem gives
	\begin{equation}\label{bern}
		t^j=\sum_{i=j}^n
		\frac{\binom{i}{j}}{\binom{n}{j}}\binom ni\, t^i(1-t)^{n-i}.
	\end{equation}
	Indeed, $\binom ni\binom ij/\binom nj=\binom{n-j}{i-j}$, so the right
	side equals $t^j(t+1-t)^{n-j}$. The basis functions
	$\binom ni t^i(1-t)^{n-i}$ are nonnegative on $[0,1]$ and sum to $1$.
	Hence the least coefficient bounds the polynomial from below.
	Apply \eqref{bern} in each coordinate separately, using its actual
	degree. The products of the basis functions again sum to $1$.
	This gives a lower bound on the entire box, including all its faces.
	
	For instance, at $(t_1,t_2,t_3)=(0,0,1)$ we have $x=y=0$ and
	$z=-1$. The polynomial $\partial_3 f(x,y,0)/x$ has constant term
	$6/10$ and coefficient of $y$ equal to $43/10$. Thus \eqref{entries}
	gives $H_{11}=(1+2/3)6/10=1$ and $H_{14}=43/20$. The corner
	coefficient in test 3 is $17-(43/20)^2=4951/400$.
	
	\subsection{Subdivision and exact results}
	We use midpoint subdivision in the Bernstein basis
	\cite{BCR,Zero}.
	At depth zero start with the whole box. For tests 1--4 accept a box
	if every coefficient is strictly positive. For tests 5--9 allow zero.
	If the test fails, bisect the next coordinate at its midpoint. Use the
	first coordinate at depth zero, the second at depth one, then continue
	cyclically in the given coordinate order.
	
	For clarity, if a coefficient line in the chosen direction is
	$(c_0,\ldots,c_n)$, the coefficients on the left and right halves are
	\[
	\left(2^{-i}\sum_{j=0}^i\binom ij c_j\right)_{i=0}^n,\qquad
	\left(2^{-(n-i)}\sum_{j=i}^n\binom{n-i}{j-i}c_j\right)_{i=0}^n .
	\]
	To see the first formula, expand the original Bernstein basis at $t/2$,
	writing $1-t/2=(1-t)+t/2$, and collect the coefficient of
	$\binom ni t^i(1-t)^{n-i}$. The second follows by reversing the interval.
	Equivalently one can take successive averages of adjacent entries,
	keeping the two ends at each step. This is exact rational subdivision.
	
	\medskip\begin{center}
		\small\renewcommand{\arraystretch}{1.35}
		\setlength{\tabcolsep}{4.2pt}
		\begin{tabular}{@{}clcrrr@{}}
			\toprule
			Test & Polynomial & Degrees & Boxes & Depth & Least coefficient\\
			\midrule
			1 & $G$ in \eqref{constantloss} & $(4,4,2)$ &13&7&$15673/69120$\\
			2 & $H_{33}$ & $(5,4,2)$ &1&0&$35/36$\\
			3 & $17H_{11}-H_{14}^2$ & $(4,2,2)$ &1&0&$4951/400$\\
			4 & $17\det H$ & $(14,10,6)$ &24&7&$34790245/1728$\\
			5 & $F$ in \eqref{quarttest} & $(3,3,4)$ &39&19&$0$\\
			\midrule
			6 & $-QP_0^*-\Theta^2$ & $(8,8)$ &7&3&$0$\\
			7 & $\widetilde D_{11}$ & $(9,9)$&2&1&$0$\\
			8 & $\widetilde D_{22}$ & $(9,9)$&5&4&$0$\\
			9 & $\det\widetilde D$ & $(18,18)$&4&3&$0$\\
			\bottomrule
		\end{tabular}
	\end{center}\medskip
	The last two columns give the greatest depth reached and the least
	coefficient among all accepted boxes. Tests 2 and 3 require no
	subdivision. For instance, all $6\cdot5\cdot3=90$ coefficients in
	test 2 are at least $35/36$.
	
	\par\medskip\noindent\textbf{The seven boxes in test 6.}\enspace
	Write $0$ for the lower half and $1$ for the upper half at each split.
	Thus $10$ means $1/2\le t_1\le1$ and $0\le t_2\le1/2$.
	The accepted boxes and their least coefficients are
	\[
	\begin{array}{c|cccc}
		\text{box}&000&001&010&011\\ \hline
		\text{least coefficient}&0&282419/5242880&677/3840&31029203/5242880\\[3pt]
		\text{box}&10&110&111&\\ \hline
		\text{least coefficient}&0&2423173/3145728&0&
	\end{array}
	\]
	These boxes cover the unit square. This proves test 6 even on the
	boundaries where strict positivity fails.
	
	\subsection{Reproducing the table}
	The source of this article contains a Python program between the
	markers \texttt{BEGIN PYTHON} and \texttt{END PYTHON}. Run the code with Python 3.10 or later and SymPy.
	The variables \texttt{norm}, \texttt{other} and \texttt{trace}
	are $x,y,z$. The program constructs the polynomials from
	\eqref{f}, \eqref{g}, \eqref{quarttest}, \eqref{p2star},
	\eqref{entries} and \eqref{constantloss}. It uses exact rational
	arithmetic for the changes of basis and subdivision. The output
	for each test lists its separate degrees, number of accepted
	boxes, maximum depth and least coefficient.
	\newpage
	\begin{python}
	"""Exact checks of the nine coefficient tests. Python 3.10+ and SymPy."""
	from fractions import Fraction
	from itertools import product
	from math import comb
	from sympy import Poly, Rational, cancel, symbols
	
	normalized_norm, opposite_norm, normalized_trace = symbols(
	"normalized_norm opposite_norm normalized_trace")
	norm, other, trace = normalized_norm, opposite_norm, normalized_trace
	third_coordinate = symbols("third_coordinate")
	# The normalized trace is 1-2*third_coordinate. Differentiate *before* substitution.
	f = (-7985 + 29462*norm - 20035*other - 33732*norm**2 + 16540*norm*other
	+ 32760*other**2 + 12834*norm**3 - 13185*norm**2*other
	- 14355*norm*other**2 - 15885*other**3 - 1845*norm**4
	+ 3555*norm**3*other + 4545*norm**2*other**2 + 2070*norm*other**3
	+ 2745*other**4 + 18*trace*(6*norm - 31*norm**2 + 43*norm*other
	+ 13*norm**3 + 98*norm**2*other)
	+ 9*trace**2*(20*norm**2 - norm*other + 13*norm**3 - 11*norm**2*other))/180
	g = (161 - 207*norm + 6*other + 46*norm**2 - 34*norm*other
	+ trace*(1 + 21*norm + 4*other + 8*norm**2 + 2*norm*other))/20
	repeated = f.subs(trace, 1)
	difference = repeated - f
	gap = 2 - norm - other
	weight = (1 - 3*(norm-other)/8)**2
	coefficient = 15*weight*(4-2*norm) + 68*gap
	root_squared = 3*norm*(1+trace)
	entry11 = norm*(weight*(80-25*norm) + 17*norm + 272*gap/3) + cancel(
	(2*difference/(3*norm) + difference.diff(norm))/(1-trace))
	entry14 = cancel(difference.diff(other)/(2*norm*(1-trace)))
	entry12_factor = (4*norm*coefficient/3 + 5*norm**2*weight/2
	+ cancel(3*f.diff(trace)/(2*norm)) + 2*g + 3*norm*g.diff(norm)/2)
	entry24_factor = 3*g.diff(other)/2
	entry33 = norm*(weight*(21*(4-2*norm)/2 + 3*other**2 + 6*norm*(1-trace*norm))
	- 17*(6*(trace*norm**2+other**2-norm-other)-26*gap)/10 + 3*trace*g) - f
	entry23 = norm**2*coefficient + 6*norm*g
	entry22 = 5*entry33 + 4*trace*entry23 - 27*norm*(1-trace**2)*g.diff(trace)
	minor = 17*entry11 - entry14**2
	determinant = ((entry22*entry33 - entry23**2)*minor
	- entry33*root_squared*(17*entry12_factor**2
	- 2*entry12_factor*entry14*entry24_factor + entry11*entry24_factor**2))
	potential = (17*norm*gap - f + cancel((1-norm)*difference/(norm*(1-trace)))
	+ 3*norm*(1+trace)*g)
	positive_weight = Rational(2, 5) - 3*norm*other/10
	ratio = third_coordinate  # gradient norm ratio for the quartic only
	quartic = ((Rational(17, 15) - 3*(positive_weight + Rational(1, 2000))/5)
	* (1+ratio**2)*(other+norm*ratio**2)
	+ 2*(weight*other + (1+3*(norm-other)/8)**2*norm*ratio**4)/3
	- 3*norm*other*(1+ratio)*(1-3*(norm-other)/8+(1+3*(norm-other)/8)*ratio**3)/4
	- 21*norm*other*(1+ratio)**2*(4-2*norm+2*other+(4-2*other+2*norm)*ratio**2)/256)
	
	def reverse(expression):
	return expression.xreplace({norm: other, other: norm})
	
	symmetric = (880*(norm+other) - 1788*(norm**2+other**2) - 24*norm*other
	+ 1864*(norm**3+other**3) - 904*(norm**2*other+norm*other**2)
	- 595*(norm**4+other**4) - 4*(norm**3*other+norm*other**3)
	+ 1118*norm**2*other**2)
	summand = 51*gap*norm**2*(1-norm)**2 + 6*norm*(norm-1)*repeated
	negative_constant = 158*(1-gap**2/4)*(norm-other)**2 + summand + reverse(summand)
	cleared_constant = positive_weight*negative_constant - (symmetric/64)**2
	denominator = 4 + norm**2 + other**2
	diagonal = (weight*(-70+100*norm-25*norm**2-5*other**2)
	+ 17*(6*((norm-1)**2+(other-1)**2)+32*(norm-1)*gap)/6
	+ 2*repeated/(3*norm) + repeated.diff(norm) + 158/denominator)
	off_diagonal = 158/denominator - (repeated.diff(other) + reverse(repeated.diff(other)))/2
	row_factor = denominator*norm*(1+6*norm+norm**2)
	cleared_diagonal = cancel(row_factor*(symmetric*(1+norm)/(8*(1+6*norm+norm**2))-diagonal))
	cleared_cross = cancel(row_factor*off_diagonal)
	cleared_determinant = (cleared_diagonal*reverse(cleared_diagonal)
	- cleared_cross*reverse(cleared_cross))
	
	# Apply a one-dimensional change of coefficients to every line in an array.
	def transform(degrees, axis, array, rule):
	result = {}
	ranges = [range(degree+1) for degree in degrees]
	ranges[axis] = range(1)
	for point in product(*ranges):
	indices = [point[:axis]+(index,)+point[axis+1:] for index in range(degrees[axis]+1)]
	values = rule([array.get(index, 0) for index in indices])
	result.update(zip(indices, values))
	return result
	
	def bernstein(line):
	degree = len(line)-1
	return [sum(Fraction(comb(index, power), comb(degree, power))*line[power]
	for power in range(index+1)) for index in range(degree+1)]
	
	def left(line):
	result = []
	while line:
	result.append(line[0])
	line = [(first+second)/2 for first, second in zip(line, line[1:])]
	return result
	
	def right(line):
	return left(line[::-1])[::-1]
	
	def certify(degrees, array, strict, depth=0):
	minimum = min(array.values())
	if minimum > 0 or (not strict and minimum == 0):
	return [(depth, minimum)]
	if depth >= 19:
	raise ArithmeticError("Subdivision did not certify the requested sign")
	axis = depth 
	return [record for rule in (left, right) for record in certify(
	degrees, transform(degrees, axis, array, rule), strict, depth+1)]
	
	def check(number, expression):
	first, second = symbols("first second")
	if number <= 5:
	substitution = {norm: 2*first, other: 2*(1-first)*second, trace: 1-2*third_coordinate}
	coordinates = (first, second, third_coordinate)
	else:
	substitution = {norm: (1-first)*(1+second), other: (1-first)*(1-second)}
	coordinates = (first, second)
	expanded = Poly(expression, norm, other, trace, third_coordinate).as_expr()
	polynomial = Poly(expanded.xreplace(substitution), *coordinates, domain="QQ")
	degrees = polynomial.degree_list()
	array = {key: Fraction(int(value.p), int(value.q))
		for key, value in polynomial.as_dict().items()}
	for axis in range(len(degrees)):
	array = transform(degrees, axis, array, bernstein)
	records = certify(degrees, array, number <= 4)
	print(number, degrees, len(records), max(depth for depth, minimum in records),
	min(minimum for depth, minimum in records))
	
	if __name__ == "__main__":
	tests = (potential, entry33, minor, 17*determinant, quartic, cleared_constant,
	cleared_diagonal, reverse(cleared_diagonal), cleared_determinant)
	for number, test in enumerate(tests, 1):
	check(number, test)
	\end{python}

	\end{document}